\documentclass[11pt]{article}

\usepackage[margin=1in]{geometry}
\usepackage[T1]{fontenc}
\usepackage{lmodern}
\usepackage{longtable,booktabs,array,tabularx}
\usepackage{placeins}
\usepackage[utf8]{inputenc}
\usepackage{microtype}
\usepackage{doi}
\usepackage{amsmath,amssymb,amsthm,mathtools}
\usepackage{graphicx}
\usepackage{caption}
\usepackage{xcolor}
\usepackage{verbatim}
\usepackage{hyperref}
\usepackage[capitalize,noabbrev]{cleveref}
\usepackage{authblk}
\usepackage{xspace}
\usepackage{float}
\usepackage{ifthen}

\newcommand{\pibeta}{\pit{\beta}}
\renewcommand{\pibeta}{\pi^\mathrm{R}}
\newcommand{\pizero}{\pi^{\mathrm{T}}}
\newcommand{\pizerop}{\pi^{\mathrm{T},p}}
\newcommand{\sigmazero}{\sigma_{\mathrm{T}}}

\newcommand{\xzero}{x_0}
\newcommand{\xbeta}{x_\beta}

\newcommand{\PROCEDURE}[1]{\textbf{procedure}\ \sub{#1}}

\newcommand{\BRACE}[1]{
\;\;\;  \left\{\begin{array}{l}#1\end{array} \right.}
\newcommand{\IS}[2]{#1 \leftarrow #2}

\newcommand{\FOR}[1]{\textbf{for}\ #1 \textbf{: }}

\newcommand{\ENDPROCEDURE}{\text{------} \\ \vspace{-0.8cm}}
\newcommand{\OUTPUT}[1]{\textbf{output}\ #1}

\newcommand{\INPUT}[1]{\textbf{input}\ #1}
\newcommand{\COMMENT}[1]{\text{\footnotesize (#1)}}

\newcommand{\SET}[1]{\{#1\}}

\newcommand{\sub}[1]{\texttt{#1}}
\newcommand{\eq}[1]{Eq.~(\ref{#1})}

\newcommand{\Eqq}[1]{Equation~(\ref{#1})}
\newcommand{\eqtwo}[2]{Eqs.~(\ref{#1}) and~(\ref{#2})}
\newcommand{\eqthree}[3]{Eqs.~(\ref{#1}), (\ref{#2}), and~(\ref{#3})}
\newcommand{\eqfromto}[2]{Eqs.~(\ref{#1}) to~(\ref{#2})}

\newcommand{\fig}[1]{Fig.~\ref{#1}}
\newcommand{\figtwo}[2]{Figs~\ref{#1} and \ref{#2}}
\newcommand{\quot}[1]{``#1''}

\newcommand{\app}[1]{App.~\ref{#1}}
\newcommand{\sect}[1]{Sec.~\ref{#1}}

\newcommand{\secttwo}[2]{Secs.~\ref{#1} and~\ref{#2}}

\newcommand{\etcp}{\textrm{etc}}

\newcommand{\rhomat}[4][]{\rho \lc #2,#3,#4\rc}
\newcommand{\BCAL}{\mathcal{B}}  %  mathcal
\newcommand{\GCAL}{\mathcal{G}}  %  mathcal
\newcommand{\NCAL}{\mathcal{N}}  %  mathcal
\newcommand{\XCAL}{\mathcal{X}}  %  mathcal
\newcommand{\expa}[1]{\mathrm{e}^{#1}}   % high exponential groupings a
\newcommand{\expb}[1]{\exp \glb #1 \grb} % low exponential with groupings b
\newcommand{\expc}[1]{\exp \glc #1 \grc} % low exponential with groupings c
\newcommand{\logc}[2][]{\log^{#1} \glc #2 \grc}  % log-brace,  with - []
\newcommand{\lc}{\left(}  % left brace `(' used in groupings of expressions
\newcommand{\rc}{\right)}  % right brace ')' "         "            " 
\newcommand{\glb}{\left(}  % ' group left b' 
\newcommand{\grb}{\right)}  % ' group right b' 
\newcommand{\glc}{\left[}  % ' group left c'
\newcommand{\grc}{\right]}  % ' group right c' 
\newcommand{\gld}{\left\{}  % ' group left d' 
\newcommand{\grd}{\right\}}  % ' group right d' 
\newcommand{\TO}{,\ldots,}

\newcommand{\utilde}{\tilde{u}}

\newcommand{\Xtilde}{\widetilde{X}}

\newcommand{\Deltau}{\Delta_{\tau}}

\newcommand{\mean}[1]{\left\langle #1 \right\rangle}
\newcommand{\half}{\frac{1}{2}}

\newcommand\subfig[2]{{Fig.~\ref{#1}{#2}}}
\newcommand\subcap[1]{{(#1):}}
\newcommand{\prog}[1]{Alg.~\ref{alg:#1} (\sub{#1})}

\newcommand{\progg}[1]{Algorithm~\ref{alg:#1} (\sub{#1})}

\newcommand{\progn}[1]{Alg.~\ref{alg:#1}}
\newcommand{\proggn}[1]{Algorithm~\ref{alg:#1}}

\newcommand{\pos}[2]{x^{\{#1 \}}_{#2}}

\newcommand{\pInf}{\ensuremath{p\to\infty}\xspace}
\newcommand{\XInf}{\ensuremath{X^{\{\infty\}}}\xspace}
\newcommand{\Xp}{\ensuremath{X^{\{p \}}}\xspace}
\newcommand{\Xptilde}{\ensuremath{\Xtilde^{\{p \}}}\xspace}
\newcommand{\xip}{\ensuremath{\xi^{\{p\}}}\xspace}
\newcommand{\Xip}{\ensuremath{\Xi^{\{p\}}}\xspace}
\newcommand{\XCALp}{\ensuremath{\XCAL^{\{p\}}}\xspace}
\newcommand{\RW}{unbiased random walk\xspace}
\newcommand{\tautime}{physical time\xspace}
\newcommand{\utime}{random-walk time\xspace}
\newcommand{\logtime}{logarithmic time\xspace}

\newcommand{\peff}{p_\text{eff}}

\newcommand{\repo}{\texttt{StablePath}\xspace}

\hypersetup{
  colorlinks=true,
  linkcolor=blue,
  citecolor=blue,
  urlcolor=blue,
  pdfauthor={Werner Krauth and Yitzchak Shmalo},
  pdftitle={Stable path convergence under identical diffusion noise}
}

\theoremstyle{plain}
\newtheorem{theorem}{Theorem}[section]
\newtheorem{lemma}[theorem]{Lemma}
\newtheorem{proposition}[theorem]{Proposition}
\newtheorem{corollary}[theorem]{Corollary}
\theoremstyle{remark}
\newtheorem{remark}[theorem]{Remark}
\theoremstyle{definition}

\crefname{equation}{eq.}{eqs}
\crefname{definition}{Definition}{Definitions}
\crefname{table}{Table}{Tables}
\crefname{theorem}{Theorem}{Theorems}
\crefname{lemma}{Lemma}{Lemmas}
\crefname{corollary}{Corollary}{Corollaries}
\crefname{remark}{Remark}{Remarks}
\crefname{section}{Section}{Sections}
\crefname{figure}{Figure}{Figures}

\newcommand{\E}{\mathbb{E}}
\newcommand{\Prob}{\mathbb{P}}
\newcommand{\R}{\mathbb{R}}
\newcommand{\dd}{\,\mathrm{d}}
\newcommand{\st}{\mathrm{st}}
\newcommand{\drv}{\mathrm{drv}}
\DeclareMathOperator{\Cov}{Cov}
\DeclareMathOperator{\Var}{Var}
\DeclareMathOperator{\sd}{sd}
\DeclareMathOperator{\esssup}{ess\,sup}
\DeclareMathOperator{\dist}{dist}

\title{Stable path convergence under identical diffusion noise}
\author[1,2]{Werner Krauth}
\author[3]{Yitzchak Shmalo}
\affil[1]{Laboratoire de Physique de l'\'Ecole normale sup\'erieure, ENS, CNRS,
Universit\'e PSL, Paris, France}
\affil[2]{Rudolf Peierls Centre for Theoretical Physics, Clarendon
	Laboratory, Oxford OX1 3PU, UK}
\affil[3]{Einstein Institute of Mathematics and the Rachel and Selim Benin School
of Computer Science and Engineering, The Hebrew University of Jerusalem, Jerusalem, Israel}
\date{}

\begin{document}

\maketitle
\newfloat{algorithm}{ht}{loa}
\floatname{algorithm}{Algorithm }
\begin{abstract}
We analyze mathematically the convergence of paths in DDPM diffusion models that
interpolate in time $\tau$ between a target distribution specified by $p$
independent patterns (at time $\tau=0$)  and a fixed sample of a reference
distribution (at time $\tau=\beta$). The convergence takes place under identical
diffusion noise, in the limit of a large number of patterns. We show that the
rescaled
difference of the path for $p$ patterns and the $p\to \infty$ population path
has a stable limit in $C^1$ on time intervals bounded away from $\tau=0$
for sub-Gaussian targets. In one dimension, a positive $C^2$ target
density on an open set of full mass, together with an exponential moment, gives
convergence in $C$ on the full  interval $[0,\beta]$. For a one-dimensional
Gaussian target distribution, a deterministic change of time and scale
affinely transforms the $p\to \infty$ path to a parameter-free unbiased random
walk. Conditional on this random walk (that is, for a given \pInf path) the
rescaled differences are zero-centered Gaussians given
through an explicit space-time Hermite expansion. Without
the conditioning, the distributions of  $\sqrt{p}$-rescaled differences are
heavy-tailed with an algebraic power that depends on $\tau$, and that we compute
analytically. The rescaled difference converges almost surely at $\tau=0$, yet
its unconditional variance grows there without bound. At $\tau=0$, the tail of
its distribution  is asymptotic to $(x^2\log x)^{-1}$, and an
endpoint law of the iterated logarithm shows that the almost-sure H\"older
threshold is $1/4$.
\end{abstract}
\tableofcontents

\section{Introduction, overview of results}
\label{sec:Introduction}

In recent years, diffusion paths have been much studied in the context of DDPM
(Denoising Diffusion Probabilistic Models). DDPM addresses the problem of
sampling from a \quot{target} probability distribution $\pizero$ that is only
known through $p$ patterns $x_0^\mu \sim \pizero$. In the now famous setup, a
\quot{forward} random path starts from one of the patterns in \tautime $\tau$
from $\tau=0$ to  $\tau=\beta>0$ towards a reference distribution $\pibeta$
(\quot{noising}). Then, a \quot{backward} path returns to \tautime  $\tau =0$,
towards the patterns partly guided by diffusion and partly by a drift term that
is referred to as a \quot{score} and that the system learns with the help of a
neural network (\quot{denoising}) \cite{sohl-dickstein2015,
ho2020denoising,song2021,song2019generative}. If the score is learned exactly,
the backward
path returns to one of the patterns. Otherwise, it samples new configurations
that satisfy many requirements for practical generalization tasks. The present
paper is concerned with the mathematical analysis of diffusion paths in a
setting that involves no learned score. In this introduction, we discuss a previous
paper that explored our framework in a physics context of path
integrals~\cite{Feynman1972}
(\sect{sec:PriorArt}), then present an overview of results in the present
paper in a
non-technical language (\sect{sec:Content}) and finally sketch the wider
context (\sect{sec:Context}).

\subsection{Previous work}
\label{sec:PriorArt}

In a recent paper~\cite{holtzman2026} (from now on referred to as \quot{HBK}),
diffusion paths were viewed from a \quot{identical-diffusion-noise} perspective
that involves no score matching.
A \quot{backward-construction} algorithm was presented
which, for discretized \tautime   $\SET{0, \Deltau \TO \beta-\Deltau, \beta}$,
first samples a starting position $\xbeta \sim \pibeta$ at time $\beta$. The
path that starts at $\xbeta$ then gradually makes its way towards $\tau=0$,
arriving at each of the $p$ patterns with equal probability $1/p$, as
expressed in the partition function
\begin{align}
 Z&= \int \dd{x_0}\ \frac{1}{p} \sum_\mu \delta\glb x_0 - \pos{\mu}{0} \grb =
 \frac{1}{p} \sum_\mu \frac
 {\rhomat{x_0^\mu}{x_\beta}{\beta}}
 {\rhomat{x_0^\mu}{x_\beta}{\beta}} =
 \label{equ:Fundamental1}
 \\
 &= \frac1p \sum_{\mu=1}^p
   \int \int  \dd{x_{\Deltau}}
   \dd{x_{2 \Deltau}} \dots
    \dd{x_{\beta - {\Deltau}}}
 \frac
 {
 \rhomat[free]{x_0^\mu}{x_{\Deltau}}{{\Deltau}}
 \rhomat[free]{x_{\Deltau}}{x_{{2\Deltau}}}{{\Deltau}} \dots
 \rhomat[free]{x_{\beta -{\Deltau}}}{\xbeta}{{\Deltau}}
 }
 {\rhomat[free]{x_0^\mu}{\xbeta}{\beta}}.
\label{equ:Fundamental2}
\end{align}
The function $\rhomat[free]{x}{x'}{\Deltau}$ is in quantum physics referred to
as a density matrix, and it may describe physical systems from cold atomic
gases to helium liquid~\cite{Pollock1987,Krauth1996}. For
concreteness, we consider here a Gaussian density matrix, making it correspond
to a free one-dimensional quantum particle:
\begin{equation}
\rhomat[free]{x}{x'}{\Deltau} = \frac{1}{\sqrt{2 \pi \Deltau}}
 \expc{-\half \frac{(x - x') ^2}{\Deltau}}.
\label{equ:FreeFormula}
\end{equation}
The path-integral representation of the partition function $Z$ in
\eq{equ:Fundamental2} arises from repeated applications of the
Chapman--Kolmogorov equation or, in other words, the convolution formula for the
density matrix.

The HBK backward construction, for finite $\Deltau$, samples paths
$\Xp = \SET{x_0, x_{\Deltau} \TO x_{\beta-\Deltau}, x_{\beta}}$ in reverse
order from the above path integral. The backward construction
simplifies for small $\Deltau$ (see \prog{HBK-backward}). In this limit, with
the  positions  $x_\beta, x_{\beta-\Deltau},
x_{\beta-2\Deltau} \TO x_\tau$ already constructed, the algorithm
samples $x_{\tau - \Deltau}$ \emph{via}
a Gaussian bridge between $x_\tau$ and an average endpoint position at $\tau=0$
of all $p$ patterns appropriately weighted according to
\eq{equ:Fundamental2}. For each pattern $\mu$, the weight implemented in
\progn{HBK-backward} depends on $x_\tau$ and $\xbeta$ and ensures that, from
any starting position $\xbeta$, patterns are reached with equal probability,
for $\Deltau \to 0$.
\begin{algorithm}
\newcommand{\algo}{HBK-backward}
\begin{center}
$\begin{array}{cl}
&\PROCEDURE{\algo}\\
&\INPUT{x_\beta, \XCALp =  \SET{x_0^1 \TO x_0^p}},
\GCAL =\SET{\gamma_{\Deltau}, \gamma_{2\Deltau} \TO \gamma_\beta}\
\COMMENT{$x_0^\mu \sim \pizero$ (iid),  $\gamma_\tau \sim \NCAL(0,1)$ (iid)}\\
&\FOR{\tau  = \beta, \beta - \Deltau \TO \Deltau}\\
&\BRACE{
\FOR{\nu = 1 \TO p} \IS{\pi_\tau^\nu}{
\rhomat[free]{x_0^\nu}{x_\tau}{\tau}  /
\rhomat[free]{x_0^\nu}{x_\beta}{\beta} }\\
\IS{\mean{x_{\tau - \Deltau}}} { (1 - \frac{\Deltau}{\tau}) x_\tau +
\frac{\Deltau}{\tau} \frac{ \sum_{\nu=1}^{p}
\pi_\tau^\nu
x_0^\nu}{
\sum_{\nu=1}^{p} \pi_\tau^\nu }}\ \COMMENT{for $p\to\infty$,
            replace as in \eq{equ:BridgeEndInfinite}}
\\
\IS{x_{\tau - \Deltau}}{\mean{x_{\tau - \Deltau}} +
\sqrt{ \Deltau (\tau - \Deltau) / \tau}\ \gamma_\tau}\\
}\\
&\OUTPUT{\Xp(\XCALp, \GCAL) = \SET{x_0, x_{\Deltau}, x_{2\Deltau} \TO x_\beta}} \\
&\ENDPROCEDURE
\end{array}$
\end{center}
\caption{\sub{\algo}. Backward construction for small $\Deltau$
of a path $\Xp$ originating in $x_\beta$ in discretized time
$\tau$~\cite{holtzman2026}. The
construction implements a random walk with a drift.}
\label{alg:\algo}
\end{algorithm}

As indicated in \prog{HBK-backward}, the path $\Xp$ depends on two sources of
randomness, namely the sampling noise of patterns,  $\XCALp$,
iid drawn from $\pizero$ and the
diffusion noise $\GCAL$  of independent
Gaussian random numbers.
In the limit $p\to \infty$,
the sampling noise disappears and the
average over $p$ patterns becomes an integral:
\begin{equation}
\underbrace{ \frac{  \sum_{\nu=1}^p
\pi_\tau^\nu
x_0^\nu }{
\sum_{\nu=1}^{p} \pi_\tau^\nu}}_{\text{in \progn{HBK-backward}, generates
path $\Xp(\XCALp, \GCAL)$}}
\longrightarrow
\underbrace{
\frac
{ \int \dd{\xzero}
\pizero(\xzero) \xzero
\frac{
\rhomat{\xzero}{x_\tau}{\tau}
}{
\rhomat{\xzero}{\xbeta}{\beta}}}
{ \int \dd{\xzero} \pizero(\xzero)
\frac{
\rhomat{\xzero}{x_\tau}{\tau}
}{ \rhomat{\xzero}{\xbeta}{\beta}}}}_{\text{in \progn{HBK-backward}, modified,
generates path $\XInf(\GCAL)$}
}.
\label{equ:BridgeEndInfinite}
\end{equation}
In this equation, we
can return from the right to the left by replacing $\pizero$ with the empirical
distribution:
\begin{equation}
\pizero(x) \to \pizerop(x) = \frac{1}{p} \sum_{\mu=1}^p \delta \glb x- x_0^\mu
\grb,
\label{equ:EmpiricalDistribution}
\end{equation}
where $\delta(x)$ is the Dirac delta function.

\proggn{HBK-backward} contains an option to sample the $\XInf$ path (for $p
\to \infty$ patterns), which, for fixed $\xbeta$, then only depends on the diffusion noise $\GCAL$. A
path $\Xp$ with given patterns $\XCALp$ (that is, given sampling noise) allows
one to recover the diffusion noise that enters the path by inverting the equations in
\prog{HBK-backward}. For fixed $\xbeta$, the path \XInf and this noise thus carry
the same information, and each can be inferred from the other. In the \pInf
limit and for $\Deltau \to 0$, evidently, $x_0 \sim \pizero$.

\begin{figure}[htb]
\begin{center}
\includegraphics[width=18cm]{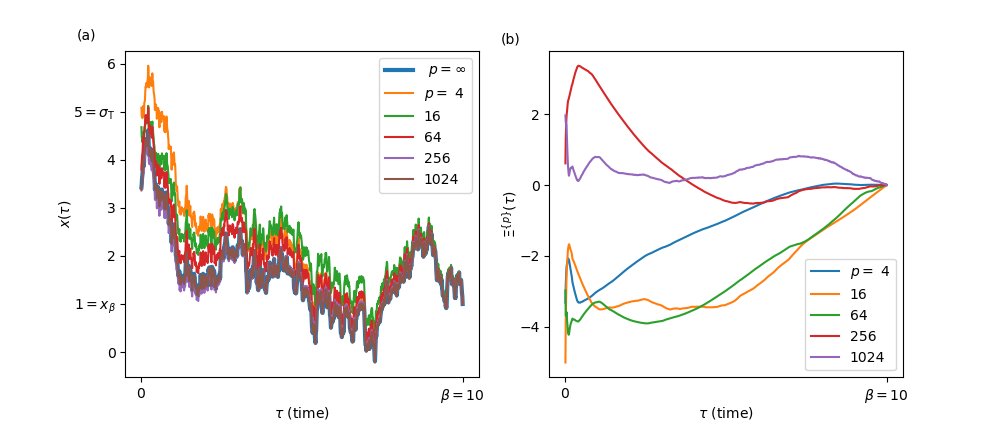}
\end{center}
\caption{HBK path convergence. \subcap{a} Paths $\Xp(\XCALp, \GCAL)$ for a fixed
diffusion noise $\GCAL$ and
pattern sets $\XCALp$ for different $p$. The $p\to \infty$ path
$\XInf(\GCAL)$ is also
shown.
\subcap{b} Rescaled differences  $\Xip(\tau)$
for the diffusion noise $\GCAL$ and the patterns from (a).}
\label{fig:X_Convergence}
\end{figure}

In HBK, it was noted that the paths $\Xp(\XCALp, \GCAL)$ converge towards
the path $\XInf(\GCAL)$ (see \subfig{fig:X_Convergence}),
but with a heavy-tailed
rescaled difference distribution $\sqrt{p}(\XInf - \Xp)$.
Path convergence under identical diffusion noise may
allow for extrapolation, similar to what is possible,
for example, in extrapolation methods for integrals. One may expect that the
sampling of many paths $X^{\{p'\}}(\XCAL^{\{p'\}}, \GCAL)$ (with sets of $p'\le
p$ patterns forming subsets of $\XCALp$) may allow one to infer the path
$\XInf$. In applications, the path \XInf is of course unknown and $\pizero$
represented only through the $p$ given patterns.
The paths $X^{\{p'\}}$ appear as corrupted versions of \XInf,
the latter
solving the generalization problem as, by construction, $\XInf(\tau=0)
\sim \pizero$. Extrapolation thus appears as error
correction. A proof-of-concept algorithm was presented in HBK.

\subsection{Content of this paper}
\label{sec:Content}
In this paper, we mathematically  analyze  path convergence under
identical diffusion noise, proving and extending the HBK
conjectures. We  also provide a number of constructive
algorithms. In \sect{sec:TwoClocks}, we discuss the three different times that
appear in our context, namely the \quot{\tautime} $\tau$, the \quot{\utime}
$u$ and the \quot{\logtime} $T$. They belong to three timing systems
that we call clocks. For a Gaussian target distribution $\pizero$, we then
present the affine mapping between the driftful random walk $\XInf_\tau$ in
\tautime $\tau$, and a driftless random walk $(\BCAL_u, u)$ that, in discretized
\utime $u$, is defined as
\begin{equation}
 \BCAL: B_{n \Delta_u} =
 \begin{cases}
0 & \text{for $n=0$}\\
B_{(n-1)\Delta_u} + \sqrt{\Delta_u} \sub{gauss}(\sigma = 1) & \text{else}
 \end{cases}
\label{equ:BrownianEnvironment}
\end{equation}
(see \prog{U-backward} for an illustration). The mapping strictly holds in the
limit $\Deltau \to 0$ (\sect{sec:AffineMapping}). For a Gaussian $\pizero$, and
for $\Deltau \to 0$, the HBK path $\XInf$ is thus a linearly
reparametrized
driftless random walk $\BCAL$.
Moreover, we can
transform the individual
\pInf limit paths into each other, that is, transform the Gaussians $\GCAL$
in \progn{HBK-backward} into increments of the random walk $\BCAL$ in
\progn{U-backward} (\sect{sec:ExactMapping}). Both constructions result in the
same path \XInf (see the later \subfig{fig:FigXtauXi}{a} for an illustration).
At finite $\Deltau$, the transformed
increments have a smaller variance than those of the unbiased walk.
We also discuss what survives of the affine mapping in the case of a
non-Gaussian target distribution (\sect{sec:NonGaussianClocks}).

\begin{algorithm}[t]
\newcommand{\algo}{U-backward}
\begin{center}
$\begin{array}{ll}
&\PROCEDURE{\algo}\\
&\INPUT{x_\beta, \BCAL = \SET{B_0, B_{\Delta_u}, B_{2\Delta_u} \TO B_1}}\
\COMMENT{random walk (see \eq{equ:BrownianEnvironment}) with  $\BCAL \equiv
\GCAL$ for $\Deltau \to 0$}\\
&\FOR{\tau  = \beta, \beta - \Deltau \TO \Deltau}\\
&\BRACE{
 \IS{q}{(\tau-\Deltau)/\beta}; \quad
\IS{\lambda}{\beta/ \sigmazero^2};\quad \IS{a}{1 + (\lambda - 1)
q};\quad
\IS{u}{(1- q)/a}\\
\IS{x_{\tau - \Deltau}}{q \xbeta + \sigmazero a B_{\utilde}} \ \COMMENT{$\utilde$ is the grid point
$n\Delta u$ nearest to $u$}\\
\COMMENT{when $\utilde=u$, this evaluates the continuum path \eq{equ:AffinePath} exactly}\\
}\\
&\OUTPUT{\XInf =\SET{x_0, x_{\Deltau}, x_{2\Deltau} \TO x_\beta}} \\
&\ENDPROCEDURE
\end{array}$
\end{center}
\caption{\sub{\algo}.
Backward construction of a path $\XInf$ for Gaussian $\pizero$
using an unbiased random walk $\BCAL=\SET{B_u}$. Derived in
\secttwo{sec:AffineMapping}{sec:ExactMapping}, this algorithm
transforms the diffusion noise
so that, with the walk evaluated at the actual nodes $u$ rather than
at grid points, it produces the same path as \progn{HBK-backward} for $\Deltau
\to 0$ (for finite $\Deltau$, the
transformed increments then have variance below $\Delta_u$).}
\label{alg:\algo}
\end{algorithm}

\begin{algorithm}[h]
\newcommand{\algo}{sample-Xi}
\begin{center}
$\begin{array}{ll}
&\PROCEDURE{\algo}\\
&\INPUT{\BCAL = \SET{B_0, B_{\Delta_u}, B_{2\Delta_u} \TO B_1}}\
\COMMENT{Random walk (see \eq{equ:BrownianEnvironment}), yields $\XInf$
through \progn{U-backward}.  } \\
&\FOR{B_u \in \BCAL}\ \COMMENT{space--time-Hermite recursion, see
\eq{equ:hermiterec}}\\
&\BRACE{
P_0(B_u, u)  = 1; \
P_1(B_u, u)  = B_u\\
\FOR{n = 2,3, \dots}\\
\BRACE{
P_n(B_u, u)  =
\frac{1}{\sqrt{n}} B_u P_{n-1}(B_u, u)
-\sqrt{\frac{n-1}{n}} u  P_{n-2}(B_u, u) \\
}\\
}\\
&\INPUT{\xi = \SET{\xi_1, \xi_2, \dots}}\ \COMMENT{Normal Gaussians,
alternatively:  $\xip = \SET{\xi_1^{\{p\}}, \xi_2^{\{p\}}, \dots}$ for $p$ given
patterns} \\
&\FOR{\tau  = \beta, \beta - \Deltau \TO \Deltau}\\
&\BRACE{
  \IS{q}{\tau / \beta};\quad
  \IS{a_q}{1 + (\beta/ \sigmazero^2 - 1) q};\quad
\IS{U}{(1-q)/a_q}\\
 \FOR{n = 1,2, \dots}\\
\BRACE{
 \IS{A_n}{\sqrt{n} \sum_{u<U} \Delta_u P_{n-1}(B_u, u)}\\
 \COMMENT{see
\eq{equ:Andef}, only depends on $\SET{B_u,u}$, i.e. on $\XInf$ }\\
}\\
\IS{\Xi_\tau}{a_q \sigmazero \sum_{n\ge 1} \xi_n A_n}\\
}\\
&\OUTPUT{\Xi = \SET{\Xi_{\Deltau}, \Xi_{2 {\Deltau}} \TO \Xi_\beta}}\
\COMMENT{this, in fact, is $\Xi(\XInf(\GCAL\equiv \BCAL))$} \\
&\ENDPROCEDURE
\end{array}$
\end{center}
\caption{\sub{\algo}. Constructing the rescaled fluctuation function $\Xi$ for a
given \pInf limit path
(Gaussian $\pizero$) parametrized by the affine-transformed random walk $\BCAL$.
We notice that $\Xi$ is independent of $\xbeta$ and that, as a function of
$u$, $\Xi/(a \sigmazero)$ is in addition independent of $\beta $ and of
$\sigmazero$, see \cref{thm:universal}.}
\label{alg:\algo}
\end{algorithm}

In \sect{sec:StoryXi}, we discuss the difference between $\Xp(\XCALp, \GCAL)$
and
$\XInf(\GCAL)$, which vanishes as $\sim 1/\sqrt{p}$ for $p\to \infty$. The
convergence is \quot{stable}: For fixed diffusion noise $\GCAL$, the paths
$\Xp(\XCALp, \GCAL)$ fluctuate around and converge towards $\XInf(\GCAL)$ in a
way that depends on $\GCAL$.
Averaged over $\GCAL$, the fluctuations become heavy-tailed (that is, they
decay at infinity slower than exponential). As is well known, in continuous time
the diffusion paths $\Xp(\GCAL)$ and $\XInf(\GCAL)$ are almost surely
continuous but not differentiable. In contrast, their rescaled difference $\Xip
= \sqrt{p}\glc \Xp(\XCALp, \GCAL) - \XInf(\GCAL) \grc$ is much smoother. In
the limit $p \to \infty$, we prove that $\Xi$ (the limit of \Xip for \pInf) is
$C^1$ on every strip
$[\tau_0,\beta]$ with $\tau_0>0$
(\sect{sec:GeneralTargetConvergence}), a fact that already holds at
finite $p$. For a Gaussian $\pizero$, the
limiting fluctuations $\Xi_\tau(\GCAL) = \lim_{p\to \infty} \Xi_\tau(\XCALp,
\GCAL) $
are themselves Gaussians with a variance that depends on $\GCAL$.
Averaged over $\GCAL$, the fluctuations are heavy-tailed with a power that
increases with $\tau$  (\sect{sec:GaussianSpec}). We prove stable convergence
for general sub-Gaussian target distributions on a finite strip $[\tau, \beta]$
for $\tau > 0$, but it also holds, with some restrictions on $\pizero$, on the
entire interval $[0,\beta]$ (\sect{sec:FullInterval}).

In \sect{sec:HermiteExpansion}, we consider
the limiting rescaled difference $\Xi$ for a Gaussian target distribution $\pizero$.
Both the path $\XInf$ and the fluctuations $\Xi$ can be reparametrized into
a universal joint process that is independent of the parameters $\beta, \xbeta$
and $\sigmazero$ in the HBK construction. A natural dependence on the scale
ratio $\beta/ \sigmazero^2$ remains in the logarithmic clock
(\sect{sec:JointGaussian}). For the Gaussian $\pizero$, we then construct $\Xi$
as an expansion in space--time Hermite polynomials
(see \prog{sample-Xi}), which clearly separates
the diffusion noise from the sampling noise.
The coefficients in this expansion  ($A_n$ in \prog{sample-Xi}) depend on the
entire $\XInf$ path, that is, on the entire random walk $\BCAL$.
For $p\to\infty$, the sampling noise thus appears as centered Gaussian random
variables $\SET{\xi_1, \xi_2,\dots}$ associated
with Hermite coefficients.

The rescaled finite-$p$ fluctuations $\Xip$
around a given \pInf limit HBK path (indexed by $\BCAL$) generated by the
sampling noise $\XCALp$ are in contrast neither Gaussian nor centered.
However, we can construct, in \prog{xp-to-xi}, expansion coefficients
$\xip = \SET{\xi_1^{\{p\}}, \xi_2^{\{p\}},\dots}$ for a given set of
patterns (this is indicated in \prog{sample-Xi}). The construction of
$\Xip$ for a given set of $p$ patterns and a given path \XInf thus allows us,
in principle, to construct \Xp, so to say,
through a back door (see \prog{inverse-p-construction}).
The heavy tail of $\Xi$ unconditioned on the diffusion noise $\BCAL$
is explicitly
characterized at finite $\tau$ for a Gaussian target (\sect{sec:GaussianSpec}).
For non-Gaussian target distributions $\pizero$,
the explicit space-time-Hermite expansion breaks down but the qualitative
description remains valid (\sect{sec:NonGaussianHermite}).

In \sect{sec:endpoint-overview}, we discuss the endpoint behavior  $\Xi(0)$
of the rescaled difference, for a Gaussian target $\pizero$. In that case, we
can show that $\Xi(0)$ is almost surely finite (see
\sect{sec:endpointmoments}), can characterize the heavy tail of its distribution
(see \sect{sec:tail-overview}) and analyze the variations $|\Xi_\tau - \Xi_0| $
for small $\tau$ (see \sect{sec:modulus-overview}).

In \sect{sec:discussion}, we discuss our results and sketch what we perceive as
possible future directions of research. The pseudocodes that accompany this
paper are implemented in
Python and made available in an associated open-source repository~\cite{REPO}
(see our code-availability statement). A number of detailed proofs are deferred
to the appendices and the supplementary material. A detailed guide to our
notations can be found in \app{app:notation}.

\begin{algorithm}[h]
\newcommand{\algo}{xp-to-xi}
\begin{center}
$\begin{array}{ll}
&\PROCEDURE{\algo}\\
&\INPUT{\XCALp = \SET{x_0^1 \TO x_0^p}}\\
& \IS{\SET{\xi_1^{\{p\}}, \xi_2^{\{p\}}, \dots}}{\SET{0,0,\dots}} \\
& \FOR{y \in \XCALp}\\
&\BRACE{
\IS{x}{y / \sigmazero} \\
\IS{\text{He}_{-1}(x)}{0}, \ \IS{\text{He}_{0}(x)}{1}\\
\FOR{n=1,2,\dots}\\
\BRACE{
\IS{\text{He}_{n}(x)}{x \text{He}_{n-1}(x) - (n-1) \text{He}_{n-2}(x)}\\
\IS{\xi_n^{\{p\}}}{\xi_n^{\{p\}} + \text{He}_{n}(x) / \sqrt{p n!}}\\
}\\
}\\
&\OUTPUT{\SET{\xi_1^{\{p\}}, \xi_2^{\{p\}}, \dots}}\\
&\ENDPROCEDURE
\end{array}$
\end{center}
\caption{\sub{\algo}.
Expressing the sampling noise $\XCALp = \SET{x_0^1\TO x_0^p}$ in terms of
Hermite coefficients $\xip = \SET{\xi_1^{\{p\}}, \xi_2^{\{p\}}, \dots}$. Entered into
\prog{sample-Xi}, this allows for an alternative to the HBK construction of
\prog{HBK-backward}.
This algorithm then yields an approximation $\Xptilde$ to  \Xp that is correct
to first order in $1/\sqrt{p}$ (see
\prog{inverse-p-construction}).
}
\label{alg:\algo}
\end{algorithm}

\begin{algorithm}[h]
\newcommand{\algo}{inverse-p-construction}
\begin{center}
$\begin{array}{ll}
&\PROCEDURE{\algo}\\
&\INPUT{\xbeta, \BCAL= \SET{B_{u}}, \XCALp = \SET{x_0^1\TO x_0^p}}\\
& \IS{\XInf}{\sub{U-backward}(\xbeta, \BCAL)}\\
& \IS{\SET{\xi_1^{\{p\}}, \xi_2^{\{p\}}, \dots} }{\sub{xp-to-xi}(\SET{x_0^1\TO x_0^p})}\\
& \IS{\SET{\Xip_{\Deltau}, \Xip_{2\Deltau} \TO \Xip_\beta}
}{\sub{sample-Xi}(\BCAL,\SET{\xi_1^{\{p\}}, \xi_2^{\{p\}}, \dots}) }\\
&\IS{\Xptilde}{\XInf + \Xip / \sqrt{p}}\\
&\OUTPUT{\Xptilde}\\
&\ENDPROCEDURE
\end{array}$
\end{center}
\caption{\sub{\algo}. Alternative (approximate) construction of the path $\Xp=
\SET{x_{\Deltau} \TO \xbeta}$ through the diffusion noise $\BCAL$ and the
Hermite coefficients $\xip$ corresponding to the patterns $\XCALp$.
The path \Xptilde agrees with \Xp
to first order in $1/\sqrt{p}$: it keeps the
effects that are linear in the empirical measure and in the path displacement,
and omits their nonlinear terms (see \sect{sec:hermitesampling} for a
discussion).
}
\label{alg:\algo}
\end{algorithm}

\subsection{Context of this paper}
\label{sec:Context}

In this  paper, we focus on a one-dimensional target distribution $\pizero$,
with a special emphasis on the Gaussian case $\pizero = \NCAL(0,\sigmazero^2)$
and the intriguing constructive algorithms that use the aforementioned affine
mapping. We hope to address higher dimensions and the question of extrapolation
in subsequent work. Some comments on extrapolation, which appears in our context
as an error correction of \Xp with respect to \XInf,  are contained in our
Discussion (\sect{sec:discussion}).

\section{Time-and-space transformations of random walks}
\label{sec:TwoClocks}

\begin{figure}[htb]
\begin{center}
\includegraphics[width=16cm]{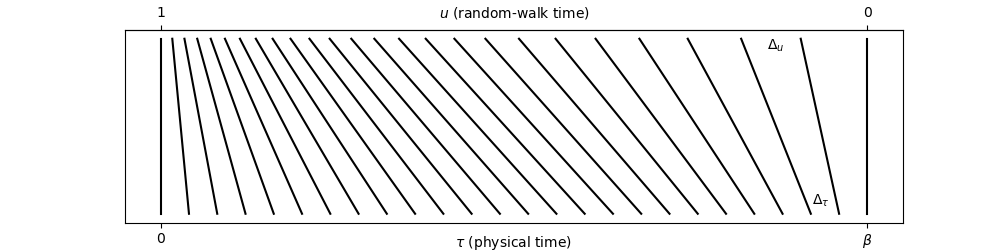}
\end{center}
\caption{Transformation $\Delta_u = \Delta_\tau / (\sigmazero ^2 a a')$ (see
\sect{sec:ExactMapping}) that, together with the transformation
(\sect{sec:ExactMapping}) between the random numbers $\gamma$ of
\progn{HBK-backward} and $B_u$ of \progn{U-backward}, yields identical paths in
both clocks. \progg{U-backward} approximates the continuum random walk
with a tiny  $\Delta_u$.}
\label{fig:TwoClocks}
\end{figure}

For a Gaussian target distribution $\pizero$, we present in this section
the affine transformation $(x,\tau) \to (B, u)$  of
the path in \tautime $\tau$ of the \pInf limit path
into an unbiased random walk in \utime $u$
(see \sect{sec:AffineMapping} and \fig{fig:TwoClocks}). We thus justify \prog{U-backward}.
In \sect{sec:ExactMapping}, we present the exact mapping between the two clocks
at finite time steps. Finally, in \sect{sec:NonGaussianClocks}, we discuss
what remains of the affine mapping in the case of non-Gaussian target
distributions.

\subsection{Affine path mapping for a Gaussian target distribution}
\label{sec:AffineMapping}
We consider a continuous-time \XInf path between
$\xzero \sim \pizero $ at \tautime  $\tau = 0$ and a
reference position $x_\beta$. Such a path is not intrinsically
directed. It may result from the backward construction of
\prog{HBK-backward} in the limit $p\to \infty$, but also from the symmetric
construction (Alg. 2 of \cite{holtzman2026}, with $\xzero \sim \pizero$).
It is well understood that constrained Lévy paths can be obtained
from unconstrained paths through an affine transformation (see
\cite[Alg. 3.13]{SMAC}). In the present case, the transformation is as follows:
\begin{equation}
\begin{gathered}
q=\tau/\beta,\qquad \lambda=\beta/\sigmazero^2,\qquad
 a(q)=1+(\lambda-1)q,\\
u(q, \lambda)=\frac{1-q}{a(q)},\qquad
T(q, \lambda)=\log\frac{a(q)}{\lambda q}=-\logc{1-u(q)}.
\end{gathered}
\label{equ:clockdefs}
\end{equation}
The quantities $a$, $u$ and $T$ depend on both $q$ and $\lambda$. Since
$\lambda=\beta/\sigmazero^2$ is fixed by $\sigmazero$ and $\beta$, we
write $a(q)$, $u(q)$ and $T(q)$ whenever only $q$ varies.
Thus, the \utime $u$ increases from zero (for $\tau=\beta$) to one (for
$\tau = 0$), while
the \logtime
$T$ increases from zero (for $\tau = \beta$) to
infinity (for $\tau =  0$). We notice that
$\dd{u}/\dd{\tau}= -1/ \glc \sigmazero^2a(q)^2 \grc$.
The Gaussian \pInf limit path has the representation
\begin{equation}
\XInf_\tau=q x_\beta+\sigmazero a(q)B_{u(q)}.
\label{equ:AffinePath}
\end{equation}

\subsection{Exact pathwise mapping at finite time step size}
\label{sec:ExactMapping}

We now consider the transformation between the \tautime $\tau$ and the \utime
$u$  for finite $\Deltau$.
Let $\tau'=\tau-\Deltau$, $q'=\tau'/\beta$, $a'=a(q')$, and
$\eta_\tau=\sqrt{\Deltau(1-\Deltau/\tau)}\,\gamma_\tau$ be the original
increment in
\progn{HBK-backward}. The algebraic transform accumulates
$\eta_\tau/[\sigmazero a(q')]$ and reproduces that discrete path exactly
(see \eq{equ:discretedict}). This transformed walk is
underscaled at finite $\Deltau$. Exact Gaussian transition sampling instead
requires variance $\Deltau a(q')/a(q)$, which gives Brownian increment
variance $\Delta u$. The derivation and both precise formulas are in
\cref{app:stepdictionary}. Thus exact pathwise remapping does not assert
that the original finite-step scheme has the exact continuum path law.
For simplicity, we may consider  a random walk $\BCAL$
that, for all intents and purposes, is continuous, with a very small $\Delta
u$. The transformed path \XInf is then distributed according to
\eq{equ:Fundamental2} in the limit $\Deltau \to 0$.

\subsection{Mapping for non-Gaussian targets}
\label{sec:NonGaussianClocks}
The HBK backward construction also applies to non-Gaussian
target distributions. With a fixed scale $\sigma$ in place of $\sigmazero$, the
same change of
position and time gives a diffusion with unit noise coefficient, but its drift
generally remains; it vanishes identically only for the target
$\NCAL(0,\sigma^2)$, leaving the unbiased random walk used above. With this
transformation held fixed, replacing the target by its empirical law changes
only the drift.

The backward construction of \prog{HBK-backward} clearly does not rely on a
Gaussian target.
Let $K_\tau$ be the heat kernel on $\R^d$, let $x_0\sim\pizero$, and fix
$x_\beta$. Its marginal path law is the mixture
\begin{equation}\label{equ:bridgeid}
\XInf_\tau\stackrel{\mathrm{law}}{=}
(1-\tau/\beta)x_0+(\tau/\beta)x_\beta+B^0_\tau,
\qquad 0\le\tau\le\beta,
\end{equation}
where $B^0$ is an independent bridge from zero to zero. This identity for
one path law does not couple a finite-$p$ path and a \pInf path through the
same $B^0$. Conditioning on $\XInf_\tau=x$ weights $y$ by
\begin{equation}\label{equ:weightratio}
\frac{K_\tau(y,x)}{K_\beta(y,x_\beta)}=
\left(\frac\beta\tau\right)^{d/2}
\exp\left[-\frac{|x-y|^2}{2\tau}
+\frac{|x_\beta-y|^2}{2\beta}\right].
\end{equation}
The prefactor cancels in the posterior mean.

Under the integrability hypotheses used below, in one dimension choose a fixed scale $\sigma>0$ and apply
\eq{equ:clockdefs} with $\sigmazero$ replaced by $\sigma$. Put
$\nu=\mathcal L(x_0/\sigma)$ and
$\mathsf Z_u=(\XInf_{\beta q}-qx_\beta)/(\sigma a(q))$.
Define
\[
R_u(y;z)=\frac{\mathrm d\NCAL(z,1-u)}{\mathrm d\NCAL(0,1)}(y),\qquad
\widetilde m(z,u)=\frac{\int yR_u(y;z)\nu(\dd y)}
{\int R_u(y;z)\nu(\dd y)}.
\]
Time change and It\^o's formula give
\begin{equation}\label{equ:nongaussianclock}
\dd\mathsf Z_u=\frac{\widetilde m(\mathsf Z_u,u)-\mathsf Z_u}{1-u}\dd u
+\dd B_u,\qquad \mathsf Z_0=0.
\end{equation}
Indeed, if $\GCAL$ is the original diffusion driver in increasing
backward elapsed time, then
\[
B_u=\int_0^{\beta(1-q(u))}\frac{\dd \GCAL_s}
{\sigma a(1-s/\beta)},\qquad \langle B\rangle_u=u.
\]
This deterministic stochastic-integral transform is the same for finite-$p$
and \pInf paths; replacing $\nu$ by its empirical law changes only the
drift. For $\nu=\NCAL(0,1)$, $\widetilde m(z,u)=z$ and the drift vanishes.
For other targets it generally remains. Equivalently,
$\mathsf Z_u\stackrel{\mathrm{law}}{=}uV+b^0_u$ with $V\sim\nu$ independent
of a standard bridge $b^0$ on $[0,1]$. \progg{U-backward} for a
Gaussian target without
this drift is not a non-Gaussian sampler.

\section{Path convergence: Rescaled path differences $\Xi$}
\label{sec:StoryXi}

In this section, we analyze the convergence of paths $\Xp$ towards $\XInf$
already illustrated in \sect{sec:Introduction}. This convergence is
stable~\cite{hauslerluschgy2015}, in the sense described in \sect{sec:Content}.
We first consider a strip $[\tau_0, \beta]$, with $0<\tau_0<\beta$ that remains
fixed for \pInf. In that fixed strip, we prove a general stable convergence
theorem for a sub-Gaussian class of target probability distributions
(\sect{sec:GeneralTargetConvergence}). We then specify this theorem for the case
of a Gaussian target distribution (\sect{sec:GaussianSpec}), before proving a
more general convergence theorem in the full strip $\tau \in [0,\beta]$ for a
smooth class of probability distributions (\sect{sec:FullInterval}).

\subsection{General target distribution: stable fixed-strip theorem}
\label{sec:GeneralTargetConvergence}

We first treat a general sub-Gaussian target law, specializing to the Gaussian
$\pizero$ in \sect{sec:GaussianSpec}. Let $\pizero$ be a
probability law on $\R$ and suppose that, for some $\eta>0$,
\begin{equation}
\label{equ:subgauss}
\int_{\R}\expb{\eta|y|^2} \pizero(\dd y)<\infty.
\end{equation}
Fix $\beta>0$ and $x_\beta\in\R$. For $0<\tau\le\beta$, put
\begin{align}
w_{x,\tau}(y)&=\expb{-\frac{|x-y|^2}{2\tau}+\frac{|x_\beta-y|^2}{2\beta}},
& b(x,\tau)&=\int w_{x,\tau}(y)\,\pizero(\dd y),\label{equ:wb}\\
m(x,\tau)&=\frac{\int y\,w_{x,\tau}(y)\,\pizero(\dd y)}{b(x,\tau)},
& v(x,\tau)&=\frac{m(x,\tau)-x}{\tau},\label{equ:mv}
\end{align}
and define the influence function
\begin{equation}\label{equ:hdef}
h_{x,\tau}(y)=w_{x,\tau}(y)\glc y-m(x,\tau) \grc.
\end{equation}
For independent
patterns $x_0^1,\dots,x_0^p$ with law $\pizero$, replace in \eq{equ:mv}
the target distribution
$\pizero$ by the empirical
law $\pizerop$ of
\eq{equ:EmpiricalDistribution} to obtain $m_p$, and set
$v_p=(m_p-x)/\tau$. Exactly,
\[
m_p-m=\frac{\sum_{\mu}h_{x,\tau}(x_0^{\mu})}{\sum_{\mu}w_{x,\tau}(x_0^{\mu})},
\]
where $\int h_{x,\tau}\,\dd\pizero=0$ and the denominator divided by $p$ tends to $b(x,\tau)$;
to first order, $m_p-m$ is the empirical average of $h_{x,\tau}$ divided by
$b(x,\tau)$, which is where the forcing $G/(\tau b)$ below comes from. The patterns are independent of the diffusion noise
$\GCAL$, and the two paths use
that same noise:
\begin{equation}\label{equ:paths}
\begin{aligned}
\Xp_\tau&=x_\beta+\int_\tau^\beta v_p(\Xp_r,r)\,\dd r+\GCAL_{\beta-\tau},\\
X_\tau=\XInf_\tau&=x_\beta+\int_\tau^\beta v(X_r,r)\,\dd r+\GCAL_{\beta-\tau}.
\end{aligned}
\end{equation}
Here, in continuous time, $\GCAL$ is the Brownian
motion in elapsed time $\beta-\tau$ obtained as the limit of the accumulated
scaled Gaussian draws of the noise; we keep the same letter, and $\GCAL_s$
denotes this Brownian motion at elapsed time $s$, not a single draw $\gamma_s$.
In the language of score-based generative models, the drifts are scores:
$v(x,\tau)=(m(x,\tau)-x)/\tau=\partial_x\log b(x,\tau)$ is the score of the law
$\pizero$, reweighted by the factor $e^{|x_\beta-y|^2/(2\beta)}$ of
\eq{equ:wb} and smoothed by a Gaussian of variance $\tau$, and $v_p$ is the
same object for the empirical law $\pizerop$. The drift
$v_p$ is what a network produces if it learns exactly the score of the patterns,
reweighted by the same factor; without the reweighting, as $\beta\to\infty$, it is
the usual score. Then the backward path returns to one of the patterns
(see \sect{sec:Introduction}); $v$ is the object that training is meant to
approximate. No network is trained in this paper; $\Xp-\XInf$ measures, on
paths driven by the same noise, the difference between the two drifts.
On every strip $[\tau_0,\beta]$, differentiating the exponentially tilted
integrals is justified by \eq{equ:subgauss}. The
cumulant of each tilted law is convex and bounded above quadratically in its
linear tilt; the convex
secant inequality therefore gives $|m(x,\tau)|\le C_{\tau_0}(1+|x|)$, uniformly
on the strip. Thus $v$ is locally
smooth with linear growth. For the empirical law, $|m_p(x,\tau)|\le\max_{\mu}|x_0^{\mu}|$,
because it is a convex
combination of the patterns. Time reversal and the standard
local-Lipschitz/linear-growth criterion
now give unique nonexplosive strong solutions to \eq{equ:paths}.

The measurability lemma for an isonormal field evaluated at a random path, and
the localization proof below, are given in the appendix.

\begin{theorem}[Identical-diffusion-noise limit for a
general target distribution]
\label{thm:fixedstrip}
Under \eq{equ:subgauss}, for every fixed $0<\tau_0<\beta$,
\begin{equation}\label{equ:fixedstriplimit}
\sqrt{p}\,\glb \Xp-\XInf \grb \Longrightarrow_{\st}\Xi\quad\text{in
}C^1([\tau_0,\beta]),
\end{equation}
stably with respect to $\GCAL$. More explicitly, let $\mathcal{W}$
be one isonormal process over
 $L^2(\pizero)$, independent of that driver, that is, a centered Gaussian linear
map $f\mapsto\mathcal{W}(f)$ with $\E[\mathcal{W}(f)\mathcal{W}(g)]=\langle
f,g\rangle_{L^2(\pizero)}$, and define, using the same
$\mathcal{W}$ for all indices,
\[
G(x,\tau)=\mathcal{W}(h_{x,\tau}).
\]
On localized compact sets $(x,\tau)\mapsto h_{x,\tau}$ is Lipschitz into
$L^2(\pizero)$; \cref{lem:isonormal} and conditional Kolmogorov therefore give
a jointly measurable continuous version of $G$ and make $G(X_\tau,\tau)$
unambiguous. Set
\begin{equation*}
A(\tau)=D_xv(X_\tau,\tau),\qquad
\partial_\tau\Phi(\tau,r)=-A(\tau)\Phi(\tau,r),\quad \Phi(r,r)=1.
\end{equation*}
Then
\begin{equation}\label{equ:Xidef}
\Xi_\tau=\int_\tau^\beta\Phi(\tau,r)\,\frac{G(X_r,r)}{r\,b(X_r,r)}\dd r.
\end{equation}
Moreover, for almost every Gaussian noise $\GCAL$,
\begin{equation*}
\sqrt{p} \glc \Xp(\GCAL) -\XInf(\GCAL) \grc \Longrightarrow \Xi(\GCAL) \quad
\text{in }  C^1([\tau_0,\beta]).
\end{equation*}
Here a quantity is driver-measurable if it is a function of the noise $\GCAL$
alone, not of the patterns.
The limit
$\Xi(\GCAL)$
of the rescaled fluctuation
$\Xip(\XCALp, \GCAL)$ is a centered Gaussian. With
\begin{equation*}
C_X(r,s)=\int h_{X_r,r}(y)h_{X_s,s}(y)\,\pizero(\dd y),
\end{equation*}
its conditional covariance is
\begin{equation}\label{equ:condcov}
\Cov(\Xi_\tau,\Xi_\upsilon\mid X)=\int_\tau^\beta\int_\upsilon^\beta
\frac{\Phi(\tau,r)\,C_X(r,s)\,\Phi(\upsilon,s)}{rs\,b(X_r,r)\,b(X_s
,s)}\dd r\dd s.
\end{equation}
\end{theorem}
Thus, for any sub-Gaussian target, even one made only of Dirac delta functions,
the limiting rescaled fluctuations on each fixed strip, for paths driven by
an identical diffusion noise $\GCAL$, are Gaussian once $\GCAL$ is given.
For a target on $\R^d$ the statement and its proof are the same with
vector-valued quantities: $x_\beta\in\R^d$, $\GCAL$ is a $d$-dimensional
Brownian motion, $h_{x,\tau}$ and $G$ take values in $\R^d$, $A=D_xv$ and
$\Phi$ are $d\times d$ matrices with $\Phi(r,r)=I_d$, the second factors in
$C_X$ and \eq{equ:condcov} carry a transpose, and the parameter mesh in the
proof is $(d+1)$-dimensional.

\quot{Stably} means that the convergence holds jointly with the noise: for
every bounded driver-measurable $Z$ and every bounded continuous $f$,
$\E[Z f(\sqrt{p}(\Xp - \XInf))]\to\E[Z f(\Xi)]$.
The population path $\XInf$ is almost surely continuous.

The process $\mathcal{W}$ is what remains of the patterns as $p\to\infty$: for
every $f\in L^2(\pizero)$ with $\pizero f=0$, $\mathcal{W}(f)$ is the limit in law of
$p^{-1/2}\sum_{\mu\le p}f(x_0^{\mu})$, the central limit theorem, jointly for every
finite collection of such $f$. The indices
$h_{x,\tau}$ of \eq{equ:hdef} are of this kind, since $\pizero h_{x,\tau}=0$.

\begin{remark}[Scope of the fixed-strip theorem]
\label{rem:scope}
The lower endpoint $\tau_0$ is fixed before $p\to\infty$; the theorem does not
cover $\tau_0=\tau_0(p)\downarrow0$. Some tail
condition is essential, since at $\tau=\beta$ the derivative already contains
the ordinary sample-mean fluctuation.
\end{remark}
No further assumption on $\XInf$ is needed. Differentiating
\eq{equ:Xidef} with $\partial_\tau\Phi=-A\Phi$ gives, almost surely,
$\Xi'_\tau=-A(\tau)\Xi_\tau-G(X_\tau,\tau)/[\tau\,b(X_\tau,\tau)]$, whose
right-hand side is continuous on $[\tau_0,\beta]$. So $\Xi$ is $C^1$ there,
although $\XInf$ is almost surely nowhere differentiable.

\subsection{Gaussian target distribution $\pizero$: stable convergence, heavy
tails}
\label{sec:GaussianSpec}
Fix $\beta>0$, a reference endpoint $\xbeta$, and iid patterns
$\XCALp = \SET{x_0^1  \TO x_0^p} \sim\NCAL(0,\sigmazero^2)$. For
$0<\tau\le\beta$, set
\begin{equation}
w(y;x,\tau)=\exp\left[-\frac{(x-y)^2}{2\tau}+\frac{(x_\beta-y)^2}{2\beta}\right]
,\qquad
m_p(x,\tau)=\frac{\sum_{\mu=1}^{p}x_0^{\mu}\,w(x_0^{\mu};x,\tau)}{\sum_{\mu=1}^{p}w(x_0^{\mu};x,\tau)}.
\label{equ:gaussw}
\end{equation}
The paths \Xp and \XInf are driven by the same noise $\GCAL$:
\begin{equation}\label{equ:gausspath}
\Xp_\tau=x_\beta+\int_\tau^\beta\frac{m_p(\Xp_r,r)-\Xp_r}{r}\dd
r+\GCAL_{\beta-\tau},
\end{equation}
with $\XInf$ obtained by replacing $m_p$ by
$m_\infty(x,\tau)=\int y\,w(y;x,\tau)\,\pizero(\dd y)\big/\int w(y;x,\tau)\,\pizero(\dd y)$. Writing $s=\sigmazero^2$,
$\kappa=s^{-1}-\beta^{-1}$, and $g(\tau)=1+\kappa\tau$, direct Gaussian
completion gives
\begin{equation}\label{equ:gaussmoments}
m_\infty(x,\tau)=\frac{x-(\tau/\beta)x_\beta}{g(\tau)},\qquad
\Cov(\XInf_\tau,\XInf_{\tau'})=s\,\frac{g(\tau)(\beta-\tau')}
{\beta},\quad \tau\le\tau'.
\end{equation}

The path $\XInf$ is defined directly, with the empirical averages over $\XCALp$ replaced by
expectations under $\pizero$; it is also the limit of $\Xp$ driven by the same noise.
For the same noise $\GCAL$, $\Xp(\GCAL)$ converges in probability to $\XInf(\GCAL)$, the
difference being of order $p^{-1/2}$ in probability on every strip $[\tau_0,\beta]$
(\cref{thm:fixedstrip}).
What is new for the Gaussian target is that everything in \eq{equ:Xidef} is explicit: the propagator is
$\Phi(\tau,r)=g(\tau)/g(r)$, and the covariance of $G$ is given below.

Define $b(x,\tau)=\int w(y;x,\tau)\,\pizero(\dd y)$. The general isonormal field in
\cref{thm:fixedstrip} specializes to a scalar
field $G$ with covariance
\begin{equation}\label{equ:scalarcov}
\E[G(x,\tau)G(x',\tau')]=\int w(y;x,\tau)w(y;x',\tau')\{y-m_\infty(x,\tau)\}\{
y-m_\infty(x',\tau')\}\,\pizero(\dd y).
\end{equation}

\begin{corollary}[Stable convergence under identical diffusion noise for
Gaussian $\pizero$]
\label{cor:gauss}
For every fixed $0<\tau_0<\beta$,
\begin{equation}
\sqrt{p}\,(\Xp - \XInf)\Longrightarrow_{\st}\Xi\quad\text{in
}C^1([\tau_0,\beta]),
\end{equation}
stably with respect to \XInf, where
\begin{equation}
\Xi_\tau=g(\tau)\int_\tau^\beta\frac{G(\XInf_r,r)}{g(r)\,r\,
b(\XInf_r,r)}\dd r.
\label{equ:Xigauss}
\end{equation}
Conditionally on \XInf, that is, on $\GCAL$, $\Xi(\GCAL)$ is a
centered Gaussian. Unconditionally, for $0<\tau<\beta$, it is a non-degenerate (\cref{rem:nondegenerate}) centered Gaussian mixture with heavy tails.
\end{corollary}

\begin{proof}
Apply \cref{thm:fixedstrip} with $\pizero=\mathcal{N}(0,\sigmazero^2)$.
From
\eq{equ:gaussmoments}, the population velocity has
derivative $D_xv(x,\tau)=-\kappa/g(\tau)$, so the scalar propagator in
\eq{equ:Xidef} is $\Phi(\tau,r)=g(\tau)/g(r)$. Substitution
gives \eq{equ:Xigauss}. The conditional law and stable convergence are
inherited from the general theorem; the
conditional variance is nonconstant, as made explicit in
\sect{sec:intermittency}. For $\tau<\beta$ it is also positive: by
\cref{thm:hermite} it is at least $\sigmazero^2a(q)^2u(q)^2$, the contribution
of $n=1$ alone. It is also random and unbounded, already through the $n=2$ term,
whose coefficient $A_2=\sqrt{2}\int_0^{u(q)}B_s\dd s$ is Gaussian with variance
$2u(q)^3/3>0$; this is what makes the mixture differ
from a single Gaussian and gives it tails heavier than Gaussian.
\end{proof}

\begin{remark}[Non-degeneracy]\label{rem:nondegenerate}
A centered Gaussian mixture is called non-degenerate if, for almost every
value of the mixing variable, the Gaussian component has strictly positive
variance. Here the mixing variable is the path $\XInf$, and the claim is that
$\operatorname{Var}(\Xi_\tau\mid X)>0$ for every path when $0<\tau<\beta$. The
law of $\Xi_\tau$ then has no point mass at $0$ and has a density, since it is
an average of Gaussian densities. The reason is visible in
\eq{equ:condcov}: with $k(r)=\Phi(\tau,r)/(r\,b(X_r,r))>0$,
\[
\operatorname{Var}(\Xi_\tau\mid X)=\int\Bigl(\int_\tau^\beta k(r)\,
h_{X_r,r}(y)\dd r\Bigr)^2\pizero(\dd y),
\]
the $L^2(\pizero)$ norm of $F(y)=\int_\tau^\beta k(r)h_{X_r,r}(y)\dd r$. By
\eq{equ:wb}, $h_{x,r}(y)=w_{x,r}(y)\{y-m(x,r)\}$ with $w_{x,r}>0$. On the
compact interval $[\tau,\beta]$ the posterior mean $m(X_r,r)$ is bounded, so
for all $y$ above its maximum every integrand is positive and $F(y)>0$. For the
Gaussian target this half-line has positive $\pizero$-measure, so the variance
is strictly positive; the proof above gives the explicit lower bound
$\sigmazero^2a(q)^2u(q)^2$. The same argument applies to any target whose
support is unbounded above or below. The mixture is non-degenerate in a second
sense as well: it is not a single Gaussian, because the conditional variance is
itself random, already through the $n=2$ term of \cref{thm:hermite}, as the
proof above shows.
\end{remark}

For the Gaussian target, $\E|\Xi_0/\sigmazero|^r$ is finite exactly for
$-1<r<2$ (\cref{thm:endpoint}), and $\Prob(|\Xi_0|>\sigmazero x)\sim
1/(x^2\log x)$ as $x\to\infty$ (\cref{thm:tail}): $\Xi_0$ has a finite
mean but an infinite variance.
Because $\Xi_0$ is a mixture of centered Gaussians, its density is symmetric
and decreasing in $|x|$, and the monotone density theorem turns the tail into
the density asymptotic $1/(|x|^3\log|x|)$ for $\Xi_0/\sigmazero$. At every
fixed $\tau>0$ the variance is finite; it is given after \cref{thm:hermite}.
At fixed $\tau>0$ the tail is a power law, $\Prob(|\Xi_\tau|>x)=x^{-\theta(q)+o(1)}$ with
$\theta(q)=2+\lambda q/(1-q)$, so that the density of $\Xi_\tau^2$ decays as
$(\Xi^2)^{-1-\theta(q)/2+o(1)}$ (equivalently, the density of $\Xi_\tau$ as
$x^{-\theta(q)-1+o(1)}$); $\theta\to2$ as $\tau\to0$.
In contrast, for finite $p$, the distribution of rescaled differences
$\Xip_\tau$ has finite moments of all orders. In $\Prob(|\Xip_\tau|>\sigmazero
x)$, the limits $x\to \infty$ and $1/\sqrt{p} \to 0$ do not commute.

\subsection{Full-interval convergence}
\label{sec:FullInterval}
\Cref{thm:fixedstrip} controls the fluctuation and its derivative away from
$\tau=0$. For a one-dimensional target with a positive $C^2$ density on an open set of
full mass and an exponential moment, the next theorem
controls the fluctuation itself up to $\tau=0$, but not its derivative.
Where both theorems apply, the limit is the same $\Xi$.

\begin{theorem}[Full-interval convergence]\label{thm:FullInterval}
In dimension one, suppose $\pizero(\dd y)=\rho(y)\dd y$.
Assume an open $U$ has full target mass, $\rho>0$ on $U$ and $\rho\in C^2(U)$,
and $\int e^{c_{\exp}|y|}\rho(y)\dd y<\infty$ for some $c_{\exp}>0$.
Give the finite-$p$ and \pInf limit bridge-mixture diffusions, driven by identical
diffusion noise, their measurable
continuous endpoints, and set
\begin{equation*}
\Xip_\tau=\sqrt{p}\,\glb \Xp_\tau-\XInf_\tau\grb,\qquad 0\le \tau\le\beta.
\end{equation*}
Then, stably with respect to $\GCAL$,
\begin{equation}\label{equ:fullint}
\Xip\Longrightarrow_{\st}\Xi\quad\text{in }C([0,\beta]).
\end{equation}
Equivalently, the joint convergence $(\XInf,\Xip)\Rightarrow(\XInf,\Xi)$
holds in the product path space. In particular,
\begin{equation}
\label{equ:endpointconv}
\sqrt{p}\,\glb \Xp_0-\XInf_0\grb \Longrightarrow_{\st}\Xi_0.
\end{equation}
No convergence of endpoint moments is asserted. Write $(S_af)(t)=f(t\vee a)$ for
constant extension: $S_af$ equals
$f$ on $[a,\beta]$ and stays at the value $f(a)$ below $a$. Quantitatively,
if $\tau_p\downarrow0$ and
\begin{equation}
\label{equ:ratecond}
\frac{\sqrt{p\sqrt{\tau_p/\beta}}}{1+\log(\beta/\tau_p)}\longrightarrow\infty,
\end{equation}
then $S_{\tau_p}\Xip\Rightarrow_{\st}\Xi$ in $C([0,\beta])$.
Here $\tau_p$ is a time, depending on $p$, below which the path is frozen. At time
$\tau$ the weight $w_{x,\tau}$ is carried by the patterns within distance of
order $\sqrt{\tau}$ of the path, of order $p\sqrt{\tau}$ times the target density there, that
is, $p\sqrt{\tau/\beta}$ up to a factor depending on $\lambda$ (in dimension one).
Condition \eq{equ:ratecond} asks that this number at $\tau=\tau_p$ grow faster than
$\{1+\log(\beta/\tau_p)\}^2$: the limits $\tau\to0$ and \pInf are taken together so
that the path never resolves a single pattern.
Once
\eq{equ:fullint} is known, the same constant-extension conclusion holds
for every deterministic $a_p\downarrow0$, without a rate condition.
\end{theorem}
Compared with \cref{thm:fixedstrip}, Dirac delta functions are now excluded,
and an
exponential moment replaces the Gaussian one, so algebraic tails are still
excluded; $U$ may be unbounded or disconnected ($U=\R$ for the Gaussian). In
\eq{equ:ratecond}, $\tau_p$ is a cutoff that may go to zero as $p$ grows. For
small $\tau$ the weight averages over patterns in a window of width of order
$\sqrt{\tau}$; with $\sqrt{\beta}$ as the unit of length, $p\sqrt{\tau/\beta}$
counts the patterns in such a window up to the local density of the target,
and \eq{equ:ratecond} asks that this number stay much larger than
$\log^2(\beta/\tau_p)$: down to $\tau_p$, the empirical average is still an
average over many patterns.

The convergence in \eq{equ:fullint} is stable convergence in law, with
respect to $\GCAL$, of random continuous functions on $[0,\beta]$. To speak of such a limit one has to say
when two functions count as close, that is, fix a topology on the space of
paths. Here the space is $C([0,\beta])$ with the supremum norm, not the
$C^1$ norm used on the fixed strips of \cref{thm:fixedstrip}: two paths
are close when their largest separation over the whole interval, endpoint
included, is small. Its proof uses
localized shrinking-window estimates and a separate continuous-endpoint
argument; all details and the consistency of the two limiting constructions
are in \cref{app:FullInterval}. For the Gaussian target the limit is not
differentiable at $\tau=0$ (\cref{thm:endpoint,thm:LIL}).

\section{Space-time-Hermite expansion of asymptotic path differences $\Xi$}
\label{sec:HermiteExpansion}

As already discussed in \sect{sec:AffineMapping}, for \eq{equ:AffinePath}, the
driftful random
path $\XInf$, in the \tautime $\tau$, is for a Gaussian target distribution
$\pizero$  an unbiased random walk in disguise.
In the present section, we first discuss the general setting of this
universality, which extends to the finite-$p$ fluctuations, as expressed in
$\Xi$, which is also universal under the same rescaling
(\sect{sec:JointGaussian}). We then derive the space--time Hermite expansion
for the rescaled difference $\Xi$, thus justifying \prog{sample-Xi}
(\sect{sec:hermitesampling}). We conclude this section with some remarks on the
Hermite expansion for non-Gaussian target distributions
(\sect{sec:NonGaussianHermite}).

\subsection{Universal joint representation for Gaussian target distribution}
\label{sec:JointGaussian}\label{sec:universal}

The theorem below says, jointly in law, that the affine transformation of
\sect{sec:AffineMapping} also normalizes the limiting sampling error: the
population path, shifted by $qx_\beta$ and divided by $\sigmazero a(q)$, is the
walk $\BCAL$ in the clock $u(q)$, and the fluctuation $\Xi$, divided by the same
factor, is a parameter-free functional $Z_{T(q)}$, defined below, of that walk
and of the independent Gaussian coordinates $\xi_n$. Thus $x_\beta$ drops out,
and $\beta$ and $\sigmazero$ enter only through $\lambda$ in the clocks.

Recall the clocks in \eq{equ:clockdefs}. In \eq{equ:Xigauss}, errors in the
weighted mean are propagated along \XInf and accumulated in time from $\beta$
back to $\tau$. Below, this integral is written in the clock $T=-\log(1-u)$.
Let $\varphi(\dd y)=\phi(y)\dd y$ be standard Gaussian measure, where
$\phi(y)=(2\pi)^{-1/2}e^{-y^2/2}$, and $\BCAL=\{B_u:0\le u\le1\}$ a standard
Brownian motion, whose values on the grid form the \RW of
\eq{equ:BrownianEnvironment}. Let $\mathcal{W}$ be an isonormal
Gaussian process over $L^2(\varphi)$, independent of $\BCAL$: it is a centered
Gaussian linear map with $\E[\mathcal{W}(f)\mathcal{W}(g)]=\langle
f,g\rangle_{L^2(\varphi)}$.
In the Hermite basis below, its coordinates are exactly the independent
Gaussians $\xi_n$ supplied to \progn{sample-Xi}; $\mathcal{W}$ is not the
diffusion noise $\GCAL$. Define
\begin{align}
\widehat{X}_T&=B_{1-e^{-T}},\label{equ:Xhat}\\
R_T(y;x)&=\frac{\mathrm{d}\mathcal{N}(x,e^{-T})}{\mathrm{d}\mathcal{N}(0,1)}(y)
=e^{T/2}\exp\left[-\frac{e^T-1}{2}y^2+e^Txy-\frac{e^Tx^2}{2}\right],\label{equ:RT}\\
H_T(y)&=R_T(y;\widehat{X}_T)(y-\widehat{X}_T),\qquad
F_T=\int_0^TH_t\dd t,\qquad Z_T=\mathcal{W}(F_T).\label{equ:HFZ}
\end{align}
The same $(B,\mathcal{W})$ is used for all $T$; \cref{lem:isonormal} gives
$\mathcal{W}(F_T)$ meaning at these $B$-measurable random indices.
Here $R_T(y;x)$ is the bridge weight of a pattern at $y$, normalized to average
one under the target, when the normalized \pInf\ limit coordinate is $x$. For a
fixed path $B$, $F_T$ is a fixed function of $y$: the deviation $y-\widehat{X}_t$,
weighted by $R_t(y;\widehat{X}_t)$, accumulated from $t=0$ to $t=T$. Given $B$,
the process $Z_T$ is therefore centered Gaussian, with covariance
$\langle F_S,F_T\rangle_{L^2(\varphi)}$ by \eq{equ:isonormalmoments}.
In words, the theorem below says two things. First, after the change of time and
scale of \eq{equ:clockdefs}, the \pInf limit path \XInf, centered by $qx_\beta$, is the random walk
$\BCAL$, as in \sect{sec:AffineMapping}. Second, the same change of time and scale
turns the asymptotic difference $\Xi$ of \Xp and \XInf into $Z$, the
accumulated pattern deviations defined above, at every $\tau>0$. Both identities
hold in law, jointly, not path by path. The
factor $a$ and the clocks $u$ and $T$ depend on $q=\tau/\beta$ and on
$\lambda=\beta/\sigmazero^2$, the ratio of the two squared lengths of the problem;
after the rescaling no parameter is left.

\begin{theorem}[Joint universal representation]
\label{thm:universal}
As random elements of $C_{\mathrm{loc}}((0,1])\times C_{\mathrm{loc}}((0,1])$,
\begin{equation}
\left(\frac{\XInf_{\beta q}-qx_\beta}{\sigmazero a(q)},\
\frac{\Xi_{\beta q}}{\sigmazero a(q)}\right)_{0<q\le1}
\stackrel{\mathrm{law}}{=}\big(B_{u(q)},\,Z_{T(q)}\big)_{0<q\le1}.
\label{equ:jointrep}
\end{equation}
The unbiased random walk $B$ on the right is the same one used in the random
indices $F_T$. In particular,
$\Xi_\tau/\sigmazero\stackrel{\mathrm{law}}{=}a(q)Z_{T(q)}$. The
process $Z$ is independent of $\lambda,\beta,\sigmazero$, and $x_\beta$; model
dependence is
carried by the deterministic \logtime $T(q,\lambda)$ of
\eq{equ:clockdefs}, at which $Z$ is read, and by the amplitude
$\sigmazero a(q)$. (The first component is read at $u(q)=1-e^{-T(q)}$, so both
components run on the same clock.)
\end{theorem}

\noindent The proof is in \cref{app:universal-proof}.

We henceforth work on this canonical product extension. The continuous endpoint
constructed below then satisfies $B_1=\XInf_0/\sigmazero$.

\subsection{Space--time Hermite expansion and whole-path sampling}
\label{sec:hermitesampling}

Let $\mathrm{He}_n$ be the probabilists' Hermite polynomial and
$\psi_n(y)=\mathrm{He}_n(y)/\sqrt{n!}$, so $(\psi_n)_{n\ge0}$ is an orthonormal
basis of $L^2(\varphi)$. We recall that $\psi_0(y) = 1$, $\psi_1(y) = y$,
$\psi_2(y) = \frac{1}{\sqrt{2}} (y^2 - 1)$, \etcp.
We define normalized space--time Hermite polynomials by
\begin{equation}
P_0(x,u)=1,\qquad P_1(x,u)=x,\qquad
\sqrt{n+1}\,P_{n+1}(x,u)=xP_n(x,u)-\sqrt{n}\,uP_{n-1}(x,u).
\label{equ:hermiterec}
\end{equation}
Equivalently, $P_n(x,u)=u^{n/2}\psi_n(x/\sqrt{u})$ for $u>0$, with its
polynomial extension at $u=0$. For $0\le U<1$, set
\begin{equation}
A_n(U)=\sqrt{n}\int_0^UP_{n-1}(B_u,u)\dd u,\qquad n\ge1,
\label{equ:Andef}
\end{equation}
and let $\xi_n=\mathcal{W}(\psi_n)$.

\paragraph{Why the expansion holds.}
Measure patterns in units of $\sigmazero$. In the limit $p\to\infty$ the path ends at
$B_1=\XInf_0/\sigmazero$, and $B_1$ has the target law. So, seen from the path
at clock $u$, the pattern it is heading for is distributed as $B_1$ given
$B_u$, a Gaussian of mean $B_u$ and variance $1-u$: the backward path is a
Brownian motion run towards its endpoint, and the endpoint is the pattern. The
bridge weight of a pattern $y$ at clock $u$, normalized to average one under the
target, is the density of this law relative to the target,
\[
\frac{e^{-(y-B_u)^2/(2(1-u))}}{\sqrt{1-u}\,e^{-y^2/2}}
=\sum_{n\ge0}P_n(B_u,u)\,\psi_n(y),
\]
because its $n$-th coefficient is $\E[\psi_n(B_1)\mid B_u]=P_n(B_u,u)$.
Hermite polynomials are the basis that does both jobs: they are orthonormal
under the Gaussian target, so the pattern coordinates become independent in the limit,
and averaging over the Brownian endpoint maps each $\psi_n$ to $P_n$ alone,
so modes do not mix. The
drift is $(m_p-x)/\tau$, and $m_p$ is $\sigmazero$ times the weighted mean of $y$. Replacing the target
by $p$ patterns changes it by $\delta m$, which to first order is $\sigmazero$
times the integral of $(y-B_u)$ times the weight against the difference between
the empirical measure of the patterns and the target. Multiplied by $\sqrt{p}$,
that difference has Hermite coordinates $\xi_n^{\{p\}}$ (computed by \progn{xp-to-xi}),
which converge in law to the independent Gaussians $\xi_n$.
Multiplying the weight by $y-B_u$ is the same as taking $1-u$ times its
derivative in $B_u$, and $\partial_xP_n(x,u)=\sqrt{n}\,P_{n-1}(x,u)$, so
\[
(y-B_u)\sum_{n\ge0}P_n(B_u,u)\,\psi_n(y)
=(1-u)\sum_{n\ge1}\sqrt{n}\,P_{n-1}(B_u,u)\,\psi_n(y),
\]
so, once the factor $1-u$ is absorbed by the change of clock below, mode $n$
pushes the path with strength $\sqrt{n}\,P_{n-1}(B_u,u)\,\xi_n$.
In the limit $p\to\infty$ the mean $m$ is affine in $x$ with slope $1/a$, and one backward
step, from $q$ to $q'<q$, multiplies a small difference of paths by $a(q')/a(q)$, so $\Xi/a$ does
not change between pushes. Hence $\Xi/(\sigmazero a)$ is the sum of all pushes
since the start, and adding them up in the clock $u$ gives $A_n$ of
\eq{equ:Andef}.

\begin{theorem}[Hermite expansion]\label{thm:hermite}
For every fixed $\tau>0$, equivalently $q>0$ or finite $T=T(q)$,
put $u_T=1-e^{-T}$. Jointly for every finite collection of such times,
\begin{equation}\label{equ:hermiteexp}
Z_T=\sum_{n=1}^\infty A_n(u_T)\xi_n,\qquad
\Xi_\tau=\sigmazero a(q)\sum_{n=1}^\infty A_n\glc u(q)\grc \xi_n.
\end{equation}
For every fixed finite $T$, the series converges in joint $L^2(B,\mathcal{W})$
and, for
almost every realization of the \RW $\BCAL$, in conditional $L^2(\mathcal{W}\mid
B)$ and almost surely in the
Gaussian coordinates $(\xi_n)$. The same coordinates are used at every time. For
$r=\min(U,V)$ and $s=\max(U,V)$,
\begin{align}
\E_BA_n(U)^2&=\frac{2U^{n+1}}{n+1},\label{equ:An2}\\
\E_B[A_n(U)A_n(V)]&=sr^n-\frac{n-1}{n+1}\,r^{n+1}.\label{equ:AnUV}
\end{align}
Define the canonical truncation
\[
\Xi^{[N]}_\tau=\sigmazero a(q)\sum_{n=1}^NA_n\glc u(q)\grc\xi_n.
\]
For each fixed $q\in(0,1]$, under this coupling,
\begin{equation}\label{equ:truncation}
\E\left|\Xi_\tau-\Xi^{[N]}_\tau\right|^2
=2\sigmazero^2a(q)^2\sum_{k=N+2}^\infty\frac{u(q)^k}{k}
\le\frac{2\sigmazero^2a(q)^2u(q)^{N+2}}{(N+2)(1-u(q))}.
\end{equation}
\end{theorem}

\noindent The proof is in \cref{app:hermite-proof}. The two moment formulas
follow by integrating
\[
\E_B[P_{n-1}(B_u,u)P_{n-1}(B_v,v)]=\min(u,v)^{n-1}
\]
twice in \eq{equ:Andef}. With $N=0$ and $\Xi^{[0]}_\tau=0$, \eq{equ:truncation} gives the
variance over both noise sources,
\[
\Var(\Xi_\tau)=2\sigmazero^2a(q)^2\sum_{k=2}^\infty\frac{u(q)^k}{k}
=2\sigmazero^2a(q)^2\gld -\logc{1-u(q)}-u(q) \grd.
\]

Set $D_T=\mathcal{W}(H_T)$. Only two sources of randomness enter: the random
walk $\BCAL$ of \eq{equ:BrownianEnvironment} and the independent Gaussians
$\xi_n$ collected by $\mathcal{W}$; $D$ is a scalar process built from both,
not a third noise.
In the Hermite coordinates of \cref{thm:hermite},
$D_T=(1-u_T)\sum_{n\ge1}\sqrt{n}\,P_{n-1}(B_{u_T},u_T)\,\xi_n$, the series
converging in mean square over the $\xi_n$ for almost every walk.
On every finite interval, $t\mapsto H_t$ is almost surely H\"older continuous
in $L^2(\varphi)$, because $H_t$ depends smoothly on $t$ and on $\widehat{X}_t$,
and the Brownian path is H\"older. So \cref{lem:isonormal} gives
$Z_T=\int_0^TD_t\dd t$ with $D$ continuous in $t$; hence $Z$ is $C^1$, with
derivative $D$.

\progg{sample-Xi} computes all requested times from cumulative sums that
approximate the integrals of \eq{equ:Andef}. For a fixed $U<1$, \eq{equ:An2}
gives the exact root-mean-square coefficient size
$\|A_n(U)\|_{L^2(B)}=\sqrt{2/(n+1)}\,U^{(n+1)/2}$. This is geometric decay
multiplied by $n^{-1/2}$; it is an averaged statement, not a deterministic bound
on every walk. For almost every fixed walk the coefficients are square summable
at positive time. The exact tail identity \eq{equ:truncation} separates mode
truncation from quadrature and finite-$p$ errors. At $U=1$, the sum of averaged
squared coefficients is harmonic and diverges, even though the endpoint exists
pathwise.

For the Gaussian target, we may also consider the
Hermite-expansion coefficients of the patterns $\XCALp$
\begin{equation}
\label{equ:empiricalhermite}
\xi_n^{\{p\}} =p^{-1/2}\sum_{\mu=1}^p\psi_n(x_0^{\mu}/\sigmazero),
\qquad n\ge 1,
\end{equation}
that are constructed in \prog{xp-to-xi}.
Every fixed finite vector converges to independent standard Gaussians,
but the finite-$p$ coordinates are generally dependent and non-Gaussian.
Substituting them for $\xi_n$ gives the finite-mode first-order response to
the set  $\XCALp$ on the retained strip. We notice that $\xi_1^{\{ p\}}$ gives
the mean of the $p$ patterns and $\xi_2^{\{ p\}} $ their variance. The first two
Hermite-expansion coefficients thus vanish under a rescaling of the
patterns $\XCALp$ such that their empirical mean and variance match
those of $\pizero$, and therefore lead to much smaller values of $\Xip$, as
already pointed out in HBK.

For a given diffusion noise $\BCAL$, we may thus
construct a first-order surrogate \Xptilde of \Xp through the back door, as
illustrated
in \prog{inverse-p-construction}. The resulting path
$ \Xptilde =\XInf +\Xi/\sqrt p$ asymptotically agrees with the path $\Xp$,
especially for large $\tau$. For finite $p$, it however represents only a
first-order in $1/\sqrt{p}$ approximation. Our software repository~\cite{REPO}
(see the code-availability statement) contains a Python implementation of
\progg{inverse-p-construction} together with sample output.

\subsection{Non-Gaussian targets and conditional sampling}
\label{sec:NonGaussianHermite}

For a non-Gaussian target satisfying \eq{equ:subgauss}, the general
influence-function formula \eq{equ:Xidef} remains valid. Expanding its index in an orthonormal basis
of $L^2(\pizero)$ gives a conditional Gaussian expansion, but no universal
Hermite coefficient or geometric error formula. Alternatively,
\cref{prop:multiplier} proves a centered Gaussian multiplier approximation
on each fixed strip under the sub-Gaussian hypothesis. Its complete
statement, construction and proof are in \cref{app:multiplier}.
The empirical coordinates of a prescribed Gaussian-target dataset,
\eq{equ:empiricalhermite}, give only a first-order correspondence;
finite-$p$ errors and empirical coordinates are not exactly Gaussian.

\section{Endpoint behavior}
\label{sec:endpoint-overview}
In this section, we discuss the rescaled differences $\Xi_{\tau=0}$ at the
endpoint $\tau=0$, which is of special interest because, at this point,
$\XInf_{\tau=0}$ samples the target distribution, in other words solves the
generalization problem. For Gaussian targets, we first discuss that $\Xi_0$ is
almost surely finite and sketch the
moments of the distribution of $\Xi_\tau$, which are finite for $\tau>0$ but
diverge logarithmically in the limit $\tau\to 0$, proving a conjecture of HBK
(\sect{sec:endpointmoments}). We then discuss the heavy tails of the
distribution for all $\tau$ (\sect{sec:tail-overview}) and finally consider the
behavior of $\Xi_\tau(\GCAL)$ for small $\tau$, and fixed diffusion noise.
All proofs associated with this section can be found in the appendices of the
present paper, as indicated.

\subsection{Endpoint and moments}
\label{sec:endpointmoments}
For a Gaussian target distribution $\pizero$, $\Xi$ does not diverge as $\tau
\to 0$, in other words
$\Xi_\tau$,  for
$\tau\downarrow0$, almost surely converges to a finite limit
$\Xi_0=\sigmazero Z_\infty$ (see \cref{thm:endpoint}). For almost every
realization of the diffusion noise $\GCAL$, $\Xi_0$ is Gaussian in the
pattern noise, with variance $\sigmazero^2\sum_{n\ge1}A_n(U=1)^2<\infty$ from
\eq{equ:Andef}. Since
$\E A_n(1)^2=2/(n+1)$, these conditional variances have an
infinite average over $\GCAL$, so a finite endpoint on almost every path is
consistent with an infinite unconditional variance:
$\E|Z_\infty|^r$ is finite exactly for $-1<r<2$.  At positive time the averaged
variance is finite and grows
as $2\sigmazero^2\log(\beta/\tau)$, since $\E Z_T^2\sim2T$ and
$T=\log(\beta/\tau)+O(1)$. The root-mean-square size of $\Xi_\tau$ is
therefore of order $\sigmazero\sqrt{2\log(\beta/\tau)}$, slower than any power
of $1/\tau$.

\subsection{Heavy tail of the limiting difference}
\label{sec:tail-overview}
The heavy tail is a property of the limiting rescaled difference $\Xi$, not of
the paths $\Xp$ or $\XInf$. For a Gaussian $\pizero$  and $0<\tau<\beta$,
$\Xi_\tau$ is a centered Gaussian mixture with tails heavier than Gaussian
(see \cref{cor:gauss}).
At $\tau=0$ the tail is regularly varying
of index $-2$: as $x\to\infty$,
$\Prob(|\Xi_0|>\sigmazero x)\sim(x^2\log x)^{-1}$ (see \cref{thm:tail}).

\subsection{Endpoint modulus}
\label{sec:modulus-overview}
Near the endpoint $\tau=0$, the limiting rescaled difference $\Xi_\tau(\GCAL)$
is almost surely H\"older continuous with
every exponent below $1/4$ (\cref{thm:endpoint}). The law of the
iterated logarithm (LIL) in \cref{thm:LIL} shows that the exponent $1/4$ itself
fails: almost surely, the limsup of
$|\Xi_\tau(\GCAL)-\Xi_0(\GCAL)|/[\tau^{1/4}\sqrt{\log\log(\beta/\tau)}]$ as
$\tau\downarrow0$
is finite and strictly positive.

An LIL identifies the exact almost-sure
size of
the largest fluctuations of a random process, up to a constant. The classical
example is Khinchin's law for Brownian motion: almost surely,
$\limsup_{\tau\downarrow0}|B_\tau|/\sqrt{2\tau\log\log(1/\tau)}=1$. So $B$ is
H\"older with
every exponent below $1/2$, but not with exponent $1/2$, and the failure is
by the slowly growing factor $\sqrt{\log\log(1/\tau)}$ and no more.
\Cref{thm:LIL} is the analogue for $\Xi(\GCAL)$ at the endpoint, with
$\tau^{1/4}$
in place of $\tau^{1/2}$. Its limit is explicit but random: it depends on the
endpoint $\XInf_0( \GCAL)$ of the path through the factor $\expa{b^2/4}$, with
$b=(\XInf_0(\GCAL)-\mu)/\sigmazero$.

The exponent $1/4$ corresponds to the effective number $\peff$ of
patterns seen at time
$\tau$. The weights $w_{x,\tau}$ see patterns in a window of width
$\sim \sqrt{\tau}$ around $\Xp_\tau$, containing
$\sim \peff \simeq p\sqrt{\tau}/\sigmazero$ of the $p$ patterns. The
posterior mean $m_p$ averages the positions of these patterns, which are spread
over the window, so $m_p-m$ is of order
$\sqrt{\tau}/\sqrt{\peff}=\sigmazero^{1/2}\tau^{1/4}/\sqrt p$,
and the
drift difference $v_p-v=(m_p-m)/\tau$ is of order
$\sigmazero^{1/2}\tau^{-3/4}/\sqrt p$. The increment $\Xi_\tau(\GCAL)
-\Xi_0(\GCAL)$ collects
this difference, multiplied by $\sqrt p$, over the last stretch $[0,\tau]$ of the
backward path, where the linearized dynamics changes a deviation only by a
factor close to one; it is therefore of order
$\sigmazero^{1/2}\int_0^\tau s^{-3/4}\dd s\propto\sigmazero^{1/2}\tau^{1/4}$. This
is the normalization of \cref{thm:LIL}, where the factor
$\sqrt{2\log T_\lambda(\tau/\beta)}$ is the LIL correction that
comes from taking the largest of many nearly independent scales as
$\tau\downarrow0$. The density of patterns near the endpoint carries the factor
$\expa{-b^2/2}$, so $\peff$ does too, and this is the factor
$\expa{b^2/4}$ in \cref{thm:LIL}. This heuristic is not used in the proofs.

\section{Discussion and future directions}
\label{sec:discussion}

\begin{figure}[htb]
\begin{center}
\includegraphics[width=19cm]{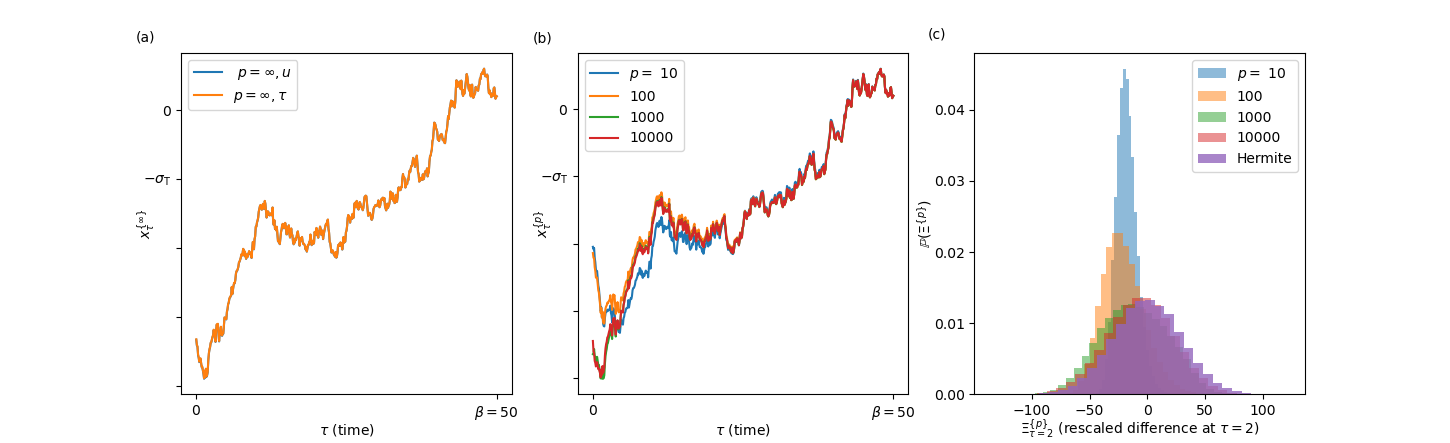}
\end{center}
\caption{Summary of results for Gaussian $\pizero$. \subcap{a} Identical
\XInf paths starting from $\xbeta=1$, generated as a score-biased random walk
in \tautime $\tau$ (with randomness $\GCAL$) or as an unbiased random walk
$\BCAL$  in \utime $u$.
\subcap{b} Convergence of paths \Xp towards the path \XInf of (a).
\subcap{c} Probability distribution of rescaled differences $\Xip(\GCAL)$ for
the diffusion noise of (a) for different values of $p$, compared to the
distribution $\Xi(\BCAL)$ (with $\BCAL$ from (a)) generated from the
space--time Hermite expansion. Clearly, the distribution of $\Xip(\GCAL)$
converges towards that of $\Xi(\GCAL)$ but,  at finite $p$, it is neither
Gaussian nor centered, a fact that goes beyond the scope of this paper. }
\label{fig:FigXtauXi}
\end{figure}

In this paper, we have analyzed the convergence of paths that connect samples of
a reference distribution $\pibeta$ with patterns of a target distribution
$\pizero$, which we have often taken to be a one-dimensional Gaussian. The
restriction to one dimension is of course a major limitation of our paper, and
in higher
dimensions, both the rate condition \eq{equ:ratecond} and the H\"older exponent
$1/4$ of \cref{thm:endpoint} will change
(see~\cite{BiroliBonnaireDeBortoliMezard2024,BonnaireUrfinBiroliMezard2025} for
the analysis of trajectories in high dimension). Notwithstanding this
limitation, our exactly solvable one-dimensional model presents remarkable
properties. \emph{First}, the finite-$p$ and the $p \to \infty$ paths of the HBK
backward construction are score-biased random walks, and it is precisely this
score (called $v_p(x, \tau)$ and $v(x,\tau)$, respectively,  in
\eqtwo{equ:mv}{equ:paths}) that diffusion models usually learn. However, for a
Gaussian $\pizero$, the \pInf biased random walk (in the physical time $\tau$)
is nothing but an unbiased path (in the random-walk time $u$). The score thus
vanishes with an affine transformation between the two clocks (see
\subfig{fig:FigXtauXi}{a}). \emph{Second}, for fixed diffusion noise $\GCAL$,
the paths $\Xp(\GCAL)$ and their limit $\XInf(\GCAL)$, as usual Wiener
processes,  are naturally almost surely continuous but non-differentiable. We
have $\Xp \to \XInf$, as already described in HBK, but with the rescaled
difference $\Xip_\tau(\GCAL)$ between the two being much more regular (namely
$C^1$). \emph{Third,} not
only the paths $\Xp(\GCAL)$ converge towards $\XInf(\GCAL)$, but the
distribution of the
$\Xip(\GCAL)$, for fixed $\GCAL$, and in the $p\to \infty$ limit, is given by a
space--time Hermite expansion (see \subfig{fig:FigXtauXi}{c}). For any given
$\tau$, the distribution $\Xip(\GCAL)$ is a Gaussian centered at zero. However,
for finite $p$, the distribution of $\Xip(\GCAL)$ is neither Gaussian nor
centered. We have not analyzed the finite-$p$ deviations that are evident in
\subfig{fig:FigXtauXi}{c}, but speculate  that they  are responsible for
our ability to  extrapolate $\Xp(\GCAL)$ towards $\XInf(\GCAL)$ that was
evidenced in
HBK, and that motivates our study in the first place. We have also not fully
analyzed the finite-$p$ error that arises in \prog{inverse-p-construction} and
expect important lessons to be learned in view of correcting the error that \Xp
represents with respect to \XInf. Remarkably, the Gaussian fluctuations
$\Xi(\GCAL)$, without the conditioning on the sampling noise, combine into
heavy-tailed deviations $\Xi_\tau$ that decay at infinity according to power
laws that depend on the time   $\tau$.

We remark that the standard $\sqrt{p}$ scale, the overall scale of fluctuations
of an \Xp path with respect to the \XInf path, coexists locally, as described,
with the scale of fluctuations given by the square root of  $\peff \sim
p\rho(x)\sqrt{\tau}$, the effective number of patterns at a time $\tau$. For a
Gaussian target distribution, the random walk $\BCAL$ and the space--time
Hermite coefficients $A_n$ have allowed us to analyze the tail behavior of the
rescaled fluctuations exhaustively. However, the convergence theorem
(\cref{thm:fixedstrip}) on the fixed strip $[\tau_0, \beta]$ extends much beyond
the Gaussian target, and  the full-interval theorem (\cref{cor:gauss}) even
permits density zeros outside its full-mass open set of positive $C^2$ density.
We thus need to understand the tail behavior of the \pInf fluctuations in those
more general cases and, to start with, in the case of a mixture of Gaussians. As
discussed throughout this paper, the distribution of $\Xip_\tau(\GCAL)$
(conditioned
on a given \XInf path, that is, the diffusion noise $\GCAL$)  and its
(unconditioned) tail behavior at finite $p$
are relevant if we want to extrapolate the path \Xp towards \XInf. Only
the $p \to \infty$ limit followed by the $x \to \infty$ limit has been described
in this paper (that is, $\Xi$ rather than $\Xip$), and the inverse order of
limits, in other words the large-scale behavior of $\Xip$ at finite $p$, is yet
to be characterized.

Finally, we recall that the focus of this paper has been the convergence of
finite-$p$ diffusion paths towards a \pInf population path whose endpoint
samples $\pizero$. This is different from the task of learning a score such
that the probability distribution of an approximation of \Xp paths approximates
$\pizero$. The one-dimensional Gaussian model, which we have analyzed here in
detail, appears at the same time rich enough to expose the difference of
the \quot{learning} and the \quot{extrapolation} viewpoints, and simple enough
to arrive at a full mathematical analysis at finite $p$ and in the $p \to
\infty$ limit.

\paragraph{Code availability}
This paper is accompanied by the \repo software package~\cite{REPO} which is
published as an open-source project under the GNU GPLv3 license. \repo is
available on GitHub as a part of the JeLLyFysh organization. It contains Python
implementations of all the programs discussed here, in particular
those that reproduce \figtwo{fig:X_Convergence}{fig:FigXtauXi} and that
implement the pseudo-codes in this paper.

\paragraph{Funding}
The work of Y.S.\ was supported in part by the European Research Council (ERC)
under the European Union's Horizon Europe programme (UnderstandingDL, grant
agreement No.\ 101041711), by the Simons Foundation through the NSF--Simons
Collaboration on the Theoretical Foundations of Deep Learning, by Heights Labs,
and by the Israel Science Foundation (grants 2258/19 and 4101/25).
W.K.\ acknowledges generous support by the Leverhulme Trust.

This work was funded by the European Union. Views and opinions expressed are, however, those
of the authors only and do not necessarily reflect those of the European Union
or the European Research Council Executive Agency. Neither the European Union
nor the granting authority can be held responsible for them.

\paragraph{Declaration of generative-AI use}
The authors conceived
and developed all the concepts  of the present paper. They drafted and
wrote the entire manuscript from a mutually agreed table of contents.
Parts of the work were carried out with
the Mathematics Brain~\cite{MathBrain}, a research system built by Y.S.\ on the
brain framework~\cite{BrainFramework}. It keeps a searchable store of
definitions, theorems, proof attempts and earlier failed approaches, and it
coordinates AI agents (Anthropic's Claude models and OpenAI's Codex models)
working on the same problem. Under the authors' responsibility, these agents
generated and criticized candidate derivations and proof arguments,
assisted with code, and proposed revisions of the manuscript.
Responsibility for the present paper, the supplementary material and the sample
codes in the \repo software package~\cite{REPO}  lies entirely with
the authors.

\appendix
\section{Proof of the general fixed-strip theorem}\label{app:fixedstrip}
\small
We first record the measurability point needed when a Gaussian empirical field
is evaluated at the random path $X$.

\begin{lemma}[Isonormal fields at random indices]\label{lem:isonormal}
Let $H$ be separable with orthonormal basis $(e_n)$, and let $(\xi_n)$ be iid
$\mathcal{N}(0,1)$, independent of a sigma-field $\mathcal{F}_0$. For every
strongly $\mathcal{F}_0$-measurable random index $F\in H$, define on the product
extension
\[
\mathcal{I}(F)=\lim_{N\to\infty}\sum_{n\le N}\xi_n\langle F,e_n\rangle_H.
\]
For every prescribed finite or countable family of indices, the limits have
jointly measurable representatives,
both in conditional $L^2$ and almost surely, and for each pair $F,G\in H$,
\begin{equation}\label{equ:isonormalmoments}
\E\{\mathcal{I}(F)\mid\mathcal{F}_0\}=0,\qquad
\E\{\mathcal{I}(F)\mathcal{I}(G)\mid\mathcal{F}_0\}=\langle F,G\rangle_H.
\end{equation}
More generally, let $F_\theta$ be jointly measurable for $\theta$ in a compact
subset of $\R^k$, and suppose almost surely $\|F_\theta-F_{\theta'}\|_H\le
C|\theta-\theta'|^\alpha$ with $C<\infty$. The variables first constructed on a
countable dense set have a common continuous modification. The same holds
locally by a countable exhaustion. If $F_t$ is Bochner integrable, then, in
conditional $L^2$,
\[
\mathcal{I}\Big(\int F_t\dd t\Big)=\int\mathcal{I}(F_t)\dd t.
\]
No samplewise bounded isonormal functional on all of $H$ is being asserted.
\end{lemma}

\begin{proof}
Parseval and Gaussian-series convergence give conditional $L^2$, product
almost-sure, and measurable convergence, and also \eq{equ:isonormalmoments}.
Conditional Gaussian moments give
$\E_\xi|\mathcal{I}(F_\theta)-\mathcal{I}(F_{\theta'})|^r\le
C_rC^r|\theta-\theta'|^{\alpha r}$; choose $r$ with $\alpha r>k$ and apply the
multiparameter Kolmogorov theorem. Approximation by simple $H$-valued functions
proves the Bochner identity; conditional Tonelli applies because
$\E_\xi|\mathcal{I}(F_t)|=\sqrt{2/\pi}\,\|F_t\|_H$.
\end{proof}

\begin{proof}[Proof of \cref{thm:fixedstrip}]
We give the localization and self-normalization details, which are essential
because
the empirical process is evaluated at $\Xp$. For $R<\infty$, let
\[
K_R=\{(x,\tau):|x|\le R,\ \tau_0\le\tau\le\beta\},\qquad
b_R=\inf_{K_R}b(x,\tau)>0,
\]
the latter following from continuity and strict positivity. The classes
generated on $K_R$ by $w_{x,\tau}$, $h_{x,\tau}$,
their first parameter derivatives, and the second derivatives
used to bracket those derivative classes
have an $L^2(\pizero)$ envelope of the form $J_R(y)=C_R(1+|y|^{m_R})e^{C_R|y|}$.
Thus \eq{equ:subgauss} and a two-dimensional
parameter mesh give the bracketing bound
\[
N_{[\,]}(\varepsilon\|J_R\|_2,\mathcal{F}_R,L^2(\pizero))\le
C_R\varepsilon^{-2}.
\]
Consequently these classes are Glivenko--Cantelli and Donsker, and the empirical
process $\alpha_p=\sqrt{p}(\pizerop-\pizero)$ is
asymptotically equicontinuous on them. In particular, for every deterministic
$\delta_p\downarrow0$,
\begin{equation}\label{equ:equicont}
\sup_{\substack{\theta,\theta'\in
K_R\\|\theta-\theta'|\le\delta_p}}|\alpha_p(h_\theta-h_{\theta'})|=o_\Prob(1).
\end{equation}
Let $e_p=\Xp-X$, and localize further to
$\mathcal{A}_R=\{\sup_{[\tau_0,\beta]}|X_\tau|\le R-1\}$. For $M<\infty$, set
\[
\mathcal{E}_{p,R,M}=\left\{\inf_{K_R}\pizerop w_{x,\tau}\ge\tfrac12b_R,\
\sup_{K_R}|\alpha_ph_{x,\tau}|\le M\right\}.
\]
The preceding Glivenko--Cantelli and Donsker bounds imply
\begin{equation}\label{equ:goodeventapp}
\lim_{M\to\infty}\liminf_{p\to\infty}\Prob(\mathcal{E}_{p,R,M})=1.
\end{equation}
The exact self-normalized identity
\begin{equation}\label{equ:selfnorm}
m_p(x,\tau)-m(x,\tau)=\frac{\alpha_ph_{x,\tau}}{\sqrt{p}\,\pizerop w_{x,\tau}}
\end{equation}
is what controls the random denominator. Indeed, the common Brownian terms
cancel and give
\begin{equation}\label{equ:errorODE}
e_p'(\tau)=-\{v(X_\tau+e_p(\tau),\tau)-v(X_\tau,\tau)\}-\frac{\alpha_ph_{X_\tau+
e_p(\tau),\tau}}{\sqrt{p}\,\tau\,\pizerop w_{X_\tau+e_p(\tau),\tau}},
\qquad e_p(\beta)=0.
\end{equation}
Stop backward in time when $|e_p|$ first reaches one. On
$\mathcal{A}_R\cap\mathcal{E}_{p,R,M}$, all arguments before that time lie in
$K_R$,
the denominator is at least $b_R/2$, and backward Gronwall gives
\begin{equation}\label{equ:gronwallapp}
\|e_p\|_\infty\le C_RMp^{-1/2}
\end{equation}
up to the stop. If $C_RM<\sqrt{p}$, this bound rules out reaching the stopping
boundary. Letting first $p$, then $M$,
and finally $R$ tend to infinity proves $\|e_p\|_\infty=O_\Prob(p^{-1/2})$
without ever assuming denominator control along
the displaced path. A diagonal choice of deterministic $M_p\uparrow\infty$, slow
enough that $\delta_p=M_pp^{-1/2}\downarrow0$, also
gives $\Prob\{\|e_p\|_\infty>\delta_p\}\to0$. This is the deterministic radius
used in \eq{equ:equicont}.

Then $\Xip=\sqrt{p}\,e_p$. Put $f_p(\tau)=\alpha_ph_{X_\tau,\tau}/\{\tau
b(X_\tau,\tau)\}$, and $A(\tau)=D_xv(X_\tau,\tau)$. Taylor expansion of the
population drift, the exact quotient decomposition following from
\eq{equ:selfnorm}, \eq{equ:equicont}, and \eq{equ:gronwallapp} yield
\begin{equation}\label{equ:linearODE}
(\Xip)'=-A\Xip-f_p+r_p,\qquad \Xip(\beta)=0,\qquad \|r_p\|_\infty=o_\Prob(1)
\end{equation}
on each localization event. Here the reciprocal error is uniform because
\[
\sup_\tau|\pizerop
w_{X_\tau+e_p,\tau}-b(X_\tau,\tau)|\le\sup_{K_R}|(\pizerop -\pizero)w|+\|D_xb
\|_{\infty,K_R}\|e_p\|_\infty=o_\Prob(1),
\]
while bounded $D_x^2v$ makes the drift remainder at most
$C_R\sqrt{p}\,\|e_p\|_\infty^2=o_\Prob(1)$.

Each index is centered, $\pizero h_{x,\tau}=0$, so the Donsker limit of $\alpha_p$
on these classes is the
isonormal field itself. The localized Donsker theorem and independence of the
patterns and the driver give, jointly with the full
driver-measurable tuple $(\GCAL,X,A)$,
\[
f_p\Longrightarrow f(\tau)=\frac{G(X_\tau,\tau)}{\tau
b(X_\tau,\tau)}\quad\text{in }C([\tau_0,\beta]).
\]
For continuous $A,g$, the terminal solution map
\[
\mathcal{S}(A,g)(\tau)=\int_\tau^\beta\Phi_A(\tau,r)g(r)\dd r
\]
is continuous from $C\times C$ to $C^1$, locally uniformly in $A$. The
evaluation map is continuous on every localization because $G$ and $X$ are
continuous and $b\ge b_R$. \Eqq{equ:linearODE}, the continuous mapping
theorem, and removal of localization therefore prove \eq{equ:Xidef} in $C^1$,
jointly with $(\GCAL,X,A)$. Bounded $\sigma(\GCAL)$-measurable tests can
be approximated in $L^1(\mathcal{L}(\GCAL))$ by bounded continuous path
tests; the Brownian marginal is identical for every $p$, so this approximation
is uniform. A monotone-class argument upgrades the joint limit to the stable
convergence in \eq{equ:fixedstriplimit}; the population path on $[\tau_0,\beta]$
determines the driver segment it uses through \eq{equ:paths}, and stability
with respect to the full driver follows from the test argument above. Finally, \cref{lem:isonormal} makes the single field
$\mathcal{W}$ simultaneously meaningful along $X$, and its conditional isometry
gives \eq{equ:condcov}.

The same estimates also hold with the driver held fixed. Fix $x_\beta$ and one
continuous path of $\GCAL$, with population path $x^\star$, and take
$R>1+\sup_{[\tau_0,\beta]}|x^\star|$. The patterns are still independent with
law $\pizero$, so the empirical-process bounds on $K_R$, the stopping argument and
the linearization hold in probability over the patterns alone, and no
localization in the driver has to be removed. The Donsker limit along
$x^\star$ and the map $\mathcal{S}$ then give, for almost every path of
$\GCAL$, convergence in law over the patterns to the centered Gaussian
process \eq{equ:Xidef} with $X=x^\star$; the test argument for stability is
not used.
\end{proof}
\normalsize
% Canonical notation appendix. Include after \appendix.
% Requires longtable and booktabs; no preamble or manuscript edits here.
\section{Notation and terminology}
\label{app:notation}
This appendix records the definitions used in this paper. The final
column points to the defining equation, algorithm, theorem, or paragraph.
A symbol listed as local has meaning only in the stated proof or subsection.
In particular, \tautime, \utime, and \logtime are
separate coordinates, and a finite-$p$ path, its rescaled difference, and the
limiting fluctuation process are separate random objects.

\subsection{Model and path notation}\label{app:notation:model}
\begingroup\small
\setlength{\tabcolsep}{5pt}
\renewcommand{\arraystretch}{1.16}
\begin{longtable}{@{}p{0.19\linewidth}p{0.49\linewidth}p{0.25\linewidth}@{}}
\toprule
Symbol & Definition and scope & Definition in this paper \\\midrule
\endfirsthead
\toprule Symbol & Definition and scope & Definition in this paper \\\midrule
\endhead
\bottomrule\endfoot
$\pi^{\mathrm T}$ & Target distribution; integration against it is also written
$\pi^{\mathrm T}f=\int f\,\mathrm d\pi^{\mathrm T}$. It is distinct from an
empirical target measure. & \sect{sec:Introduction}; target-integral formula
\eq{equ:BridgeEndInfinite} \\
$\pi^{\mathrm R}$ & Reference distribution from which the starting position is
drawn before conditioning on that position. & \sect{sec:Introduction};
conditional starting-position construction in \cref{app:algorithms} \\
$p$; $x_0^{\mu}$ & Number of target patterns; the $\mu$th independent pattern drawn
from $\pi^{\mathrm T}$. The pattern index $\mu$ is a summation
index. & Opening of \sect{sec:Introduction}; \cref{alg:HBK-backward} \\
$\XCALp$; $\pizerop$ & Pattern dataset $\{x_0^1,\ldots,x_0^p\}$;
empirical target measure $p^{-1}\sum_{\mu=1}^p\delta_{x_0^{\mu}}$. &
\secttwo{sec:Introduction}{sec:GeneralTargetConvergence} \\
$y$ & A target-space integration variable; it does not denote a pattern. &
\Cref{equ:wb} \eq{equ:bridgeid} \\
$\beta$; $x_\beta$ & Positive reference time and fixed reference position. The
target time is zero. & \secttwo{sec:Introduction}{sec:AffineMapping} \\
$\tau$; $\Delta_\tau$ & Physical backward time and physical-grid step. Paths are
constructed from $\tau=\beta$ towards zero. & \Cref{alg:HBK-backward} \\
$\gamma_\tau$; $\mathcal G$ & Independent standard Gaussian increment
coordinates and their collection, the discretized diffusion noise. $\mathcal G$
is not a sigma-field. In continuous time, $\GCAL_s$ is the Brownian motion of the
next row, not a single draw. & Diffusion-noise paragraph in
\sect{sec:Introduction};
\cref{alg:HBK-backward} in \sect{sec:Introduction} \\
$\GCAL_{\beta-\tau}$ & The diffusion noise in continuous time: the Brownian motion, in increasing
backward elapsed time $\beta-\tau$, shared by the finite-$p$ and \pInf limit paths and
independent of the patterns. & \Cref{equ:paths} \\
$\mathcal F_{\mathrm{drv}}$ & Completed sigma-field generated by the
diffusion noise $\GCAL$; the information retained in stable
convergence. & \cite[Chapter~3]{hauslerluschgy2015} \\
$\Xp_\tau$ & Finite-$p$ path using the empirical target measure. A discrete
numerical path is identified by its time grid or an added discretization
subscript. & \Cref{alg:HBK-backward,equ:paths} \\
$\XInf_\tau$ & \pInf limit path obtained by replacing empirical averages with exact
target expectations, using identical diffusion noise. & Paragraph after
\eq{equ:BridgeEndInfinite}; \eq{equ:paths} \\
$e_p$ & Unscaled difference $\Xp-\XInf$; proof-local notation. & Proof of
\cref{thm:FullInterval}; \eq{equ:errorODE} \\
$\Xip$ & Rescaled path difference $\sqrt p(\Xp-\XInf)$. The same notation is
used on fixed strips and, after continuous extension, on the full interval.  &
\Cref{equ:fixedstriplimit,thm:FullInterval} \\
$\Xi_\tau$ & Fluctuation process: the stable limit of the rescaled path
difference. Its sign is finite-$p$ path minus \pInf limit path. &
\Cref{equ:fixedstriplimit,equ:Xidef} \\
$\widetilde{X}^{\{p\}}_\tau$ & First-order surrogate $\XInf_\tau+\Xi_\tau/\sqrt
p$. It approximates the   path \Xp for a given set $\XCALp$.
&
\quot{Back-door} discussion in \sect{sec:Content},
\progn{inverse-p-construction} \\
$\rhomat{x}{x'}{\tau}$; $K_\tau$ & Free heat kernel (free density matrix);
 $K_\tau$ denotes its $d$-dimensional counterpart. &
\eqtwo{equ:FreeFormula}{equ:weightratio} \\
$Z$ & Normalization of the conditional bridge-mixture measure, equal to one.
This unindexed normalization is not the process $Z_T$. &
\eqtwo{equ:Fundamental1}{equ:Fundamental2} \\
$B^0_\tau$ & Independent bridge from zero to zero on $[0,\beta]$ in a
representation of one marginal path law. It is not the shared-driver coupling of
two paths. & \eq{equ:bridgeid} \\
$w_{x,\tau}(y)$ & Bridge importance weight; also written $w(y;x,\tau)$. Its
ratio form determines the posterior weighting of target patterns. &
\eqtwo{equ:wb}{equ:weightratio} \\
$b(x,\tau)$ & Target expectation of the bridge weight, the positive normalizing
denominator. & \eq{equ:wb} \\
$m(x,\tau)$; $m_p(x,\tau)$ & Bridge-weighted target mean and empirical
counterpart. The Gaussian formula may write $m_\infty$ for the same exact-target
mean. & \eqthree{equ:BridgeEndInfinite}{equ:mv}{equ:gaussw} \\
$v(x,\tau)$; $v_p(x,\tau)$ & Drift $(m-x)/\tau$ and its empirical counterpart.
The posterior mean and the drift are different quantities. The drifts are the
scores: $v=\partial_x\log b$, and $v_p$ is the score learned exactly from the $p$ patterns,
reweighted by the bridge factor. &
\eqtwo{equ:mv}{equ:paths} \\
$h_{x,\tau}(y)$ & Centered influence function $w_{x,\tau}(y)\{y-m(x,\tau)\}$. &
\eq{equ:hdef} \\
$\alpha_p$ & Centered empirical process $\sqrt p(\pizerop-\pizero)$, acting on
target-space functions. & Empirical-process paragraph in
\cref{app:fixedstrip}; \eq{equ:selfnorm}; definitions in
\cref{app:FullInterval} \\
$\mathcal W$ & Isonormal Gaussian process over the specified $L^2$ target space,
independent of diffusion noise; its random indices use the product-space
construction. & \Cref{thm:fixedstrip,lem:isonormal} \\
$G(x,\tau)$ & Gaussian empirical forcing $\mathcal W(h_{x,\tau})$. &
\Cref{thm:fixedstrip} before \eq{equ:Xidef} \\
$A(\tau)$; $\Phi(\tau,r)$ & Drift derivative along $\XInf$ and its linear
propagator, with $\partial_\tau\Phi=-A\Phi$ and $\Phi(r,r)=1$. $A$ is not a
Hermite coefficient. & \Cref{thm:fixedstrip} before \eq{equ:Xidef} \\
$C_{\XInf}(r,s)$ & Target inner product of influence functions evaluated on
the retained \pInf limit path. & Definition immediately before \eq{equ:condcov}
\\
$\tau_0$; $C^1([\tau_0,\beta])$ & Fixed positive lower endpoint and topology
controlling both path and first derivative uniformly on that strip. &
\Cref{equ:fixedstriplimit,rem:scope} \\
$C([0,\beta])$ & Uniform topology on continuous paths over the full interval. It
does not require a continuous endpoint derivative. & \Cref{equ:fullint} \\
\end{longtable}
\endgroup

\clearpage
\subsection{Clocks and Gaussian Hermite notation}\label{app:notation:gaussian}
\begingroup\small
\setlength{\tabcolsep}{5pt}
\renewcommand{\arraystretch}{1.16}
\begin{longtable}{@{}p{0.19\linewidth}p{0.49\linewidth}p{0.25\linewidth}@{}}
\toprule Symbol & Definition and scope & Definition in this paper \\\midrule
\endfirsthead
\toprule Symbol & Definition and scope & Definition in this paper \\\midrule
\endhead\bottomrule\endfoot
$\sigma_{\mathrm T}$ & Gaussian target standard deviation. The subscript
\quot{T} means
\quot{target}, not dependence on logarithmic time. & \sect{sec:AffineMapping} \\
$q$; $\lambda$ & Normalized physical time $\tau/\beta$ and parameter ratio
$\beta/\sigma_{\mathrm T}^2$. & \Cref{equ:clockdefs} \\
$a(q)$ & Amplitude $1+(\lambda-1)q$; parameter dependence is suppressed
consistently. & \Cref{equ:clockdefs} \\
$u(q)$; $\Delta_u$ & Random-walk time $(1-q)/a(q)$ and increments in that
coordinate. $u$ goes from zero to one as $\tau$ decreases. &
\Cref{equ:clockdefs,equ:BrownianEnvironment} \\
$T(q)$; $q(T)$ & Logarithmic time $\log[a(q)/(\lambda q)]$ and its inverse
$[1+\lambda(e^T-1)]^{-1}$. Finite $T$ corresponds to positive physical time. &
\Cref{equ:clockdefs}; inverse clock in \cref{app:universal-proof} \\
$u_T$ & $1-e^{-T}$, the random-walk time corresponding to logarithmic time $T$.
& \Cref{equ:Xhat,thm:hermite} \\
$B_u$; $\mathcal B$ & Unbiased random walk: a standard Brownian motion in the
continuum, with its retained realized path or grid denoted $\mathcal B$. &
\Cref{equ:BrownianEnvironment,alg:U-backward} \\
$B_u^\Delta$ & Algebraically transformed finite-step HBK path; its increments
are underscaled relative to Brownian increments at finite step. Used only in
the numerical appendix. &
\eq{equ:discretedict} \\
$\eta_\tau$; $\eta_\tau^*$ & Actual HBK Gaussian position increment and
corrected increment, of variance $\Deltau\,a(q')/a(q)$, giving the exact
Gaussian transition on the chosen grid. &
\sect{sec:ExactMapping}; \eqtwo{equ:discretedict}{equ:exactwidth} in
\cref{app:stepdictionary} \\
$a'$; $q'$; $\tau'$ & Local finite-step abbreviations $a(q')$, $q'=\tau'/\beta$,
and $\tau'=\tau-\Delta_\tau$; primes here do not mean derivatives. &
\sect{sec:ExactMapping}; full local dictionary at the opening of
\cref{app:stepdictionary} \\
$g(\tau)$; $s$; $\kappa$ & Gaussian-specialization abbreviations
$g(\tau)=a(\tau/\beta)$, $s=\sigma_{\mathrm T}^2$, and
$\kappa=s^{-1}-\beta^{-1}$. They are not independent model parameters. & $g$:
paragraph before \cref{cor:gauss}; $s,\kappa$: before \eq{equ:gaussmoments} in
\sect{sec:GaussianSpec}\\
$\varphi$; $\phi(y)$ & Standard Gaussian measure and its density,
$\varphi(\mathrm dy)=\phi(y)\mathrm dy$. Density factors and $L^2(\varphi)$ must
not be interchanged. & Opening of \sect{sec:universal} \\
$\widehat X_T$ & Normalized \pInf limit coordinate $B_{1-e^{-T}}$. It is not a
finite-$p$ path. & \Cref{equ:Xhat} \\
$R_T(y;x)$ & Likelihood ratio of $\mathcal N(x,e^{-T})$ relative to $\mathcal
N(0,1)$. & \Cref{equ:RT} \\
$H_T$; $F_T$ & Gaussian forcing index and its integral $F_T=\int_0^T
H_t\,\mathrm dt$ in $L^2(\varphi)$. The physical-time index in the full-interval
proof is separately scoped below. & \Cref{equ:HFZ} \\
$Z_T$ & Universal process $\mathcal W(F_T)$; $\Xi_\tau=\sigma_{\mathrm
T}a(q)Z_{T(q)}$ under the joint representation. & \Cref{equ:HFZ,equ:jointrep} \\
$\mathrm{He}_n$; $\psi_n$ & Probabilists' Hermite polynomial and normalized
basis $\psi_n=\mathrm{He}_n/\sqrt{n!}$ of $L^2(\varphi)$. & Opening of
\sect{sec:hermitesampling} \\
$P_n(x,u)$ & Normalized space--time Hermite polynomial; $P_0=1$, $P_1=x$, with
recurrence in \eq{equ:hermiterec}. It is not a target measure. &
\Cref{equ:hermiterec} \\
$A_n(U)$ & Hermite coefficient $\sqrt n\int_0^U P_{n-1}(B_u,u)\,\mathrm du$ for
a retained unbiased random walk. & \Cref{equ:Andef} \\
$\xi_n$; $\xi$ & Independent standard Gaussian coefficients $\xi_n=\mathcal
W(\psi_n)$ and their sequence; independent of $B$ and reused at every time. &
Sentence after \eq{equ:Andef}; \cref{alg:sample-Xi} in \sect{sec:Introduction}
\\
$U,V$; $r,s$ & Local generic random-walk times in the coefficient covariance;
$r=\min(U,V)$ and $s=\max(U,V)$. & \Cref{equ:AnUV} \\
$\mathcal R_T$; $S_T$ & Residual after removing the first Gaussian coordinate
from $Z_T$, and random conditional variance $\sum_n A_n(u_T)^2$. The residual is
not likelihood ratio $R_T(y;x)$. & \eq{equ:firstcoeff}; following paragraph \\
$N$; $\Xi_\tau^{[N]}$ & Hermite cutoff and canonical $N$-mode approximation with
exact integrals. $N$ is distinct from pattern count $p$. & Canonical truncation
in \cref{thm:hermite}; \eq{equ:truncation} \\
$D_T$ & Logarithmic-time derivative $\mathrm dZ_T/\mathrm dT=\mathcal W(H_T)$.
It is not the finite-$p$ error or the physical-time derivative of $\Xi$. &
Paragraph after \cref{thm:hermite}; covariance in \eq{equ:Dcov},
\cref{app:covariances} \\
$\widetilde Z_q$; $V_\lambda(q)$ & Auxiliary normalized fluctuation
$\Xi_\tau/\sigma_{\mathrm T}$ and its unconditional variance, with
$q=\tau/\beta$. & \cref{cor:origtime,equ:Vlambda} \\
$K^B$ & Conditional covariance matrix of the universal process at specified
logarithmic times; physical covariances additionally include amplitude factors.
& \Cref{equ:condcovmatrix} in \cref{app:endpoint} \\
$V_T^\partial$ & Random conditional variance $\|H_T\|_{L^2(\varphi)}^2$ of the
derivative $D_T$. & \Cref{equ:Vpartial} \\
$k$; $d$; $X$ & Derivative-variance proof only: $k=e^T$, $d=2k-1$, and
$X=B_{1-e^{-T}}$. Here $d$ is not spatial dimension. & \Cref{lem:derivvar} \\
$F_\infty$; $Z_\infty$; $\Xi_0$ & Endpoint index, universal endpoint $\mathcal
W(F_\infty)$, and physical endpoint $\sigma_{\mathrm T}Z_\infty$. &
\Cref{thm:endpoint} \\
$S_\infty$ & Random conditional endpoint variance
$\|F_\infty\|_{L^2(\varphi)}^2=\sum_{n\ge1}A_n(1)^2$; finite almost surely but
with infinite mean. & Proof of \cref{thm:endpoint}; \cref{thm:tail} \\
$C_B$ & Finite path-dependent constant controlling the tail of the forcing
integral; it is not a deterministic uniform bound over all walks. &
\Cref{equ:Ftail} \\
$\sigma$; $\nu$; $\mathsf Z_u$ & Non-Gaussian-clock subsection only: chosen
positive scale, law of $x_0/\sigma$ with $x_0\sim\pizero$, and normalized transformed path. $\mathsf Z$
is not universal Gaussian $Z_T$. & Paragraph before \eq{equ:nongaussianclock}
\\
$\widetilde m(z,u)$ & Posterior target mean in the transformed non-Gaussian
coordinates. The remaining drift is $(\widetilde m-z)/(1-u)$. & Definition
before \eq{equ:nongaussianclock} \\
$\xi_n^{\{p\}}$ & Empirical Hermite coefficient
$p^{-1/2}\sum_{\mu}\psi_n(x_0^{\mu}/\sigma_{\mathrm T})$ for Gaussian patterns.
At
finite $p$ these are generally dependent and non-Gaussian, unlike the limiting
$\xi_n$. & \prog{xp-to-xi} and \eq{equ:empiricalhermite} \\
\end{longtable}
\endgroup

\subsection{Conditional sampling and numerical
notation}\label{app:notation:sampling}
\begingroup\small
\setlength{\tabcolsep}{5pt}
\renewcommand{\arraystretch}{1.16}
\begin{longtable}{@{}p{0.19\linewidth}p{0.49\linewidth}p{0.25\linewidth}@{}}
\toprule Symbol & Definition and scope & Definition in this paper \\\midrule
\endfirsthead
\toprule Symbol & Definition and scope & Definition in this paper \\\midrule
\endhead\bottomrule\endfoot
$f_\tau$; $c_n(\tau)$ & General-target propagated influence index and its
coefficients in a chosen orthonormal basis of $L^2(\pi^{\mathrm T})$. They do
not have the Gaussian target's explicit Hermite formula in general. & Opening
influence-index construction in \cref{app:multiplier} \\
$g_{\mu}$ & Independent standard Gaussian multipliers, independent of patterns and
diffusion noise, with one retained vector used for all target indices and times.
& Paragraph before \eq{equ:multiplier} in \cref{app:multiplier} \\
$G_p^*(\theta)$ & Centered empirical multiplier field, $p^{-1/2}\sum_{\mu}
g_{\mu}\{h_\theta(x_0^{\mu})-\pizerop h_\theta\}$, where $\theta=(x,r)$. &
\eq{equ:multiplier} \\
$\Xi_{p,\tau}^*$ & Conditional multiplier approximation formed by propagating
$G_p^*$ along the exact \pInf limit path with exact target coefficients. It is not the
error of the supplied dataset. & \eq{equ:multiplier}; \cref{prop:multiplier} \\
$d_{\mathrm{BL}}$; $\mathcal L_g$ & Bounded-Lipschitz metric on probability
laws; conditional law over multiplier randomness with patterns and diffusion
noise held fixed. & \cref{prop:multiplier}
\end{longtable}
\endgroup

\subsection{Symbols local to proofs}\label{app:notation:local}
The following names are restricted to their indicated construction. In
particular, the local letters $a,b,d,q,r,s,U$ do not redefine the global
amplitude, denominator, dimension, clocks, or target law.
\begingroup\small
\setlength{\tabcolsep}{5pt}
\renewcommand{\arraystretch}{1.16}
\begin{longtable}{@{}p{0.19\linewidth}p{0.49\linewidth}p{0.25\linewidth}@{}}
\toprule Local symbol & Definition and scope & Defining location \\\midrule
\endfirsthead
\toprule Local symbol & Definition and scope & Defining location \\\midrule
\endhead\bottomrule\endfoot
$\rho(y)$; $U$; $c_{\exp}$ & Full-interval theorem: target density, open
full-mass set of positivity and $C^2$ regularity, and positive
exponential-moment constant. This density $\rho(y)$ is not the two-position heat
kernel. & \Cref{thm:FullInterval}; technical assumptions in
\cref{thm:FullInterval,lem:localized}, \cref{app:FullInterval} \\
$K,V$; $r_0,\eta,R,\zeta$ & Compact/open spatial localization sets and endpoint,
top-time, radius, and top-position cutoffs. All are fixed before taking
$p\to\infty$. & \eqtwo{equ:sectionparams}{equ:sections} \\
$\omega_K$; $C_K,r_K$ & Modulus of continuity for the local drift derivative and
compact-dependent constants. & \eqtwo{equ:bv}{equ:vmod} \\
$\mathcal X(r)$; $\mathcal X^\circ(r)$ & Outer and inner time-dependent spatial
sections in the full-interval proof. They are not the pattern set $\XCALp$.
& \eq{equ:sections}; definition before \eq{equ:goodevent} \\
$\tau_p$; $\Gamma_p$; $n_p$ & Deterministic shrinking cutoff,
$1+\log(\beta/\tau_p)$, and $p\sqrt{\tau_p/\beta}$. $n_p$ is an effective-size
quantity, not a Hermite index. & Definitions before \eq{equ:Dp} \\
$D_p$ & Supremum relative denominator error over the localized sections. It is
not derivative $D_T$ or the rescaled path difference. & Definition before
\eq{equ:Dp} \\
$I_{0,p}$; $I_{1,p}$ & Integrated suprema of normalized empirical forcing and
its spatial derivative. & Definitions before \eqtwo{equ:I0p}{equ:I1p} \\
$\mathcal A_\varepsilon$; $d$ & High-probability inner-section path event and
positive margin to the outer-section boundary. Here $d$ is a distance, not
dimension. & \eq{equ:goodevent}; paragraph before \eq{equ:sigmadef} \\
$\sigma_{p,\varepsilon}$ & Lower endpoint of the terminal interval on which the
localized path comparison remains inside its safe sections. &
\eq{equ:sigmadef} \\
$S_a$ & Constant-extension operator $(S_af)(t)=f(t\vee a)$; the subscript is a
cutoff, not the amplitude function. & Quantitative assertion of
\cref{thm:FullInterval}; definitions in \cref{app:FullInterval} \\
$K_r$; $F_t$; $L_p(t)$ & Full-interval proof: normalized influence index
$K_r=h_{\XInf_r,r}/(rb)$, propagated index
$F_t=\int_t^\beta\Phi(t,r)K_r\,\mathrm dr$, and linear empirical approximation
$L_p=\alpha_pF_t$. Distinct scope from heat kernel $K_\tau$ and Gaussian
log-time
$F_T$. & Definitions before \eq{equ:EpLp} \\
$H_i$ & Bracketing envelope for the physical-time index $F_t$ on one mesh cell;
unrelated to Gaussian forcing $H_T$. & Paragraph after \eq{equ:centering} \\
$\delta_p$ & Final small-time cutoff $\beta p^{-3/2}$ in the closed-interval
proof; a separately introduced deterministic equicontinuity radius in the
fixed-strip appendix is also local. & Paragraph after \eq{equ:smalltime};
proof in \cref{app:fixedstrip} \\
$K_R$; $b_R$ & Fixed-strip appendix: compact space--time rectangle and positive
lower bound for its exact-target denominator. & Opening localization argument in
\cref{app:fixedstrip} \\
$\mathcal F_R$; $J_R$ & Localized kernel class and its square-integrable
envelope, used for empirical-process bounds. & \Cref{app:fixedstrip} before
\eq{equ:equicont} \\
$\mathcal E_{p,R,M}$ & Fixed-strip good event controlling the empirical
denominator and forcing uniformly. & \Cref{equ:goodeventapp} \\
$f_p$; $r_p$; $\mathcal S$ & Fixed-strip proof: normalized empirical forcing,
vanishing linearization remainder, and terminal linear solution map. &
\Cref{equ:linearODE}; following solution-map display \\
$H,(e_n),\mathcal F_0$ & Random-index lemma: separable Hilbert space, fixed
orthonormal basis, and sigma-field making the random indices measurable. This
abstract $H$ is not forcing $H_T$. & \Cref{lem:isonormal} \\
$\mathcal I(F)$ & Basis-defined isonormal evaluation at a random index in the
lemma; its stated conditional and joint versions justify later uses of $\mathcal
W$. & \Cref{lem:isonormal,equ:isonormalmoments} \\
$\mathbb B^0$; $B_t^x$ & Endpoint-tail proof: a canonical zero-to-zero bridge
and conditioned walk $B_t^x=tx+\mathbb B_t^0$. & Proof of \cref{thm:tail}, after
\eq{equ:Finfty} \\
$\Prob_x,\E_x,\Omega_x$ & Canonical conditional probability, expectation, and
probability space given endpoint $B_1=x$. & Same conditional construction;
\eq{equ:minkowski} \\
$p_r(z)$; $h_a(w)$ & Endpoint-tail proof: scalar heat kernel and its signed
derivative-type kernel. These are not pattern count $p$ or influence function
$h_{x,\tau}$. & Proof of \cref{thm:tail}, before
\eqtwo{equ:Finfty}{equ:Cxidentity} \\
$L=x^2$; $V_a^{(L)}$ & Large-endpoint scale and rescaled reverse walk
$x(B_1-B_{1-a/L})$. & Definitions before \eq{equ:Cxidentity} \\
$J_L(z)$; $C_x$; $G_L$ & Integrated conditioned kernel, rescaled endpoint
variance $xe^{-x^2/2}S_\infty$, and its $L^2(\mathrm dz)$ vector representation.
& \Cref{equ:Cxidentity} and neighboring definitions \\
$\widetilde B$; $J(z)$; $\mathcal C$ & Recoupling walk, limiting boundary-layer
integral, and its squared-norm factor. $\mathcal C$ is not a covariance matrix.
& \Cref{equ:recoupling,equ:boundarylayer} \\
$\theta$; $\eta_\theta$ & Tail-proof moment parameter $1<\theta<3/2$ and
positive constant $(3-2\theta)/8$. & \Cref{equ:uniformmoment,equ:minkowski} \\
$\theta(q)$ & Tail exponent $2+\lambda q/(1-q)$ of $\Xi_\tau$ at fixed
$\tau$; not the moment parameter $\theta$ above. & \sect{sec:GaussianSpec} \\
$A_\theta(r)$; $g_\theta(r)$ & Tail-proof Gaussian-completion quantities
$2-r-2\theta r(1-r)$ and $(1-r)^2/(2A_\theta(r))$. & Definitions before
\eq{equ:expmomentbound} \\
$G_L^I,G^I,U_x$ & Time-restricted conditional/tangent vectors and unitary
coordinate-change map; defined only in boundary-layer comparison. & Proof of
\cref{thm:tail}, after \eq{equ:substitution} \\
$w_\theta(a)$ & Integrable tail-proof control function $a^{-3/4}(1+\sqrt
a)e^{-\eta_\theta a}$, unrelated to the bridge weight $w$. & Same boundary-layer
comparison \\
$\overline B_r$; $\omega_s(v)$ & Reverse endpoint increments $B_1-B_{1-r}$ and
their normalized magnification $s^{-1/2}\overline B_{sv}$. Here $s=e^{-T}$. &
\Cref{equ:zoomdefs} \\
$f_{v,a}(z)$; $\kappa_\omega$ & Endpoint-modulus kernel and its time integral
along a magnified path. This $\kappa_\omega$ is not the Gaussian drift constant
$\kappa$. & \Cref{equ:zoomdefs,equ:kappadef} \\
$\mathcal M$; $\mathcal W_s^{(b)}$ & Lebesgue white noise representing $\mathcal
W$ and its rescaled local isonormal field at endpoint $b$. & Definitions before
\eq{equ:zoomidentity} \\
$b$ & In the endpoint-modulus section only, normalized endpoint
$B_1=(\XInf_0-\mu)/\sigma_{\mathrm T}$; not the bridge denominator
$b(x,\tau)$. & Opening of \sect{sec:modulus}; \cref{thm:LIL} \\
$J(\omega)$; $J_*$ & Local conditional-variance functional
$(2\pi)^{-1/2}\|\kappa_\omega\|_2^2$ and its sharp bound $8-4\sqrt2$. The
earlier tail-proof $J(z)$ is different. & \Cref{equ:Jstar} \\
$\widehat B$; $\mathcal B_T$ & Conditional realization walk and stationary
magnified walk used in the endpoint-modulus proof; $\mathcal B_T$ is a derived
process, not the original input grid $\mathcal B$. &
\Cref{equ:condreal,equ:tangentdef} \\
$\mathcal Y_T^{(b)}$ & Stationary tangent process at fixed normalized endpoint
$b$, constructed from independent walk and white-noise dilations. &
\Cref{equ:tangentdef,equ:tangentvar} \\
$S_h,U_h$ & Brownian scaling and white-noise dilation actions in the
tangent-process proof; distinct from the constant-extension operator $S_a$. &
Paragraph after \eq{equ:tangentdef} \\
$K_h$; $\chi_h$ & Annular-mixing proof: truncation level and clipping map. The
proof also uses local inner/outer annular cutoffs. & Proof of \cref{lem:annular}
\end{longtable}
\endgroup

\subsection{Preferred terms and distinct convergence
statements}\label{app:notation:terms}
\begingroup\small
\setlength{\tabcolsep}{5pt}
\renewcommand{\arraystretch}{1.16}
\begin{longtable}{@{}p{0.25\linewidth}p{0.68\linewidth}@{}}
\toprule Preferred term & Meaning and required distinction \\\midrule
\endfirsthead
\toprule Preferred term & Meaning and required distinction \\\midrule
\endhead\bottomrule\endfoot
Finite-$p$ path; \pInf limit path & Respectively the empirical-target and exact-target
paths driven by identical diffusion noise. Numerical discretization must be
stated separately. \\
Diffusion noise; sampling noise & Respectively the randomness of the
diffusion noise $\GCAL$ and the randomness of the target
patterns. The two sources are independent in the model. \\
Unbiased random walk & Preferred name for $B$ or its retained realization
$\mathcal B$. Its continuum mathematical definition is standard Brownian motion.
The transformed original finite-step path $B^\Delta$ has a different increment
variance. \\
Rescaled path difference & The prelimit object $\sqrt p(\Xp-\XInf)$, not the
exact limiting process $\Xi$. \\
Fluctuation process & The limit $\Xi_\tau$; conditionally Gaussian given
diffusion noise under the theorem's assumptions. \\
Universal process & The Gaussian-target normalized process $Z_T$, after removing
deterministic amplitude and clock. Universality is restricted to that target
family. \\
Hermite expansion & The infinite coefficient expansion; the Hermite cutoff,
numerical quadrature, and finite-$p$ approximation create distinct errors. \\
Conditional Gaussian law & A Gaussian law after fixing the retained path.
Averaging over that path generally gives a Gaussian mixture. Scalar scale
mixtures and vector covariance mixtures should be identified accordingly. \\
Stable convergence & Convergence tested jointly with bounded measurable
information in $\mathcal F_{\mathrm{drv}}$; stronger than convergence in
distribution, and equivalent to joint convergence with every $\mathcal
F_{\mathrm{drv}}$-measurable random element \cite[Chapter~3]{hauslerluschgy2015}. \\
Weak convergence & Convergence in distribution of random elements in the
specified function space. It does not assert almost-sure sample-by-sample
agreement. \\
Joint convergence & Convergence of the whole displayed tuple, retaining
dependence between its coordinates. The strip path determines only the used
driver segment. Stability relative to the full driver additionally uses
independence of its unused increments and the proof's measurable-test argument.
\\
Uniform topology & The norm topology of uniform path control. It does not
specify whether convergence is weak, stable, in probability, or almost sure. \\
Fixed-strip $C^1$ convergence & Uniform control of path and first derivative in
the topology on a fixed interval $[\tau_0,\beta]$, with $\tau_0>0$;
\eq{equ:fixedstriplimit}. \\
Full-interval $C$ convergence & The topology of continuous paths on $[0,\beta]$;
it asserts no continuous endpoint derivative or endpoint-moment convergence;
\eq{equ:fullint}. \\
Almost-sure endpoint convergence & A pathwise statement for the limiting process
as physical time tends to zero. It is a different limit from increasing the
number of patterns. \\
Conditional $L^2$; joint $L^2$ & Square-integrability over Gaussian coefficients
with the walk fixed, or over both sources of randomness. Endpoint conditional
finiteness need not imply finite unconditional second moment. \\
First-order surrogate & An approximation formed by adding $\Xi/\sqrt p$ to a
retained \pInf limit path, distinct from exact reconstruction of a finite-$p$ path. \\
Absolute median; RMS & The median of an absolute fluctuation and the square root
of its second moment. Neither is interchangeable with signed median or
conditional standard deviation. \\
\end{longtable}
\endgroup

Throughout, $\mathcal N(m,s^2)$ denotes a Gaussian law with mean $m$ and
variance $s^2$; $\E$, $\Prob$, $\Cov$, and $\Var$ denote expectation,
probability, covariance, and variance on the stated probability space.
Conditioning subscripts identify which randomness is held fixed. Generic
finite constants, dummy integration variables, integer indices, and local
cutoffs are defined where used and are not additional global parameters.

\section{Intermittency}
\label{sec:intermittency}\label{app:endpoint}
Conditionally on $B$, any finite vector of $Z$ is centered Gaussian with
covariance
\begin{equation}\label{equ:condcovmatrix}
K^B_{ij}=\big\langle
F_{T_i},F_{T_j}\big\rangle_{L^2(\phi)}=\sum_{n\ge1}A_n(u_{T_i})A_n(u_{T_j}).
\end{equation}
Thus one Brownian environment fixes the entire conditional covariance, while one
additional independent Gaussian sequence produces a process sample. Averaging
over $B$ gives the non-Gaussian covariance mixture.

Here and below, $W$ is the pattern-noise field $\mathcal{W}$ of
\eq{equ:HFZ}, independent of the diffusion noise.

\begin{lemma}[Derivative variance]\label{lem:derivvar}
The derivative $D_T=W(H_T)$ has conditional variance $V^\partial_T=\|H_T\|_2^2$.
Put $k=e^T$, $d=2k-1$, and $X=\widehat{X}_T\sim\mathcal{N}(0,(k-1)/k)$. Then
\begin{equation}\label{equ:Vpartial}
V^\partial_T=\frac{k(d+X^2)}{d^{5/2}}\exp\Big(\frac{kX^2}{d}\Big),\qquad
\E V^\partial_T=1,\qquad V^\partial_T\to0\quad\text{a.s.}
\end{equation}
For every $0<r<2$,
\begin{equation}\label{equ:Vmoments}
\sup_{T\ge0}e^{rT/4}\E(V^\partial_T)^{r/2}<\infty,\qquad
e^{rT/4}\E(V^\partial_T)^{r/2}\longrightarrow2^{-3r/4}(1-r/2)^{-1/2}.
\end{equation}
Consequently $\{\E\|H_T\|_2^r\}^{1/r}\le C_re^{-T/4}$.
\end{lemma}

\begin{proof}
Gaussian completion in \eq{equ:RT} gives \eq{equ:Vpartial}; its pathwise
asymptotic is $V^\partial_T\sim2^{-3/2}e^{-T/2}e^{B_1^2/2}$. For the moment
statement, write $X=\sqrt{(k-1)/k}\,G$ with $G\sim\mathcal{N}(0,1)$. Direct
substitution gives
\[
e^{rT/4}(V^\partial_T)^{r/2}=\Big(\frac{k}{d}\Big)^{3r/4}\left(1+\frac{k-1}{kd}G
^2\right)^{r/2}\exp\left\{\frac{r(k-1)}{2d}G^2\right\}.
\]
Because $k/d\le1$ and $(k-1)/d<1/2$, the right side is bounded by
$C_r(1+|G|^r)e^{rG^2/4}$, integrable
exactly for $r<2$. Dominated convergence proves \eq{equ:Vmoments}; the final
estimate is its $r$th root. Thus the
conditional variance vanishes in a typical Brownian environment even though its
mean remains
one.
\end{proof}

\section{Endpoint of $\Xi$ at $\tau=0$}
\label{sec:endpoint}
The variance in \eq{equ:Zcov} grows linearly, yet the process converges
pathwise.

\begin{theorem}[Endpoint]\label{thm:endpoint}
There exists $F_\infty\in L^2(\phi)$ almost surely such that
\[
F_T\to F_\infty\quad\text{in }L^2(\phi),\qquad Z_\infty:=W(F_\infty),\qquad
Z_T\to Z_\infty\quad\text{a.s.}
\]
The original process has an endpoint $\Xi_0=\sigmazero Z_\infty$ and is almost
surely H\"older continuous at $q=0$ with every exponent $\alpha<1/4$.
Furthermore,
\begin{equation}\label{equ:Zmoments}
\E|Z_\infty|^r<\infty\iff-1<r<2,
\end{equation}
$Z_\infty$ has a symmetric strictly positive smooth density, and for $0<r<2$,
\begin{equation}\label{equ:Zrates}
\|Z_T-Z_\infty\|_{L^r}=O(e^{-T/4}),\qquad
\|\Xi_{\beta q}-\Xi_0\|_{L^r}=O(\sigmazero q^{1/4}).
\end{equation}
There is no $L^2$ convergence.
For almost every fixed Brownian path, however, $Z_T\to Z_\infty$ in
conditional $L^2$.
\end{theorem}

\begin{proof}
From \eq{equ:Vpartial}, for almost every Brownian path,
$\|H_T\|_2^2\sim2^{-3/2}e^{-T/2}e^{B_1^2/2}$, so $\|H_T\|_2\le C_Be^{-T/4}$
eventually; since $t\mapsto\|H_t\|_2$ is almost surely continuous, enlarging
$C_B$ makes the bound hold for all $T\ge0$. Therefore $F_\infty=\int_0^\infty
H_t\dd t$ exists in $L^2(\phi)$ almost surely, and
\begin{equation}\label{equ:Ftail}
\|F_\infty-F_T\|_2\le4C_Be^{-T/4}.
\end{equation}
On the product extension of \cref{lem:isonormal}, define
$W(F_\infty)=\sum_{n\ge0}\langle F_\infty,\psi_n\rangle\xi_n$ in conditional
$L^2$. For
almost every $B$, conditional Tonelli gives
\[
\E_W\int_0^\infty|W(H_t)|\dd t=\sqrt{2/\pi}\int_0^\infty\|H_t\|_2\dd t<\infty.
\]
The Bochner identity gives $W(F_S-F_T)=\int_T^S W(H_t)\dd t$ for finite $S$; as
$S\to\infty$ the right side converges absolutely for almost every $(B,W)$, while
$W(F_S-F_T)\to W(F_\infty-F_T)$ in conditional $L^2$ and hence almost surely
along a subsequence, so the limits agree and $Z_T\to Z_\infty$ almost surely in
continuous time.

For the endpoint modulus, set
\[
K(q)=a_\lambda(q)F_{T_\lambda(q)}\quad(q>0),\qquad K(0)=F_\infty,
\]
where $a_\lambda=a$ and $T_\lambda=T$ are the functions of \eq{equ:clockdefs}. Since $T_\lambda'(q)=-\{a_\lambda(q)q\}^{-1}$,
\[
K'(q)=(\lambda-1)F_{T_\lambda(q)}-\frac{H_{T_\lambda(q)}}{q}.
\]
Using $e^{-T_\lambda(q)}=\lambda q/a_\lambda(q)$ and the preceding pathwise
bound gives
\[
\|K(q)-K(v)\|_2\le C_B\{|q-v|+|q^{1/4}-v^{1/4}|\}\le C_B'|q-v|^{1/4}.
\]
Conditionally on $B$, for every $m>4$, $\E_W|W(K(q)-K(v))|^m\le
C_{m,B}|q-v|^{m/4}$. Conditional Kolmogorov, a countable sequence $m\to\infty$,
and Fubini give a continuous endpoint and every H\"older exponent below $1/4$;
the resulting modification agrees with the canonical version of $q\mapsto
a_\lambda(q)Z_{T_\lambda(q)}$, both being continuous on $(0,1]$ and equal almost
surely at rationals, with the value at zero pinned by the almost-sure
convergence above.

At the endpoint ($\tau=0$, $u=1$), the space--time Hermite expansion involves
the coefficients  $A_n(U=1)$ of \eq{equ:Andef} (see also \prog{sample-Xi}).
Since
$F_T\to F_\infty$ in $L^2(\phi)$, $\langle
F_\infty,\psi_n\rangle=\lim_{T\to\infty}A_n(1-e^{-T})=A_n(1)$ for every $n$.
Parseval gives
\[
S_\infty:=\|F_\infty\|_2^2=\sum_{n\ge1}A_n(1)^2<\infty\quad\text{a.s.},\qquad
\E A_n(1)^2=\frac{2}{n+1},\qquad \E S_\infty=\infty.
\]
Conditionally on $B$, $Z_\infty\stackrel{\mathrm{law}}{=}\sqrt{S_\infty}\,N$.
For $1\le r<2$, Minkowski and \eq{equ:Vmoments} imply
\[
\big(\E
S_\infty^{r/2}\big)^{1/r}\le\int_0^\infty\big(\E(V^\partial_t)^{r/2}\big)^{1/r}
\dd t<\infty,
\]
because the integrand is asymptotic to a finite constant times $e^{-t/4}$. The
range $0<r<1$ follows from $x^r\le1+x$ applied to $x=S_\infty^{1/2}$ and the
already proved $r=1$ case. For negative moments, $A_1(1)=1$ gives
$S_\infty\ge1$, so finiteness is exactly the normal condition $r>-1$. At $r=2$,
$\E|Z_\infty|^2=\E S_\infty=\infty$, and all larger moments diverge. The
deterministic Gaussian coordinate in \eq{equ:firstcoeff} becomes
$Z_\infty=\xi_1+\mathcal{R}_\infty$ with independence; convolution with the
Gaussian density gives smoothness and strict positivity.

For \eq{equ:Zrates}, conditionally Gaussian increments and Minkowski give, for
$1\le r<2$,
\[
\|Z_\infty-Z_T\|_{L^r}\le(\E|N|^r)^{1/r}\int_T^\infty\big(\E(V^\partial_t)^{r/2}
\big)^{1/r}\dd t=O(e^{-T/4}).
\]
The case $0<r<1$ follows by monotonicity of $L^p$ quasi-norms. Finally,
\[
\Xi_{\beta q}-\Xi_0=\sigmazero
\{a_\lambda(q)(Z_{T_\lambda(q)}-Z_\infty)+(a_\lambda(q)-1)Z_\infty\}.
\]
The first term is $O_{L^r}(q^{1/4})$ and the second is $O_{L^r}(q)$, which
proves the physical-time estimate. $L^2$ convergence would force $Z_\infty\in
L^2$, a contradiction.
\end{proof}

The theorem gives $Z_T\to Z_\infty$ almost surely, while \eq{equ:Zcov} gives
$\E Z_T^2\sim2T$ and \eq{equ:Zmoments} gives $\E Z_\infty^2=\infty$. The RMS
is therefore not a typical-path envelope; rare Brownian environments dominate
second moments.

\section{Tail of the $\Xi_0$-distribution}
\label{sec:tail}
\begin{theorem}[Exact endpoint regular variation]\label{thm:tail}
For the parameter-free scalar one-Gaussian
process, let $S_\infty=\|F_\infty\|^2_{L^2(\phi)}$. Then
\begin{equation}\label{equ:tails}
\Prob(S_\infty>s)\sim\frac{2}{s\log s},\qquad
\Prob(|Z_\infty|>x)\sim\frac{1}{x^2\log x}.
\end{equation}
Thus $S_\infty$ is regularly varying with index $-1$, and $|Z_\infty|$ has a
regularly varying tail of index $-2$; both slowly varying factors and constants
in \eq{equ:tails} are exact.
\end{theorem}

\begin{proof}
Write
\[
p_r(z)=(2\pi r)^{-1/2}e^{-z^2/(2r)}.
\]
The change of variables $r=e^{-t}$ in \eq{equ:HFZ} gives
\begin{equation}\label{equ:Finfty}
F_\infty(y)=\frac{1}{\phi(y)}\int_0^1p_r(y-B_{1-r})\,\frac{y-B_{1-r}}{r}\dd r.
\end{equation}
Here and through \eq{equ:Cxidentity}, full signed integrals mean the
$L^2$-limits of compact truncations constructed below; all identities hold first
for those truncations and then by passage to the norm limit. Let $\mathbb{B}^0$
be a standard Brownian bridge on one space and set $B^x_t=tx+\mathbb{B}^0_t$ for
every $x\in\R$. Henceforth $\Prob_x,\E_x$ mean this jointly measurable canonical
conditional kernel and its measurable functionals. Condition on $x>0$, put
$L=x^2$, and set
\[
r=\frac{a}{x^2},\qquad y=x+\frac{z}{x},\qquad V^{(L)}_a=x(B_1-B_{1-a/L}),
\]
as well as
\[
h_a(w)=\frac{w}{\sqrt{2\pi}a^{3/2}}e^{-w^2/(2a)},\qquad
J_L(z)=\int_0^Lh_a(z+V^{(L)}_a)\dd a.
\]
All powers of $x$ in \eq{equ:Finfty} cancel, and the remaining Jacobian gives
the exact identity
\begin{equation}\label{equ:Cxidentity}
C_x:=xe^{-x^2/2}S_\infty=\sqrt{2\pi}\int_\R e^{z+z^2/(2L)}J_L(z)^2\dd z.
\end{equation}
Equivalently, with
\[
G_L(z)=(2\pi)^{1/4}e^{z/2+z^2/(4L)}J_L(z),
\]
one has $C_x=\|G_L\|^2_{L^2(\dd z)}$. To compare different $L$'s, use the same
$\widetilde{B}$ for every $L$ and recouple these conditional laws so that
\begin{equation}\label{equ:recoupling}
V^{(L)}_a=a+\widetilde{B}_a-\frac{a}{L}\widetilde{B}_L,
\end{equation}
where $\widetilde{B}$ is Brownian motion; the recoupling preserves each
fixed-$L$ conditional law. Hence the candidate boundary layer is
\begin{equation}\label{equ:boundarylayer}
J(z)=\int_0^\infty h_a(z+a+\widetilde{B}_a)\dd a,\qquad
\mathcal{C}=\sqrt{2\pi}\int_\R e^zJ(z)^2\dd z.
\end{equation}

 We record the estimate that makes this compact boundary-layer calculation
global. For every $1<\theta<3/2$, there is $K_\theta<\infty$ such that
\begin{equation}\label{equ:uniformmoment}
\sup_{x\ge1}\E_xC_x^\theta\le K_\theta,\qquad
C_x\longrightarrow\mathcal{C}\quad\text{in probability and in }L^1.
\end{equation}
More precisely, for every interval $I\subset(0,L)$, conditional Hilbert-valued
Minkowski gives
\begin{equation}\label{equ:minkowski}
\left\|\sqrt{x}e^{-L/4}\int_{a\in I}H_{\log(L/a)}\frac{\dd
a}{a}\right\|_{L^{2\theta}(\Omega_x;L^2(\phi))}
\le K_\theta\int_Ia^{-3/4}(1+\sqrt{a})e^{-\eta_\theta a}\dd a,\qquad
\eta_\theta=\frac{3-2\theta}{8}.
\end{equation}
Here an integral over an empty interval is zero. Taking $I=(0,\delta)$,
$I=(A,L)$, and $I=(0,L)$ gives respectively the small-layer, large-layer, and
uniform total bounds; $\Omega_x$ denotes the conditional probability space
associated with $\Prob_x$.

We now give the details. If $X_r=B_{1-r}$, direct Gaussian completion in the
exact derivative variance \eq{equ:Vpartial} gives
\begin{equation}\label{equ:Hlogr}
\|H_{-\log
r}\|_2^2=r^{1/2}\,\frac{2-r+rX_r^2}{(2-r)^{5/2}}\exp\left\{\frac{X_r^2}{2-r}
\right\}.
\end{equation}
Given $B_1=x$, $X_r\sim\mathcal{N}((1-r)x,r(1-r))$. Put
\[
A_\theta(r)=2-r-2\theta r(1-r),\qquad g_\theta(r)=\frac{(1-r)^2}{2A_\theta(r)}.
\]
The Gaussian exponential-moment formula, including the polynomial in
\eq{equ:Hlogr}, yields
\begin{equation}\label{equ:expmomentbound}
\{\E_x\|H_{-\log r}\|_2^{2\theta}\}^{1/(2\theta)}\le K_\theta
r^{1/4}(1+\sqrt{r}\,x)e^{g_\theta(r)x^2}.
\end{equation}
For $1<\theta<3/2$, $A_\theta$ stays positive and the exact identity
\[
\frac14-g_\theta(r)=\frac{r(3-2\theta)+2r^2(\theta-1)}{4A_\theta(r)}\ge\eta_
\theta r
\]
holds. Conditional Minkowski, followed by $a=x^2r$, therefore gives
\begin{equation}\label{equ:substitution}
x^{1/2}e^{-x^2/4}\int_{A/x^2}^1\{\E_x\|H_{-\log
r}\|_2^{2\theta}\}^{1/(2\theta)}\frac{\dd r}{r}
\le K_\theta\int_A^{x^2}a^{-3/4}(1+\sqrt{a})e^{-\eta_\theta a}\dd a.
\end{equation}
This proves the uniform moment bound and \eq{equ:minkowski}. For
$I\subset(0,L)$, denote the corresponding
time-restricted vectors by $G^I_L$ and $G^I$. The unitary
$U_xf(z)=x^{-1/2}\phi(x+z/x)^{1/2}f(x+z/x)$ satisfies
\[
U_x\left[\sqrt{x}e^{-L/4}\int_IH_{\log(L/a)}\frac{\dd a}{a}\right]=G^I_L,
\]
so \eq{equ:minkowski} controls exactly these vectors. Put $q=2\theta$ and
$w_\theta(a)=a^{-3/4}(1+\sqrt{a})e^{-\eta_\theta a}$. For fixed
$0<\delta<A$ and $L\ge2A$, $\widetilde{B}_L/L\to0$ a.s.,
$\sup_{L\ge1}|\widetilde{B}_L|/L<\infty$ a.s., and
$|G^{[\delta,A]}_L(z)|+|G^{[\delta,A]}(z)|\le
K_{\delta,A,\omega}(1+|z|)e^{-c_{\delta,A}z^2+z/2}$, hence
$G^{[\delta,A]}_L\to G^{[\delta,A]}$ a.s.\ in $L^2_z$. Fatou gives
$\|G^I\|_{L^q(\Omega;L^2_z)}\le K_\theta\int_Iw_\theta$ for compact $I$;
applying this to
differences, and using $w_\theta\in L^1(0,\infty)$, defines the improper tangent
vector and makes both end
remainders small in $L^q(\Omega;L^2_z)$, uniformly in $L$. With
$R^{\delta,A}_L=G_L-G^{[\delta,A]}_L$ and $R^{\delta,A}=G-G^{[\delta,A]}$, the
exact three-piece inequality is
\[
\|G_L-G\|_2\le\|R^{\delta,A}_L\|_2+\|G^{[\delta,A]}_L-G^{[\delta,A]}\|_2+\|R^{
\delta,A}\|_2.
\]
First choose $\delta,A$, then let $L\to\infty$: this proves $G_L\to G$ in
probability; the total $q$-bound makes
$C_x=\|G_L\|_2^2$ uniformly integrable and proves \eq{equ:uniformmoment}.
Kernel Fubini is first used on $[\delta,A]^2$, and the
same $q>2$ limit then passes expected squared norms to the full range. Notice
that \eq{equ:substitution} also controls
excursions at $a\asymp x^2$; a compact tangent argument alone would not do so.

The mean of the tangent factor is explicit. For $0<a\le b$, Gaussian completion
gives
\begin{equation}\label{equ:tangentmean}
\int_\R e^z\E\{h_a(z+a+\widetilde{B}_a)h_b(z+b+\widetilde{B}_b)\}\dd
z=\frac{e^{-b/4}(b+2)}{8\sqrt{\pi}\,b^{3/2}}.
\end{equation}
Integrating over the two time triangles and using the two elementary gamma
integrals gives
\begin{equation}\label{equ:ECformula}
\E\mathcal{C}=2\sqrt{2\pi}\int_0^\infty\!\!\int_0^b\frac{e^{-b/4}(b+2)}{8\sqrt{
\pi}\,b^{3/2}}\dd a\dd b=2\sqrt{2\pi}.
\end{equation}

It remains to transfer the boundary layer without losing its constant. The same
estimate implies
\begin{equation}\label{equ:Sthetabound}
\E_xS_\infty^\theta\le K_\theta x^{-\theta}e^{\theta x^2/2},\quad x\ge1,\qquad
\sup_{0\le x\le1}\E_xS_\infty^\theta<\infty.
\end{equation}
The bounded-$x$ assertion is separate from the degenerate substitution $a=x^2r$:
by \eq{equ:expmomentbound} and
conditional Minkowski,
\[
\sup_{0\le x\le1}\{\E_xS_\infty^\theta\}^{1/(2\theta)}\le\sup_{0\le
x\le1}\int_0^1\{\E_x\|H_{-\log r}\|_2^{2\theta}\}^{1/(2\theta)}\frac{\dd r}{r}
\le K_\theta\int_0^1r^{-3/4}\dd r<\infty.
\]
Consequently, for $R_s=(1-\varepsilon)\sqrt{2\log s}$, Markov's inequality shows
\begin{equation}\label{equ:smallxbound}
\int_0^{R_s}\phi(x)\Prob(S_\infty>s\mid B_1=x)\dd x=o\{(s\log s)^{-1}\}.
\end{equation}
On $x>1$, use $c=sxe^{-x^2/2}$. This map is decreasing and
\begin{equation}\label{equ:changeofvar}
\phi(x)\dd x=-\frac{\dd c}{\sqrt{2\pi}\,s(x^2-1)}.
\end{equation}
If $x_s(c)$ is its large inverse branch, then $x_s(c)^2/(2\log s)\to1$ for fixed
$c$. On the transformed support
corresponding to $x\ge R_s$, for every fixed $\varepsilon\in(0,1)$,
\[
\frac{\log s}{x_s(c)^2-1}\le K_\varepsilon,\qquad
\Prob_{x_s(c)}(C_{x_s(c)}>c)\le\min\{1,K_\theta c^{-\theta}\}.
\]
Extend the transformed integrand by zero outside that support. At every
continuity point of the law
of $\mathcal{C}$, $\Prob_{x_s(c)}(C_{x_s(c)}>c)\to\Prob(\mathcal{C}>c)$; the
exceptional points, where the law of $\mathcal{C}$ has a Dirac delta function,
are countable. Dominated convergence,
followed by $\int_0^\infty\Prob(\mathcal{C}>c)\dd c=\E\mathcal{C}$, and
\eq{equ:smallxbound} therefore give
\[
\Prob(S_\infty>s,\,B_1>0)\sim\frac{\E\mathcal{C}}{2\sqrt{2\pi}\,s\log
s}=\frac{1}{s\log s}.
\]
The reflection $B\mapsto-B$, $y\mapsto-y$ doubles this equivalent and proves the
first formula in \eq{equ:tails}.

Finally, conditionally on $B$,
$Z_\infty\stackrel{\mathrm{law}}{=}\sqrt{S_\infty}\,N$, with an independent
standard normal $N$. Breiman's
lemma \cite{breiman1965}, applied to the regularly varying variable $S_\infty$,
applies because $\E(N^2)^{1+\delta}<\infty$ for every
$\delta>0$. Together with $\E N^2=1$, it yields
\[
\Prob(|Z_\infty|>x)=\Prob(S_\infty
N^2>x^2)\sim\frac{2}{x^2\log(x^2)}=\frac{1}{x^2\log x},
\]
as claimed.
\end{proof}

\section{Endpoint modulus}\label{sec:modulus}
We first isolate the stationary process seen under endpoint magnification. Put
$s=e^{-T}$, $b=B_1$, and
\begin{equation}\label{equ:zoomdefs}
\begin{gathered}
\overline{B}_r=B_1-B_{1-r},\qquad \omega_s(v)=s^{-1/2}\overline{B}_{sv},\\
f_{v,a}(z)=(z+a)v^{-3/2}e^{-(z+a)^2/(2v)},
\end{gathered}
\end{equation}
and write
\begin{equation}\label{equ:kappadef}
\kappa_\omega(z)=\int_0^1f_{v,\omega(v)}(z)\dd v.
\end{equation}
Represent $W$ by a Lebesgue white noise $\mathcal{M}$, so
$W(f)=\mathcal{M}(f\sqrt{\phi})$, and define
\[
\mathcal{W}^{(b)}_s(g)=s^{-1/4}\int_\R
g\Big(\frac{y-b}{\sqrt{s}}\Big)\mathcal{M}(\dd y).
\]
For each $s$, this is an isonormal field over $L^2(\dd z)$. The changes of
variables $r=sv$ and $y=b+\sqrt{s}\,z$
in $F_\infty-F_T=\int_0^sH_{-\log r}\dd r/r$, with $H$ as in \eq{equ:HFZ},
give the exact identity
\begin{equation}\label{equ:zoomidentity}
e^{T/4}(Z_\infty-Z_T)=(2\pi)^{-1/4}\,\mathcal{W}^{(b)}_{e^{-T}}\Big(e^{(b+e^{-T/
2}\,\cdot)^2/4}\kappa_{\omega_{e^{-T}}}\Big).
\end{equation}

Completion of the square gives
\begin{equation}\label{equ:finner}
\langle
f_{v,a},f_{w,c}\rangle=\sqrt{2\pi}\,(v+w)^{-3/2}\left(1-\frac{(a-c)^2}{v+w}
\right)e^{-(a-c)^2/\{2(v+w)\}}.
\end{equation}
Since $(1-u)e^{-u/2}\le1$,
\begin{equation}\label{equ:Jstar}
J(\omega):=(2\pi)^{-1/2}\|\kappa_\omega\|_2^2\le
J_*:=\int_0^1\!\!\int_0^1(v+w)^{-3/2}\dd v\dd w=8-4\sqrt{2}.
\end{equation}
Equality holds at $\omega=0$, and $J(\omega)>0$ since $\kappa_\omega>0$ on
$(\|\omega\|_\infty,\infty)$. Brownian full support
shows $\esssup J(\mathbb{B})=J_*$ for Brownian motion $\mathbb{B}$: first
discard $v<\eta$, whose strips contribute at least
$-2e^{-3/2}O(\sqrt{\eta})$ because $(1-u)e^{-u/2}\ge-2e^{-3/2}$, while on
$\{\sup_{[0,1]}|\mathbb{B}|\le\delta\}$ the exponent
satisfies $u\le2\delta^2/\eta$ on $[\eta,1]^2$; then send $\eta\downarrow0$.

For every $b\in\R$, use the jointly measurable canonical conditional realization
\begin{equation}\label{equ:condreal}
\overline{B}_r=rb+(1-r)\widehat{B}_{r/(1-r)},\qquad 0\le r<1.
\end{equation}
The right side has continuous value $b$ at $r=1$; $\widehat{B}$ is Brownian
motion independent of $\mathcal{M}$. Set
\begin{equation}\label{equ:tangentdef}
\mathcal{B}_T(v)=e^{T/2}\widehat{B}_{e^{-T}v},\qquad
\mathcal{Y}^{(b)}_T=(2\pi)^{-1/4}e^{b^2/4}\,\mathcal{W}^{(b)}_{e^{-T}}(\kappa_{
\mathcal{B}_T}).
\end{equation}
The two-sided actions $S_h\widehat{B}(t)=e^{h/2}\widehat{B}(e^{-h}t)$ and
$U_hg(z)=e^{h/4}g(e^{h/2}z)$ are mixing (Lamperti--OU
and white-noise dilation). Their independent product has $\mathcal{Y}^{(b)}$ as
a stationary factor, so $\mathcal{Y}^{(b)}$ is
stationary and ergodic. Conditionally on $\mathcal{B}_T$, it is centered
Gaussian with variance
\begin{equation}\label{equ:tangentvar}
\Var(\mathcal{Y}^{(b)}_T\mid\mathcal{B}_T)=e^{b^2/2}J(\mathcal{B}_T)\in(0,e^{b^2
/2}J_*].
\end{equation}

\begin{lemma}[Annular mixing of the tangent process]\label{lem:annular}
For fixed $b\in\R$, there are $c,C>0$ such that,
for all sufficiently large $h$, all $T\in\R$, and $x,y\ge1$,
\begin{equation}\label{equ:mixing}
\Big|\Prob\big(\mathcal{Y}^{(b)}_T>x,\mathcal{Y}^{(b)}_{T+h}>y\big)-\Prob\big(
\mathcal{Y}^{(b)}_T>x\big)\Prob\big(\mathcal{Y}^{(b)}_{T+h}>y\big)\Big|\le
Ce^{-ch}.
\end{equation}
The same estimate holds after changing either or both signs.
\end{lemma}

\begin{proof}
Fix $0<a<1/4$, let $K_h=e^{ah}/4$, and let $\chi_h(u)=(-K_h)\vee u\wedge K_h$.
Define
\[
\kappa^{[h]}_\omega(z)=\mathbf{1}_{\{e^{-ah}\le|z|\le
e^{ah}\}}\int_{e^{-ah}}^1f_{v,\chi_h(\omega(v))}(z)\dd v,
\]
and define $\mathcal{Y}^{[h]}_T$ from \eq{equ:tangentdef} with this index.
Thus we remove small $v$, clip the center, and retain only
an annulus of white noise.

If $O_u=e^{u/2}\widehat{B}_{e^{-u}}$, then $\mathcal{B}_T(v)=\sqrt{v}\,O_{T-\log
v}$; hence the truncated center uses only the OU block
$T\le u\le T+ah$. In the original white-noise coordinate, the retained annulus
is
\[
\{u:e^{-T/2-ah}\le|u-b|\le e^{-T/2+ah}\}.
\]
The annuli are disjoint and the OU blocks are separated by $(1-a)h$. With
\[
\alpha_{OU}(g)=\sup\{|\Prob(E\cap F)-\Prob(E)\Prob(F)|:E\in\sigma(O_u:u\le0),\
F\in\sigma(O_u:u\ge g)\}\le Ce^{-g/2},
\]
conditioning on $O$ and integrating the independent annular noises turns two
truncated events into
bounded functions of the separated OU blocks; their covariance is at most
$4\alpha_{OU}((1-a)h)$, proving
the truncated bound.

It remains to remove the truncation. Uniformly in the center path,
\[
\left\|\int_0^{e^{-ah}}f_{v,\omega(v)}\dd v\right\|_2\le Ce^{-ah/4},\qquad
\left\|\mathbf{1}_{\{|z|<e^{-ah}\}}\int_{e^{-ah}}^1f_{v,\omega(v)}\dd
v\right\|_2\le Che^{-ah/2}.
\]
On $\sup_{v\in[e^{-ah},1]}|\mathcal{B}_T(v)|\le K_h$, the outer remainder is
$O(e^{-ce^{2ah}})$; the complement has the same-order
Gaussian maximal bound. Conditional Gaussian tails consequently imply, for some
$c_0>0$,
\begin{equation}\label{equ:truncerror}
\sup_T\Prob\{|\mathcal{Y}^{(b)}_T-\mathcal{Y}^{[h]}_T|>e^{-c_0h}\}\le
Ce^{-c_0h}.
\end{equation}
Finally, every centered normal variance mixture has, for $u\ne0$, the density
bound
\[
\sup_{v>0}(2\pi v)^{-1/2}e^{-u^2/(2v)}=\frac{e^{-1/2}}{\sqrt{2\pi}\,|u|}.
\]
Put $\epsilon=e^{-c_0h}$, $X=\mathcal{Y}^{(b)}_T$, $X'=\mathcal{Y}^{[h]}_T$, and
define $Z,Z'$ at $T+h$. For $x\ge1$,
\[
\{X>x\}\,\triangle\,\{X'>x\}\subset\{|X-X'|>\epsilon\}\cup\{|X-x|\le\epsilon\},
\]
so \eq{equ:truncerror} and the density bound give $d_x\le C\epsilon$, and
similarly $d_y\le C\epsilon$; the original indicator covariance
differs from the truncated one by at most $2(d_x+d_y)$. This proves the lemma,
and the same argument
at $\pm x,\pm y$ proves all signed cases.
\end{proof}

\begin{theorem}[Sharp continuous-time endpoint LIL]\label{thm:LIL}
Let the scalar target be $\mathcal{N}(\mu,\sigmazero^2)$, put
$\lambda=\beta/\sigmazero^2$, and take the canonical common-noise endpoint
version from \cref{thm:universal,thm:endpoint}. With
\[
b=\frac{\XInf_0-\mu}{\sigmazero},\qquad J_*=8-4\sqrt{2},
\]
almost surely,
\begin{align}
\limsup_{\tau\downarrow0}\frac{\Xi_\tau-\Xi_0}{\tau^{1/4}\sqrt{2\log
T_\lambda(\tau/\beta)}}&=\sigmazero^{1/2}e^{b^2/4}\sqrt{J_*},\label{equ:LILsup}
\\
\liminf_{\tau\downarrow0}\frac{\Xi_\tau-\Xi_0}{\tau^{1/4}\sqrt{2\log
T_\lambda(\tau/\beta)}}&=-\sigmazero^{1/2}e^{b^2/4}\sqrt{J_*},\label{equ:LILinf}
\end{align}
where $T_\lambda(q)=\log\{[1+(\lambda-1)q]/(\lambda q)\}$. Equivalently, the
square-root factor can be replaced by
$\sqrt{2\log\log(\beta/\tau)}$. In particular,
\begin{equation}\label{equ:LILabs}
\limsup_{\tau\downarrow0}\frac{|\Xi_\tau-\Xi_0|}{\tau^{1/4}\sqrt{2\log\log(\beta
/\tau)}}=\sigmazero^{1/2}e^{b^2/4}\sqrt{8-4\sqrt{2}}.
\end{equation}
This concerns the already-formed fluctuation limit, not a simultaneous
finite-$p$ limit.
\end{theorem}

\begin{proof}
The bridge identity and the common-noise difference are translation invariant:
shifting the
target, reference endpoint, and both paths by $-\mu$ reduces the statement to
the centered Gaussian
specialization used in \cref{thm:universal,thm:endpoint}. Fix $b\in\R$ in the
regular conditional construction above
and put $V_*=e^{b^2/2}J_*$ and $\mathcal{Y}_T=\mathcal{Y}^{(b)}_T$. The ceiling
and essential-supremum statement in \eqfromto{equ:Jstar}{equ:tangentvar}
give
\begin{equation}\label{equ:varceiling}
\lim_{x\to\infty}x^{-2}\log\Prob(\mathcal{Y}_0>x)=-\frac{1}{2V_*},
\end{equation}
and likewise for $-\mathcal{Y}_0$. Indeed, the variance ceiling gives the upper
bound; for the lower bound
restrict to the positive-probability event where the conditional variance
exceeds $(1-\delta)V_*$, use Mills'
bound, and let $\delta\downarrow0$.

We first prove the LIL on integer log times. The Gaussian ceiling and the first
Borel--Cantelli
lemma give the upper bound at $(1+\varepsilon)\sqrt{2V_*\log n}$. For the lower
bound choose $r>1$ and $\delta>0$ with
$\alpha=r(1-\varepsilon)^2/(1-\delta)<1$, and let $n_k=\lfloor k^r\rfloor$.
Mills' lower bound on the event of variance above
$(1-\delta)V_*$ gives
\[
\Prob\{\mathcal{Y}_{n_k}>(1-\varepsilon)\sqrt{2V_*\log n_k}\}\ge c(\log
k)^{-1/2}k^{-\alpha}.
\]
This series diverges. Summing over $k\ge K_1$, with $K_1$ chosen so that the
thresholds exceed one and consecutive
gaps exceed the lemma's threshold, \cref{lem:annular} and $n_{k+1}-n_k\asymp
k^{r-1}$ make the sum of all pairwise covariance errors
finite. If $S_N$ counts these exceedances, then $\Var S_N\le\E S_N+C$; Chebyshev
along a subsequence
and Borel--Cantelli imply infinitely many exceedances. Apply the same argument
to $-\mathcal{Y}$ and send
$\varepsilon\downarrow0$:
\begin{equation}\label{equ:latticeLIL}
\limsup_{n\to\infty}\frac{\mathcal{Y}_n}{\sqrt{2\log n}}=\sqrt{V_*},\qquad
\liminf_{n\to\infty}\frac{\mathcal{Y}_n}{\sqrt{2\log n}}=-\sqrt{V_*}.
\end{equation}

To pass to continuous log time, put
$\kappa_{\omega,r}=\int_0^rf_{v,\omega(v)}\dd v$,
$(U_hg)(z)=e^{h/4}g(e^{h/2}z)$, and $(R_h\omega)(v)=e^{h/2}\omega(e^{-h}v)$.
Brownian and white-noise scaling give
\[
\mathcal{B}_{T+h}=R_h\mathcal{B}_T,\qquad
\mathcal{W}^{(b)}_{e^{-(T+h)}}(g)=\mathcal{W}^{(b)}_{e^{-T}}(U_hg),\qquad
U_h\kappa_{R_h\omega}=e^{h/4}\kappa_{\omega,e^{-h}}.
\]
Together with $\|\kappa_{\omega,r}\|_2^2\le\sqrt{2\pi}J_*\sqrt{r}$ and
$\|f_{v,a}\|_2\le Cv^{-3/4}$, the last identity yields
\begin{equation}\label{equ:kappalip}
\|U_h\kappa_{R_h\omega}-\kappa_\omega\|_2\le Ch,\qquad 0\le h\le1.
\end{equation}
Conditional Gaussian moments and fractional Sobolev embedding therefore give,
for every $\gamma<1$
and $p<\infty$,
\begin{equation}\label{equ:holdermoment}
\E\left[\left\{\sup_{0\le
s<t\le1}\frac{|\mathcal{Y}_t-\mathcal{Y}_s|}{|t-s|^\gamma}\right\}^p\right]<
\infty.
\end{equation}
(Choose $q>\max(p,(1-\gamma)^{-1})$ and $\theta\in(\gamma+q^{-1},1)$ in the
one-dimensional fractional Sobolev inequality.)

For the continuous upper bound, place a mesh $n^{-r}$ in each $[n,n+1]$, where
$0<r<(1+\varepsilon/2)^2-1$.
The variance ceiling makes the sum of all mesh-point probabilities above
$(1+\varepsilon/2)\sqrt{2V_*\log n}$ finite.
If $H_n$ is the block H\"older seminorm in \eq{equ:holdermoment}, uniform over
blocks by stationarity, choose $p$ with $r\gamma p>1$; Markov's inequality makes
\[
\sum_n\Prob\{H_nn^{-r\gamma}>(\varepsilon/2)\sqrt{2V_*\log n}\}<\infty.
\]
Thus the lattice lower bounds and the gridded upper bound yield
\begin{equation}\label{equ:contLIL}
\limsup_{T\to\infty}\frac{\mathcal{Y}_T}{\sqrt{2\log T}}=\sqrt{V_*},\qquad
\liminf_{T\to\infty}\frac{\mathcal{Y}_T}{\sqrt{2\log T}}=-\sqrt{V_*}.
\end{equation}

We finally transfer this result from the tangent to the exact bridge zoom,
uniformly on each unit
block. Write $A_T=e^{T/4}(Z_\infty-Z_T)$, $s=e^{-T}$, and
\[
G_T(z)=e^{(b+\sqrt{s}z)^2/4}\kappa_{\omega_s}(z),\qquad
G^0_T(z)=e^{b^2/4}\kappa_{\mathcal{B}_T}(z).
\]
Put $r=sv$. The reversed bridge gives
\[
\omega_s(v)-\mathcal{B}_T(v)=\sqrt{s}\,vb+s^{-1/2}\{(1-r)\widehat{B}_{r/(1-r)}-
\widehat{B}_r\}.
\]
On $T\in[n,n+1]$, $0\le r/(1-r)-r\le2e^{-2n}$; the a.s.\ Brownian modulus at
that scale and the
bound from zero at scale $e^{-n}$ give, uniformly on the block,
\[
\sup_{T\in[n,n+1]}\|\omega_{e^{-T}}-\mathcal{B}_T\|_\infty\le
C_b\sqrt{n}\,e^{-n/2},\qquad
\sup_{T\in[n,n+1]}(\|\omega_{e^{-T}}\|_\infty+\|\mathcal{B}_T\|_\infty)\le
C_b\sqrt{n}.
\]
For $\delta_n=e^{-n/2}$, Minkowski and $\|\partial_af_{v,a}\|_2\le Cv^{-5/4}$
give
\[
\|\kappa_{\omega_s}-\kappa_{\mathcal{B}_T}\|_2\le2C\delta_n^{1/4}+C\|\omega_s-
\mathcal{B}_T\|_\infty\int_{\delta_n}^1v^{-5/4}\dd v\le C_be^{-n/8}.
\]
On $|z|\le n$, the variance ceiling and
\[
\sup_{|z|\le n}|e^{(b+\sqrt{s}z)^2/4}-e^{b^2/4}|\le C_b(ne^{-n/2}+n^2e^{-n})
\]
give $\|\mathbf{1}_{\{|z|\le n\}}(G_T-G^0_T)\|_2\le C_be^{-n/8}$. On $|z|>n$,
the path bounds imply $|a|\le C_b\sqrt{n}$ and, for
$0<v\le1$,
\[
-\frac{(z+a)^2}{v}+\frac{(b+\sqrt{s}z)^2}{2}\le C_b-\frac{z^2}{8v}.
\]
Consequently Minkowski gives
$\|\mathbf{1}_{\{|z|>n\}}G_T\|_2+\|\mathbf{1}_{\{|z|>n\}}G^0_T\|_2\le
C_be^{-c_bn^2}$, uniformly on the block.
Combining the interior and exterior pieces yields
\begin{equation}\label{equ:epsn}
\varepsilon_n:=\sup_{T\in[n,n+1]}\|G_T-G^0_T\|_2\le
C_be^{-n/8}\quad\text{eventually almost surely.}
\end{equation}

For completeness, pointwise index control suffices uniformly here. In the
original white-noise
coordinate the index of $A_T$ is $P_T=e^{T/4}(F_\infty-F_T)\sqrt{\phi}$, and
$\dot{P}_T=P_T/4-e^{T/4}H_T\sqrt{\phi}$. Completing
the square after $y=b+\sqrt{s}z$ bounds the second term on every late unit
block; the tangent index has
the same Lipschitz bound by \eq{equ:kappalip}. Hence, conditionally on
$\widehat{B}$, the Gaussian error $E_T=A_T-\mathcal{Y}_T$
has
\[
\sup_{T\in[n,n+1]}\sd(E_T)\le C\varepsilon_n,\qquad d_n(S,T)\le C_b|S-T|.
\]
\begin{sloppypar}
Its covering number is at most $1+C_b/u$ for $0<u<2C\varepsilon_n$. Put
$\sigma_n=C\varepsilon_n$ and $m_n=\E[\sup_{T\in[n,n+1]}|E_T|\mid\widehat{B}]$.
Dudley applied to $E_T-E_n$, plus the anchor $\E(|E_n|\mid\widehat{B})\le
C\varepsilon_n$, gives
\end{sloppypar}
\[
m_n\le
C_b\varepsilon_n\{1+\sqrt{\log(1+C_b/\varepsilon_n)}\}=O_b(\sqrt{n}\,e^{-n/8})=o
(e^{-n/16});
\]
the Lipschitz index map also gives separability. For $x_n=e^{-n/16}$,
conditional Borell after subtracting
$m_n$ gives
\[
\Prob\{\sup_{T\in[n,n+1]}|E_T|>x_n\mid\widehat{B}\}\le2\exp\{-(x_n-m_n)^2/(2
\sigma_n^2)\}\le2\exp\{-c_be^{n/8}\}.
\]
This is summable, so conditional Borel--Cantelli and Fubini prove
\begin{equation}\label{equ:transfer}
\sup_{T\in[n,n+1]}|A_T-\mathcal{Y}_T|\longrightarrow0\quad\text{almost surely.}
\end{equation}
Thus \eq{equ:contLIL} is also the signed LIL for $A_T$.

Now put $q=[1+\lambda(e^T-1)]^{-1}$, $a=1+(\lambda-1)q$, and $\tau=\beta q$. The
universal representation gives
the exact conversion
\begin{equation}\label{equ:conversion}
\frac{\Xi_{\beta q}-\Xi_0}{(\beta
q)^{1/4}}=-\sigmazero^{1/2}a^{3/4}A_T+\sigmazero\beta^{-1/4}(\lambda-1)q^{3/4}
Z_\infty.
\end{equation}
The second term is negligible after division by $\sqrt{2\log T}$, $a\to1$, and
the minus sign exchanges
the signed limits. Finally, $T_\lambda(\tau/\beta)=\log(\beta/\tau)+O(1)$, so
$\log T_\lambda(\tau/\beta)=\log\log(\beta/\tau)+o(1)$. This
proves the theorem for fixed $b$; the conditional construction and Fubini give
the unconditional
statement.
\end{proof}

\begin{corollary}[Exact endpoint H\"older threshold]\label{cor:holder}
Almost surely,
\[
\limsup_{\tau\downarrow0}\frac{|\Xi_\tau-\Xi_0|}{\tau^{1/4}}=\infty;
\]
hence no modification is H\"older-$1/4$ at the endpoint, whereas every exponent
below $1/4$ holds by
\cref{thm:endpoint}.
\end{corollary}

\begin{proof}
This is immediate from \eq{equ:LILabs}; modification invariance follows by
restricting to the deterministic
log-time lattice used in \eq{equ:latticeLIL}.
\end{proof}

\clearpage
\phantomsection\label{supplement:start}
\section*{Supplementary material}
\setcounter{section}{0}\setcounter{equation}{0}\setcounter{figure}{0}\setcounter{table}{0}
\renewcommand{\thesection}{S\arabic{section}}\renewcommand{\theHsection}{S\arabic{section}}
\renewcommand{\theequation}{S\arabic{equation}}\renewcommand{\theHequation}{S\arabic{equation}}
\renewcommand{\thefigure}{S\arabic{figure}}\renewcommand{\theHfigure}{S\arabic{figure}}
\renewcommand{\thetable}{S\arabic{table}}\renewcommand{\theHtable}{S\arabic{table}}
\crefname{appendix}{Supplement}{Supplement}\Crefname{appendix}{Supplement}{Supplement}
Sections, equations and figures numbered with an S belong to this supplement; all other numbers refer to the main text.

\section{Bridge measure and algorithms}\label{app:algorithms}
\subsection{Normalized bridge measure and the HBK scheme}
In the HBK framework~\cite{holtzman2026}, the reference position
$\xbeta\sim\pibeta$ is sampled first. A path is then sampled that
effectively connects $\xbeta$ to any of the  $p$ patterns with equal probability
through a Brownian bridge. The normalization of this conditional bridge-mixture
path measure is \eqtwo{equ:Fundamental1}{equ:Fundamental2}, with the free heat
kernel \eq{equ:FreeFormula} that corresponds to the density matrix of a free
quantum particle. Repeated convolution proves \eq{equ:Fundamental2}. This
equation also establishes why  the inverse
endpoint kernel must appear in the weights.

In the HBK backward construction for finite $\Deltau$ (not analyzed in the
present paper), the Gaussian bridge provisionally points towards a pattern at
$\tau=0$ that is resampled at each step. This discrete, exact, construction
has three sources of noise, namely the sampling noise of patterns and, at each
time step, the pattern-selection noise and the diffusion noise. Its small-step
(that is, $\Deltau \to 0$) posterior-mean limit is implemented in
\prog{HBK-backward}. In its $\Deltau \to 0$ limit, the Gaussian bridge points
towards a weighted mean of patterns, and has two sources of noise, namely the
sampling noise and the diffusion noise. See HBK for a detailed discussion of the
two variants of the backward construction. The continuous-time bridge-mixture
backward diffusion and its comparison under identical diffusion noise are the
objects of the present paper and, in particular, of our limit theorems. In our
numerical checks, we implement the continuous construction with small values of
$\Deltau$ for which the constructed paths are in the continuous limit for all
practical purposes.

\subsection{Derivation of the finite-step noise dictionary}
\label{app:stepdictionary}
Write $\tau'=\tau-\Deltau$, $q'=\tau'/\beta$, $a'=a(q')$, and $a=a(q)$.
Gaussian completion gives $m_\infty(x,\tau)=(x-qx_\beta)/a$.
The mean update of \progn{HBK-backward} is therefore
\[
(1-\Deltau/\tau)x+(\Deltau/\tau)m_\infty(x,\tau)
=q'x_\beta+\frac{a'}a(x-qx_\beta).
\]
If $\eta_\tau=\sqrt{\Deltau(1-\Deltau/\tau)}\,\gamma_\tau$ is its actual
Gaussian increment, the normalized discrete path satisfies exactly
\begin{equation}\label{equ:discretedict}
B^{\Delta}_{u(q')}=B^{\Delta}_{u(q)}+
\frac{\eta_\tau}{\sigmazero a'},\qquad B^{\Delta}_0=0.
\end{equation}
Substitution in \eq{equ:AffinePath} reproduces every discrete position,
including the target step, to arithmetic precision. But this transformed
walk has increment variance
\[
\frac{\Deltau(1-\Deltau/\tau)}{\sigmazero^2(a')^2},
\quad\hbox{whereas}\quad
\Delta u=u(q')-u(q)=\frac{\Deltau}{\sigmazero^2aa'}.
\]
The former is smaller; it is zero in the last step. For exact Gaussian
\pInf transition sampling one instead uses
\begin{equation}\label{equ:exactwidth}
\eta_\tau^*=\sqrt{\Deltau\,a'/a}\,\gamma_\tau,
\qquad \Delta B=\eta_\tau^*/(\sigmazero a')
=\sqrt{\Delta u}\,\gamma_\tau.
\end{equation}
Thus the two exact statements are algebraic remapping of the original
finite-step path and Gaussian sampling with the corrected width. Their
continuum limits agree on positive-time strips. A graph showing roundoff
agreement in \eq{equ:discretedict} does not show equality of these two
finite-step laws.

\FloatBarrier

\section{Full-interval estimates and proof}\label{app:FullInterval}
We retain the bridge weight $w$ and identical-diffusion-noise path construction of
\eqfromto{equ:gaussw}{equ:gausspath}, but now let the
target law be a general probability $\pizero$ on $\R$. For iid $x_0^1,\dots,x_0^p\sim \pizero$, independent of the diffusion-noise
driver, write
\begin{equation}
\pizerop=p^{-1}\sum_{\mu=1}^{p}\delta_{x_0^{\mu}},\qquad
\alpha_p=\sqrt{p}(\pizerop-\pizero),
\end{equation}
and, for $0<r<\beta$ and $x\in\R$, set the following quantities; at $r=\beta$
use the same definitions only
where the displayed expectations are finite:
\[
\begin{gathered}
b(x,r)=\pizero w(\cdot\,;x,r),\qquad m(x,r)=\frac{\int y\,w(y;x,r)\,\pizero(\dd y)}{b(x,r)},\\
v(x,r)=\frac{m(x,r)-x}{r},\qquad h_{x,r}(y)=w(y;x,r)\{y-m(x,r)\}.
\end{gathered}
\]
Define $m_p,v_p$ by replacing $\pizero$ with $\pizerop$, and denote by $\Xp$ and
$\XInf$ the corresponding finite-$p$ and
\pInf paths driven by the identical diffusion noise. For $a\in[0,\beta]$, let $(S_af)(t)=f(t\vee a)$.

The full-interval hypotheses below also specify the diffusion itself.
The bridge-mixture law \eq{equ:bridgeid} gives weak existence, and Bayes'
formula identifies its backward Markov drift as $v$. Near the reference
point, a sufficiently narrow deterministic tube leaves all differentiated
weight integrals finite under the single exponential moment. Away from the
reference time the negative quadratic term in the weight supplies the
required envelopes. On these localized regions the drift is locally
Lipschitz in position, so pathwise uniqueness holds up to each exit time.
Weak existence and local pathwise uniqueness give the strong solution;
localization and the continuous bridge-mixture law remove the exits. The
same argument is immediate for a finite empirical target. The continuous
endpoints are obtained from the bridge-mixture laws. This construction does
not assume a global Novikov condition or a global Girsanov density.

\begin{lemma}[Localized shrinking-window estimates]\label[lemma]{lem:localized}
Suppose $\pizero(\dd y)=\rho(y)\dd y$, where there is an
open set $U\subset\R$ with $\pizero(U)=1$ such that $\rho>0$, $\rho\in C^2(U)$, and
\begin{equation}\label{equ:expmoment}
\int_\R e^{c_{\exp}|y|}\rho(y)\dd y<\infty\quad\text{for some }c_{\exp}>0.
\end{equation}
For each $K\Subset U$, there are $r_K>0$, $C_K<\infty$, and a modulus $\omega_K(\delta)\downarrow0$ such that, uniformly for
$x\in K$ and $0<r\le r_K$,
\begin{equation}\label{equ:bv}
b(x,r)\asymp_K\sqrt{r},\qquad |v(x,r)|+|v_x(x,r)|\le C_K.
\end{equation}
Moreover, whenever the segment from $x$ to $x+z$ stays in $K$,
\begin{equation}\label{equ:vmod}
|v(x+z,r)-v(x,r)-v_x(x,r)z|\le|z|\,\omega_K(|z|).
\end{equation}
Fix a bounded open $V$ with $\overline{V}\Subset U$, and choose $0<r_0\le r_{\overline{V}}$, $0<\eta<\beta-r_0$, $R<\infty$, and $\zeta>0$ so
that
\begin{equation}\label{equ:sectionparams}
\overline{V}\cup[x_\beta-\zeta,x_\beta+\zeta]\subset(-R,R),\qquad
2\left\{\frac{\zeta}{\beta-\eta}+\frac{|x_\beta|\eta}{\beta(\beta-\eta)}\right\}<c_{\exp}.
\end{equation}
Define the time-dependent sections
\begin{equation}\label{equ:sections}
\mathcal{X}(r)=
\begin{cases}
\overline{V}, & 0<r\le r_0,\\
[-R,R], & r_0<r<\beta-\eta,\\
[x_\beta-\zeta,x_\beta+\zeta], & \beta-\eta\le r\le\beta.
\end{cases}
\end{equation}
For deterministic $0<\tau_p<r_0$, put
\[
D_p=\sup_{\tau_p\le r\le\beta}\;\sup_{x\in\mathcal{X}(r)}\left|\frac{\pizerop
w(\cdot\,;x,r)}{b(x,r)}-1\right|,
\qquad \Gamma_p=1+\log(\beta/\tau_p),\qquad n_p=p\sqrt{\tau_p/\beta},
\]
\[
I_{0,p}=\int_{\tau_p}^\beta\sup_{x\in\mathcal{X}(r)}\frac{|\alpha_ph_{x,r}|}{r\,b(x,r)}\dd r,\qquad
I_{1,p}=\int_{\tau_p}^\beta\sup_{x\in\mathcal{X}(r)}\frac{|\alpha_p\partial_xh_{x,r}|}{r\,b(x,r)}\dd r.
\]
Then
\begin{align}
D_p&=O_\Prob\left(\sqrt{\frac{\Gamma_p}{n_p}}+\frac{\Gamma_p}{n_p}\right),\label{equ:Dp}\\
I_{0,p}&=O_\Prob(1+p^{-1/2}\Gamma_p^2),\label{equ:I0p}\\
I_{1,p}&=O_\Prob\left(\tau_p^{-1/4}\sqrt{\Gamma_p}+p^{-1/2}\tau_p^{-1/2}\Gamma_p
\right).\label{equ:I1p}
\end{align}
The constants may depend on the fixed sections in \eq{equ:sections}, but not
on $p$ or $\tau_p$.
\end{lemma}

\begin{proof}
Put $g_\ell(y)=\rho(y)e^{\ell(x_\beta-y)^2/(2\beta)}$, $\ell=1,2$. Insert a cutoff supported in $U$ and equal to one on a
neighborhood of $K$. Integration by parts only through order two gives
\[
\partial_x^j\int e^{-(y-x)^2/(2r)}g_1(y)\dd y=O_K(\sqrt{r}),\qquad 0\le j\le2.
\]
Outside the cutoff neighborhood, for all small $r$, the exponent is bounded by $C_K-(y-x)^2/(4r)$,
so the discarded term is smaller than every power of $r$. The same argument with $g_2$ controls all
squared-weight moments. Local positivity gives the matching lower bound for $b$. Since $v=\partial_x\log b$,
the first two expansions prove \eq{equ:bv}. Normalized by $\sqrt{r}$, the
localized $b$, $b_x$, and $b_{xx}$ are heat
evolutions of the cutoff functions up to errors smaller than every power of $r$; convolution with a probability kernel
preserves moduli of continuity, so $v_x(\cdot,r)$ is equicontinuous down to $r=0$, with limit $(\log g_1)''$, and this
uniform modulus proves \eq{equ:vmod}.

On the middle section, $r\le\beta-\eta$ leaves a uniformly negative quadratic coefficient in $y$, so the
weights and their required derivatives have square-integrable Gaussian envelopes, uniformly for
$|x|\le R$. On the top section,
\[
\left|\frac{x}{r}-\frac{x_\beta}{\beta}\right|\le\frac{\zeta}{\beta-\eta}+\frac{|x_\beta|\eta}{\beta(\beta-\eta)}.
\]
Thus \eq{equ:sectionparams} bounds every squared-weight envelope and each
finite derivative used below by $C(1+|y|^k)e^{c|y|}$ for some $c<c_{\exp}$. The assumed
exponential moment gives an $L^2(\pizero)$ envelope. Continuity
and positivity on the two compact upper sections also give a positive lower bound for $b$, without
any global positivity or global moment generating function.

It remains to record the empirical orders. On the endpoint section $x\in\overline{V}$, $0<r\le r_0$, completion
of the square gives
\[
\begin{gathered}
w(y;x,r)=C(x,r)K_0\Big(\frac{y-c(x,r)}{\ell(r)}\Big),\qquad K_0(z)=e^{-z^2/2},\qquad \ell(r)^2=\frac{\beta r}{\beta-r},\\
c(x,r)=\frac{\beta x-rx_\beta}{\beta-r},\qquad C(x,r)=\exp\left\{\frac{(x-x_\beta)^2}{2(\beta-r)}\right\}.
\end{gathered}
\]
With $K_j(z)=z^jK_0(z)$, $j=1,2$, direct differentiation yields
\[
\begin{aligned}
h_{x,r}(y)&=C\{\ell K_1+(c-m)K_0\},\\
\partial_xh_{x,r}(y)&=C\left\{\frac{\ell^2}{r}K_2+\frac{\ell\{(c-x)+(c-m)\}}{r}K_1+\left[\frac{(c-x)(c-m)}{r}-m_x\right]K_0\right\}.
\end{aligned}
\]
Here and below every $K_j$ has argument $(y-c)/\ell$. On a dyadic block
$r\in[s,2s]\subset(0,r_0]$, \eq{equ:bv}
implies $\ell\asymp\sqrt{s}$, $c-x=O(s)$, $c-m=O(s)$, and $m_x=1+rv_x=O(1)$. Local boundedness of $\rho$,
plus a Gaussian bound off the local window, therefore gives the envelope/$L^2(\pizero)$-radius pairs
\[
(1,s^{1/4})\ \text{ for }w-\pizero w,\qquad (s^{1/2},s^{3/4})\ \text{ for }h,\qquad (1,s^{1/4})\ \text{ for }\partial_xh,
\]
up to localization-dependent constants. Translates and dilates of $K_0,K_1,K_2$, and the finite linear
hulls generated by the displayed bounded coefficients, are VC type uniformly in $s$.
Indeed $K_j$ are bounded-variation kernels, so their translation/dilation
classes have polynomial $L^2(Q)$ covering numbers uniformly over probability
measures $Q$ \cite[Section 2, (K1) and (2.10)]{gineguillou2002}.
Cover each kernel class and each bounded coefficient interval separately;
multiplying the finitely many covering numbers proves the same property
for their finite linear combinations. Apply this after dividing $h$ by
$\sqrt s$; all resulting coefficients are bounded uniformly in the block.
Write $s_k=2^{-k}r_0$.
Given $q>0$, apply the bounded-VC expectation and tail bounds of
\cite[Theorem 2.1, (2.2)--(2.4)]{gineguillou2002} on $[s_{k+1},s_k]$.
For envelope $U$ and variance radius $\sigma$, the covering logarithm is
$\log(AU/\sigma)=O(k+1)$; choose the threshold
$C_q\{\sqrt p\,\sigma\sqrt{k+1}+U(k+1)\}$.
Increasing $C_q$ makes the sum of the exponentially decreasing block
failure probabilities at most $q$. Simultaneously over all blocks meeting
$[\tau_p,r_0]$, with probability at least $1-q$,
\[
\begin{aligned}
\sup|\alpha_p(w-\pizero w)|&\lesssim_q\ s_k^{1/4}\sqrt{k+1}+p^{-1/2}(k+1),\\
\sup|\alpha_ph|&\lesssim_q\ s_k^{3/4}\sqrt{k+1}+p^{-1/2}s_k^{1/2}(k+1),\\
\sup|\alpha_p\partial_xh|&\lesssim_q\ s_k^{1/4}\sqrt{k+1}+p^{-1/2}(k+1).
\end{aligned}
\]
On the middle and top sections the fixed envelopes, compact parameter sets, and lower bound for $b$
contribute $O_\Prob(p^{-1/2})$, $O_\Prob(1)$, and $O_\Prob(1)$ to $D_p,I_{0,p},I_{1,p}$, respectively. Divide the dyadic bounds by
$rb(x,r)\asymp r^{3/2}$, integrate blockwise, and then let $q\downarrow0$ to
obtain \eqfromto{equ:Dp}{equ:I1p}.
\end{proof}

\begin{proof}[Proof of \cref{thm:FullInterval}]
We first prove the quantitative assertion. Fix $\varepsilon>0$. Choose one outer localization $\mathcal{X}(r)$ as
in \eq{equ:sections}, a compact $K\Subset V$, and $R_0<R$, with
$K\cup[x_\beta-\zeta/2,x_\beta+\zeta/2]\subset(-R_0,R_0)$, so that the
inner sections
\[
\mathcal{X}^\circ(r)=
\begin{cases}
K, & 0\le r\le r_0,\\
[-R_0,R_0], & r_0<r<\beta-\eta,\\
[x_\beta-\zeta/2,x_\beta+\zeta/2], & \beta-\eta\le r\le\beta
\end{cases}
\]
satisfy
\begin{equation}\label{equ:goodevent}
\mathcal{A}_\varepsilon=\{\XInf_r\in\mathcal{X}^\circ(r)\ \text{for all }r\in[0,\beta]\},\qquad
\Prob(\mathcal{A}_\varepsilon)\ge1-\varepsilon.
\end{equation}
Such a choice is possible because $\XInf_0\in U$ almost surely, the path is continuous, and $\XInf_\beta=x_\beta$:
choose the endpoint compact and then $r_0$ small, choose the middle radii large, choose $0<\zeta<c_{\exp}\beta/2$,
and finally take $\eta$ small enough that both the top-path event and
\eq{equ:sectionparams} hold. Put
\[
d=\min\{\dist(K,V^c),\,R-R_0,\,\zeta/2\}>0,\qquad e_p=\Xp-\XInf,
\]
and let $\sigma_{p,\varepsilon}$ be the lower endpoint of the maximal terminal interval on which the comparison stays
in the outer sections:
\begin{equation}\label{equ:sigmadef}
\sigma_{p,\varepsilon}=\inf\left\{s\in[\tau_p,\beta]:\
\begin{aligned}
&|e_p(r)|\le d/2\ \text{ and}\\
&[\XInf_r,\XInf_r+e_p(r)]_{\mathrm{seg}}\subset\mathcal{X}(r)
\end{aligned}
\quad\text{for every }r\in[s,\beta]\right\}.
\end{equation}
Here $[u,v]_{\mathrm{seg}}=\{u+\theta(v-u):0\le\theta\le1\}$. All localization constants below are fixed before \pInf.
The identity
\[
m_p(x,r)-m(x,r)=\frac{\alpha_ph_{x,r}}{\sqrt{p}\,\pizerop w(\cdot\,;x,r)}
\]
gives the exact terminal equation
\[
e_p'(r)=-\{v(\XInf_r+e_p(r),r)-v(\XInf_r,r)\}-\frac{\alpha_ph_{\XInf_r+e_p(r),r}
}{\sqrt{p}\,r\,\pizerop w(\cdot\,;\XInf_r+e_p(r),r)},
\qquad e_p(\beta)=0.
\]
On $D_p\le1/2$, backward Gronwall on the stopped interval and \eq{equ:bv}
imply
\begin{equation}\label{equ:epbound}
\|e_p\|_{[\sigma_{p,\varepsilon},\beta],\infty}\le Cp^{-1/2}I_{0,p}.
\end{equation}

Let $A(r)=v_x(\XInf_r,r)$, let the scalar propagator solve $\partial_t\Phi(t,r)=-A(t)\Phi(t,r)$, $\Phi(r,r)=1$, and
put
\[
K_r(y)=\frac{h_{\XInf_r,r}(y)}{r\,b(\XInf_r,r)},\qquad
F_t=\int_t^\beta\Phi(t,r)K_r\dd r,\qquad L_p(t)=\alpha_pF_t.
\]
The exact reciprocal decomposition, the mean-value theorem for $h$, and
\eq{equ:vmod} give
\begin{equation}
\label{equ:EpLp}
\big\|\Xip-L_p\big\|_{[\sigma_{p,\varepsilon},\beta],\infty}
\le C\{D_pI_{0,p}+\|e_p\|_\infty I_{1,p}+\|e_p\|_\infty I_{0,p}+\sqrt{p}\,\|e_p\|_\infty\,\omega_K(\|e_p\|_\infty)\}.
\end{equation}
The unlabelled norms on the right are over the same stopped interval. The last term has no hidden
$r^{-1}$, because it comes from expanding the smooth quantity $v=\partial_x\log
b$ directly. Under \eq{equ:ratecond}, the
localized lemma gives
\[
D_p=o_\Prob(1),\qquad I_{0,p}=O_\Prob(1),\qquad p^{-1/2}I_{1,p}=o_\Prob(1).
\]
Consequently the event $\mathcal{A}_{p,\varepsilon}=\{D_p\le1/2,\ Cp^{-1/2}I_{0,p}<d/2\}$ has probability tending to one.
On $\mathcal{A}_\varepsilon\cap\mathcal{A}_{p,\varepsilon}$, backward Gronwall on the stopped interval gives $\|e_p\|_\infty\le Cp^{-1/2}I_{0,p}<d/2$. The
inner-to-outer margin then precludes either boundary in \eq{equ:sigmadef}, so
$\sigma_{p,\varepsilon}=\tau_p$. In particular,
\begin{equation}\label{equ:sigmatau}
\limsup_{p\to\infty}\Prob\{\sigma_{p,\varepsilon}>\tau_p\}\le\varepsilon,\qquad
\lim_{\varepsilon\downarrow0}\limsup_{p\to\infty}\Prob\{\sigma_{p,\varepsilon}>\tau_p\}=0.
\end{equation}
On the same event $\|e_p\|_\infty=O_\Prob(p^{-1/2})$. Substitution in
\eq{equ:EpLp} makes its first three terms
$O_\Prob(\sqrt{\Gamma_p/n_p}+\Gamma_p/n_p+p^{-1/2})$, and its last term is
$O_\Prob(1)\,\omega_\varepsilon(O_\Prob(p^{-1/2}))=o_\Prob(1)$, where
$\omega_\varepsilon$ is a modulus on the fixed
three-piece localization. Thus, for every $c>0$,
\begin{equation}\label{equ:EpLpconv}
\lim_{\varepsilon\downarrow0}\limsup_{p\to\infty}\Prob\Big\{\big\|\Xip-L_p\big\|_{[\tau_p,\beta],\infty}>c\Big\}=0.
\end{equation}
The order in both displays is essential: first \pInf for the fixed localization, then $\varepsilon\downarrow0$.

Let $\mathcal{F}_{\drv}=\sigma(\GCAL)$, completed. For almost every driver path, continuity, $\XInf_0\in U$, and $\XInf_\beta=x_\beta$
place the whole path in one member of a countable deterministic exhaustion by the three-piece
localizations above. On that member,
\begin{equation}\label{equ:Krbound}
\|K_r\|_{L^2(\pizero)}\le C_\omega r^{-3/4},\qquad 0<r\le\beta,
\end{equation}
where the fixed upper pieces are absorbed into $C_\omega$. Hence $F_t$ exists in $L^2(\pizero)$ for $0\le t\le\beta$, and
$\|F_s-F_t\|_2\le C_\omega|t-s|^{1/4}$. Moreover
\begin{equation}\label{equ:centering}
\pizero h_{x,r}=0,\qquad \pizero K_r=0,\qquad \pizero F_t=0.
\end{equation}
On a mesh $0=t_0<\dots<t_N=\beta$, the propagator composition law gives pointwise brackets $F_{t_i}\pm H_i$
for $t_i\le t\le t_{i+1}$, where
\[
H_i(y)=C_\omega\int_{t_i}^{t_{i+1}}|K_r(y)|\dd r+C_\omega(t_{i+1}-t_i)\int_0^\beta|K_r(y)|\dd r,
\qquad \|H_i\|_2\le C_\omega|t_{i+1}-t_i|^{1/4}.
\]
Minkowski and \eq{equ:Krbound} give an $L^2(\pizero)$ envelope, and a mesh of width
$O_\omega(u^4)$ gives $N_{[\,]}(u,\{F_t:0\le t\le\beta\},L^2(\pizero))\le C_\omega
u^{-4}$. The joint measurability of $(\omega,t,y)\mapsto F^\omega_t(y)$, first
on rational $t$ and then by
$L^2(\pizero)$-continuity, supplies a separable version.

Conditionally on $\mathcal{F}_{\drv}$, the $x_0^{\mu}$ remain iid $\pizero$, while the class $\{F^\omega_t\}$ is deterministic. On the product
extension of \cref{lem:isonormal}, the bracketing Donsker theorem and
\eq{equ:centering} therefore give, for almost every
$\omega$,
\begin{equation}\label{equ:conddonsker}
\mathcal{L}(L_p\mid\mathcal{F}_{\drv})(\omega)\Longrightarrow\mathcal{L}\{\mathcal{W}(F^\omega_\cdot)\mid\mathcal{F}_{\drv}\}(\omega)\quad\text{in }C([0,\beta]),
\qquad \Xi_t:=\mathcal{W}(F_t),
\end{equation}
where $\mathcal{W}$ is isonormal over $L^2(\pizero)$ and independent of $\mathcal{F}_{\drv}$ on a product extension. Thus, for every
bounded $\mathcal{F}_{\drv}$-measurable $Z$ and every bounded continuous $f:C([0,\beta])\to\R$, bounded convergence in
\eq{equ:conddonsker} yields
\begin{equation}\label{equ:stableconv}
\E\{Zf(L_p)\}\longrightarrow\widetilde{\E}\{Zf(\Xi)\}.
\end{equation}
This is precisely $L_p\Rightarrow_{\st}\Xi$ relative to the driver.

The convergence in $C([0,\beta])$ also makes $L_p$ asymptotically equicontinuous. Since $\tau_p\downarrow0$,
\begin{equation}\label{equ:Sslutsky}
\begin{aligned}
\|S_{\tau_p}\Xip-L_p\|_\infty&\le\|\Xip-L_p\|_{[\tau_p,\beta],\infty}+\|S_{\tau_p}L_p-L_p\|_\infty,\\
\|S_{\tau_p}L_p-L_p\|_\infty&\le\sup_{|s-t|\le\tau_p}|L_p(s)-L_p(t)|=o_\Prob(1).
\end{aligned}
\end{equation}
Combining \eq{equ:EpLpconv} and \eq{equ:Sslutsky} with stable Slutsky
proves the quantitative assertion and constructs
the continuous endpoint $\Xi_0$. It remains to remove the cutoff. Conditional on the patterns, the
empirical SDE has the bridge-mixture law with target $\pizerop$; uniqueness on
each positive strip and
a countable-strip argument identify its measurable continuous endpoint. The same applies to the
\pInf path. For any target law $\nu$ with finite second moment, the bridge identity gives the
marginal representation
\[
X^\nu_t=(1-t/\beta)V+(t/\beta)x_\beta+B^0_t,\qquad V\sim\nu,
\]
and consequently, conditionally on $x_0^1,\dots,x_0^p$,
\[
\E\left[\sup_{t\le\delta}|\Xp_t-\Xp_0|^2\;\middle|\;x_0^1,\dots,x_0^p\right]\le
C_\beta\delta\{1+x_\beta^2+\pizerop(y^2)\}.
\]
The analogous \pInf bound has $\pizero(y^2)$ in place of $\pizerop(y^2)$.
Averaging, using $\E \pizerop(y^2)=\pizero(y^2)<\infty$, and applying the
deterministic triangle inequality (no common bridge coupling is required) gives
\begin{equation}\label{equ:smalltime}
\E\sup_{t\le\delta}|\Xip(t)-\Xip(\delta)|^2\le Cp\delta.
\end{equation}
Choose $\delta_p=\beta p^{-3/2}$. Then \eq{equ:ratecond} holds at $\delta_p$,
whereas $p\delta_p\to0$. The quantitative limit and \eq{equ:smalltime}
give $S_{\delta_p}\Xip\Rightarrow_{\st}\Xi$ and
$\big\|\Xip-S_{\delta_p}\Xip\big\|_\infty=o_\Prob(1)$.
Stable Slutsky proves \eq{equ:fullint}; evaluation at zero
proves \eq{equ:endpointconv}. Finally, $\Xip\Rightarrow_{\st}\Xi$ in
$C([0,\beta])$ implies tightness and hence asymptotic equicontinuity;
therefore $\|S_{a_p}\Xip-\Xip\|_\infty=o_\Prob(1)$ for every deterministic $a_p\downarrow0$, and stable Slutsky gives the stated
constant-extension conclusion.
\end{proof}

\paragraph{Consistency of the limit.}
Under their common hypotheses, the fixed-strip and full-interval symbols $\Xi$ denote the same process. On
every rational strip $[a,\beta]$, both theorems give the stable limit of the
same pair $(\XInf,\sqrt{p}\,(\Xp-\XInf))$; uniqueness of the joint weak limit with
the driver identifies their laws. Since $r\mapsto h_{\XInf_r,r}/(rb(\XInf_r,r))$ is
Bochner-integrable in $L^2(\pizero)$ and $\mathcal{W}$ is a linear isometry commuting
with Bochner integrals, the random index of \eq{equ:Xidef} at time $\tau$ is
$F_\tau$; on the product extension the random indices therefore agree at
positive rational times, continuity makes the versions indistinguishable on
$(0,\beta]$, and the full-interval version is the unique continuous extension at
zero. For the larger target class of the full-interval theorem, its localized
top-tube empirical-process argument gives the same positive-strip integral
formula, without invoking the stronger sub-Gaussian theorem. The Gaussian
process below is the specialization of this limit, not a separately chosen
version.

\section{Gaussian representations and covariance proofs}\label{app:gaussian}
\subsection{Joint Gaussian representation}\label{app:universal-proof}
\begin{proof}
After writing a pattern as $\sigmazero y$ and evaluating the empirical field
along the \pInf
path, the normalized weight in \eq{equ:gaussw} becomes a Gaussian likelihood
ratio. Since $\E \XInf_{\beta q}=qx_\beta$, the
centered dimensionless \pInf path, divided by $a(q)$ and expressed under the inverse clock
$q(T)=[1+\lambda(e^T-1)]^{-1}$, is centered Gaussian with continuous paths and covariance $1-e^{-\min(S,T)}$, and therefore has the same law as $B_{1-e^{-T}}$. The
identities
\[
\frac{a(q)}{\lambda q}=e^{T(q)},\qquad
\frac{1-q}{\lambda q}=e^{T(q)}-1,\qquad
\frac{\dd q}{a(q)q}=-\dd T
\]
convert the likelihood ratio and the propagated integral in \eq{equ:Xigauss}
exactly into \eqfromto{equ:RT}{equ:HFZ}. Retaining
the \pInf-path coordinate and transforming the empirical isonormal field on the same product
extension gives the joint conditional law in \eq{equ:jointrep}; in particular,
the $B$ that indexes $F_T$ is the
transformed \pInf path, not an independent copy. Continuity on compact time intervals follows
from continuity of $T\mapsto H_T$ in $L^2(\varphi)$ and the conditional
fourth-moment bound $\E_{\mathcal{W}}|\mathcal{W}(F_T-F_S)|^4=3\|F_T-F_S\|_2^4$. Equality of the
continuous path laws on every $[q_0,1]$ gives \eq{equ:jointrep}.
\end{proof}

\subsection{Hermite expansion and coefficient bounds}\label{app:hermite-proof}
\begin{proof}
Mehler's formula in normalized coordinates gives, for $u=1-e^{-t}$,
\begin{equation}\label{equ:mehler}
R_t(y;B_u)=\sum_{n=0}^\infty P_n(B_u,u)\psi_n(y)\quad\text{in }L^2(\varphi).
\end{equation}
To identify the coefficients of $H_t$ without differentiating the series, fix
$x=B_u$ and let $Y\sim\mathcal{N}(x,1-u)$. Change of measure and Gaussian
integration by parts yield, for $n\ge1$,
\[
 \langle
H_t,\psi_n\rangle_{L^2(\varphi)}=\E[(Y-x)\psi_n(Y)]=(1-u)\E[\psi_n'(Y)]=e^{-t}\sqrt
{n}\,P_{n-1}(B_u,u),
\]
while the zeroth coefficient is zero. Hence
\begin{equation}\label{equ:Hexp}
H_t=e^{-t}\sum_{n\ge1}\sqrt{n}\,P_{n-1}(B_u,u)\psi_n\quad\text{in }L^2(\varphi).
\end{equation}
On $0\le t\le T$, $u\le u_T<1$. For every fixed Brownian path, $t\mapsto H_t$ is
continuous in $L^2(\varphi)$ on this compact interval and hence has bounded norm.
The Bochner integral may therefore be taken termwise. Since $\dd u=e^{-t}\dd t$,
\[
 F_T=\int_0^TH_t\dd t=\sum_{n\ge1}\Big(\sqrt{n}\int_0^{u_T}P_{n-1}(B_u,u)\dd
u\Big)\psi_n.
\]
Applying the isonormal isometry into conditional $L^2(\mathcal{W}\mid B)$ proves
\eq{equ:hermiteexp}; the continuous path
version is the one inherited from \cref{thm:universal}.

For $u\le v$, the normalized Hermite martingales satisfy
$\E[P_j(B_u,u)P_j(B_v,v)]=u^j$. Therefore
\[
\E A_n(U)^2=n\int_0^U\!\!\int_0^U\min(u,v)^{n-1}\dd u\dd v=\frac{2U^{n+1}}{n+1},
\]
and integrating over $[0,U]\times[0,V]$ gives \eq{equ:AnUV}. Summing
\eq{equ:An2} shows
\[
\sum_{n\ge1}\E A_n(u_T)^2=2\sum_{k\ge2}\frac{u_T^k}{k}=2(T-1+e^{-T})<\infty.
\]
Thus the series converges in joint $L^2$. Tonelli gives
$\sum_nA_n(u_T)^2<\infty$ for almost every $B$, which gives conditional $L^2$
and almost-sure convergence in the independent Gaussian coordinates. Finally,
orthogonality and \eq{equ:An2} give \eq{equ:truncation}; the upper bound
follows by replacing $1/k$ by $1/(N+2)$ in the geometric tail.
\end{proof}

\subsection{Covariance consequences}\label{app:covariances}
\begin{corollary}[Covariance]\label[corollary]{cor:covariance}
For all $S,T\ge0$,
\begin{equation}\label{equ:Dcov}
\E[D_TD_S]=e^{-|T-S|}.
\end{equation}
If $m=\min(S,T)$ and $M=\max(S,T)$, then
\begin{equation}\label{equ:Zcov}
\Cov(Z_T,Z_S)=2m-1+e^{-m}-e^{-(M-m)}+e^{-M},\qquad
\Var(Z_T)=2(T-1+e^{-T}).
\end{equation}
Thus $D$ has the covariance of a stationary Ornstein--Uhlenbeck process,
although its law is not Gaussian for $T>0$.
\end{corollary}

\begin{proof}
Assume $S\le T$ and write $u_t=1-e^{-t}$. By \eq{equ:Hexp}, Parseval, and the
martingale covariance
$\E[P_j(B_u,u)P_j(B_v,v)]=\min(u,v)^j$,
\[
\E[D_TD_S]=e^{-(T+S)}\sum_{n\ge1}nu_S^{n-1}=\frac{e^{-(T+S)}}{(1-u_S)^2}=e^{-(T-S)}.
\]
This proves \eq{equ:Dcov}. Since $Z_T=\int_0^TD_t\dd t$, Fubini gives
$\Cov(Z_T,Z_S)=\int_0^T\!\int_0^Se^{-|t-s|}\dd s\dd t$; elementary integration
yields \eq{equ:Zcov}. For $T>0$, the nonconstant conditional variance in
\eq{equ:Vpartial} and the same strict-Jensen characteristic-function argument
used below prove that $D_T$ is not Gaussian.
\end{proof}

For $h\ge0$, the derivative covariance also gives stationary increments at
second order: \begin{equation}\label{equ:increments}
\E(Z_{T+h}-Z_T)^2=2(h-1+e^{-h}).
\end{equation}
Thus the process is differentiable at short scales, where the right side is
$h^2+O(h^3)$, while its long-window RMS is diffusive, with variance $2h-2+o(1)$.

\begin{corollary}[Covariance in the original time variable]\label[corollary]{cor:origtime}
Put $\widetilde{Z}_q=\Xi_\tau/\sigmazero$ and
$V_\lambda(q)=\Var(\widetilde{Z}_q)$. Then
\begin{equation}\label{equ:Vlambda}
V_\lambda(q)=2a(q)^2\left[T(q)-\frac{1-q}{a(q)}\right].
\end{equation}
For $0<q\le v\le1$,
\begin{equation}\label{equ:covorig}
\Cov(\widetilde{Z}_q,\widetilde{Z}_v)=\frac{a(q)}{a(v)}V_\lambda(v)+\frac{(v-q)(1-v)}{v}.
\end{equation}
In particular,
\begin{equation}\label{equ:Vsmallq}
V_\lambda(q)\sim2\log\frac{1}{\lambda q}\qquad(q\downarrow0).
\end{equation}
\end{corollary}

\begin{proof}
Insert $T(q)$ and $T(v)$ into \eq{equ:Zcov}, multiply by the
deterministic amplitudes prescribed by
\eq{equ:jointrep}, and use $e^{-T(q)}=\lambda q/a(q)$. The
one-time specialization gives \eq{equ:Vlambda}; collecting terms for $q\le v$
gives \eq{equ:covorig}. Finally, $a(q)\to1$ and
$T(q)=\log(1/(\lambda q))+o(1)$ prove \eq{equ:Vsmallq}.
\end{proof}

\noindent The divergence in \eq{equ:Vsmallq} agrees with \cref{thm:endpoint}: at
the endpoint the limit has moments of order $r$ only for $-1<r<2$.

The first coefficient is deterministic, $A_1(U)=U$, and therefore
\begin{equation}\label{equ:firstcoeff}
Z_T=(1-e^{-T})\xi_1+\mathcal{R}_T,\qquad \xi_1\perp\mathcal{R}_T.
\end{equation}
For $T>0$, $A_2(U)=\sqrt{2}\int_0^UB_u\dd u$ is non-degenerate. Hence the
conditional variance $S_T=\sum_{n\ge1}A_n(u_T)^2$ is random and unbounded.
Indeed, $\varphi_{Z_T}(t)=\E e^{-t^2S_T/2}$, and strict Jensen for $t\ne0$ shows
that a nonconstant integrable $S_T$ cannot yield the characteristic function of
$\mathcal{N}(0,\E S_T)$. Thus $Z_T$ is not Gaussian.

\section{Non-Gaussian conditional sampling}\label{app:multiplier}
The universal Hermite formula uses the Gaussian target in two places: the
coordinate transform removes the drift, and the normalized Hermite
polynomials give an explicit orthonormal basis. A general target retains
\eq{equ:Xidef}. For an orthonormal basis $(e_n)$ of
$L^2(\pizero)$, expand its centered random index
\[
f_\tau(y)=\int_\tau^\beta\Phi(\tau,r)
\frac{h_{\XInf_r,r}(y)}{r b(\XInf_r,r)}\dd r.
\]
In dimension one, with $c_n(\tau)=\langle f_\tau,e_n\rangle$ and
$\xi_n=\mathcal W(e_n)$,
\[
\Xi_\tau=\sum_n c_n(\tau)\xi_n,
\qquad \E\big[|\Xi_\tau-\Xi_\tau^{[N]}|^2\mid \XInf\big]
=\sum_{n>N}|c_n(\tau)|^2.
\]
The coordinates are retained across times and are independent of diffusion
noise. The series converges in conditional $L^2$ for each positive time by
Parseval; its continuous version is supplied by the path theorem. There is
no target-independent Hermite coefficient formula or geometric tail bound
for an arbitrary basis. Vector-valued indices use one common isonormal
process and the corresponding matrix-valued covariance.

An alternative avoids selecting a basis. With
$\pizerop$ as defined in \eq{equ:EmpiricalDistribution}, we
let one vector
$(g_1,\ldots,g_p)$ of independent $\NCAL(0,1)$ variables be independent of
both the patterns and the diffusion noise. For $\theta=(x,r)$ define
\begin{equation}\label{equ:multiplier}
G_p^*(\theta)=\frac1{\sqrt p}\sum_{\mu=1}^p g_{\mu}
\{h_\theta(x_0^{\mu})-\pizerop h_\theta\},\qquad
\Xi_{p,\tau}^*=\int_\tau^\beta\Phi(\tau,r)
\frac{G_p^*(\XInf_r,r)}{r b(\XInf_r,r)}\dd r.
\end{equation}
Here $\pizerop f=p^{-1}\sum_{\mu} f(x_0^{\mu})$ and $\pizero f=\int
f\,\dd\pizero$.
The centering is needed because the finite empirical mean of $h$ need not
vanish, although $\pizero h=0$. The same $g_{\mu}$ are used at every index and time.

\begin{proposition}[Conditional multiplier approximation]\label[proposition]{prop:multiplier}
In dimension one, assume \eq{equ:subgauss} and fix $I=[\tau_0,\beta]$, $\tau_0>0$.
On the nested iid-pattern space, almost surely,
\[
d_{\mathrm{BL}}\left(
\mathcal L_g(\Xi_p^*\mid x_0^1,x_0^2,\ldots,\GCAL),
\mathcal L(\Xi\mid \GCAL)\right)\longrightarrow0
\quad\text{in }C^1(I).
\]
Here $d_{\mathrm{BL}}$ is the bounded-Lipschitz metric on probability laws,
and the coefficients in \eq{equ:multiplier} are the exact target
coefficients. This is an asymptotically valid conditional sampler; it is
not a reconstruction of the error belonging to the supplied finite dataset.
\end{proposition}
\begin{proof}
On each deterministic compact parameter set the influence family has an
$L^2(\pizero)$ envelope $J$, which also bounds its pointwise Lipschitz
constant. The uniform law of large numbers for products
$h_\theta h_{\theta'}$, with integrable envelope $J^2$, gives uniform
convergence of the conditional covariance of $G_p^*$ to
$\pizero(h_\theta h_{\theta'})$. Conditional Gaussian increment moments of
order $r$ are bounded by
$C_r(\pizerop J^2)^{r/2}|\theta-\theta'|^r$.
Since $\pizerop J^2\to\pizero J^2$ almost surely, choosing $r>2$ gives
conditional tightness by Kolmogorov's criterion. Conditional Gaussian
finite-dimensional convergence then identifies the continuous field limit.
Freeze the diffusion driver and choose a deterministic compact containing
its bounded \pInf path on $I$. The continuous terminal-solution map from
continuous fields to $C^1(I)$ paths, used in \cref{app:fixedstrip}, proves
the assertion. A countable family of localizations removes the compact
restriction.
\end{proof}

At finite $p$, the multiplier covariance is
$\pizerop(h_\theta h_{\theta'})-(\pizerop h_\theta)(\pizerop h_{\theta'})$,
whereas the limiting covariance is $\pizero(h_\theta h_{\theta'})$.
For example, $p=1$ makes the centered multiplier identically zero. Thus even
for a Gaussian target its finite-$p$ law is not exactly the Hermite limit.
A plug-in implementation must separately ensure uniform convergence of
$m_p,b_p,\partial_xv_p$ and its \pInf-path approximation, with denominators
bounded away from zero on the retained strip. Grid refinement and
shrinking-strip consistency require additional estimates and are beyond the
scope of this paper.

For the Gaussian target, a different useful quantity is the dataset's
empirical Hermite coordinate
\begin{equation}
\label{equ:empiricalhermite-supp}
\xi_{n,p}=p^{-1/2}\sum_{\mu=1}^p\psi_n(x_0^{\mu}/\sigmazero),\qquad n\ge1.
\end{equation}
Every fixed finite vector converges to independent standard Gaussians,
but the finite-$p$ coordinates are generally dependent and non-Gaussian.
Substituting them for $\xi_n$ gives the finite-mode first-order response to
that dataset on the retained strip. It is distinct from drawing a fresh
Gaussian vector to sample the conditional limiting law, and distinct from
inverting a finite-$p$ path exactly. The first-order surrogate
$\Xptilde_\tau=\XInf_\tau+\Xi_\tau/\sqrt p$ of \prog{inverse-p-construction}
has the same distinction.
\normalsize

\end{document}